\pdfoutput=1
\documentclass[11pt]{article}
\usepackage[T1]{fontenc}
\usepackage{lmodern,amsmath,amssymb,amsthm,mathtools,booktabs,array,graphicx,microtype}
\usepackage[a4paper,margin=26mm]{geometry}
\usepackage[hidelinks]{hyperref}
\usepackage{tikz}
\allowdisplaybreaks
\newcommand{\C}{\mathbb C}
\newtheorem{theorem}{Theorem}[section]
\newtheorem{lemma}[theorem]{Lemma}
\newtheorem{proposition}[theorem]{Proposition}
\newtheorem{corollary}[theorem]{Corollary}
\theoremstyle{remark}

\numberwithin{equation}{section}
\hypersetup{pdftitle={Mass thresholds and near-circular stability windows for elliptic Maxwell rings},pdfauthor={Xijun Hu and Li Wu},pdflang=en}
\author{Xijun Hu\thanks{Partially supported by the National Natural Science
Foundation of China (Grant No.~12521001) and the Taishan Scholars Climbing
Program of Shandong Province (Grant No.~TSPD20240802).}
\and Li Wu\thanks{Partially supported by the National Natural Science
Foundation of China (Grant No.~12171281).}}
\date{}
\title{Mass thresholds and near-circular stability windows\\ for elliptic Maxwell rings}
\begin{document}
\maketitle
\begin{abstract}
For a planar elliptic Maxwell ring of \(n\) equal particles and central mass
\(m\) (in units of one ring particle), we prove that for every \(n\ge8\) and
eccentricity \(0<e<1\), the terminal spatial mode \(\lfloor n/2\rfloor\) sets
the lower endpoint \(b_n(e)\) of the large-mass stability interval. In the
large-ring limit, however, the circular Maxwell threshold and the iterated
elliptic limit \(\lim_{e\downarrow0}\lim_{n\to\infty}n^3/b_n(e)\) strictly
disagree. To resolve this singular transition, we determine the complete
near-circular stability diagram for all sufficiently large \(n\):
half-frequency resonances open strictly ordered instability tongues at the
physical integer modes, and each intervening stable window closes at a unique
eccentricity, with the outermost window truncated by the terminal Maxwell fold
\(H_n\) for infinitely many even \(n\). The largest eccentricity admitting a
spectrally stable subthreshold mass \(0<m<b_n(e)\) satisfies
\(e_{\rm last}(n)=L/n+O(n^{-2})\), where \(L\approx0.73774\) is determined
explicitly by the limiting wave number at the circular Maxwell threshold. Near
collision, \(b_n(e)/n^3\asymp(1-e)^{-5/2}\) uniformly for large \(n\). For
\(n\ge5000\), two-singularity complex-time transport at intermediate
eccentricities, together with analytic near-circular and collision comparisons,
places every spectrally stable subthreshold parameter in the explicit
rectangle \(7/4<n^3/m<7/3\), \(0<e<1/n\). We also prove subthreshold
instability for \(0.98/n\le e<1\) and every \(n\ge8\), and exhibit an
octagonal stability window whose scaled height \(8e\) exceeds \(L\).
\end{abstract}
\noindent\textbf{2020 Mathematics Subject Classification.} 37J25, 70F10, 34C25, 34M35, 70F15.
\par\noindent\textbf{Keywords.} Elliptic Maxwell ring, linear stability, mass threshold, half-frequency resonance, stability window.

\section{Introduction and main results}
For the elliptic homographic motion of a planar Newtonian ring of \(n\) equal
particles of mass \(\mu\) around a central mass \(M\), the large-ring threshold
at \(e=0\) differs from the right-hand limit of the positive-eccentricity
thresholds as \(e\downarrow 0\). In Maxwell's classical circular model
\cite{Maxwell} (see also \cite{Roberts,LRO}), large-ring stability at \(e=0\)
requires \(M/(\mu n^3)\gtrsim 0.435\), governed by the collision of two normal
frequencies in the limiting circular dispersion relation. At fixed \(e>0\), by
contrast, the large-ring threshold is set by the antiperiodic root \(t_1(e)\)
of the limiting two-position elliptic operator, whose limit as \(e\downarrow0\)
yields the strictly higher threshold \(M/(\mu n^3)\gtrsim 0.560\) at which a
normal frequency of the circular dispersion relation equals half the orbital
frequency. For positive eccentricity, the return develops a sequence of half-frequency
instability tongues at the physical integer modes, and the competition between
their opening speed and the \(O(1/n)\) modal spacing governs the survival and
closure of every stable window below the large-mass threshold.

For circular finite rings, Elmabsout \cite{Elmabsout1988} established the
existence of centered regular polygon relative equilibria, Salo and Yoder
\cite{SaloYoder1988} and Scheeres and Vinh \cite{ScheeresVinh1991} analyzed
co-orbital and self-gravitating ring stability, Moeckel established the
dominant-mass stability threshold \(n\ge7\) \cite{Moe94,Moe95}, Roberts derived
the finite-ring normal-mode criterion \cite{Roberts}, and Vanderbei and Kolemen
used the circulant structure to reduce each azimuthal Fourier mode of planar
perturbations to a quartic and identified the alternating mode \(j=n/2\) as
critical for circular even rings \cite{VK}; for local circular streams of
co-orbital particles, Latter, Rein, and Ogilvie encountered the same limiting
dispersion relation \cite{LRO}. For elliptic homographic rings (within the
elliptic relative equilibrium reduction of Meyer and Schmidt
\cite{MeyerSchmidt} and symplectic path index theory \cite{Long2002}), Hu, Long,
and Ou derived the physical Hamiltonian blocks and obtained sufficient
index-theoretic regions of stability and instability \cite{HLO}, proving
large-mass stability at each fixed \(0<e<1\) for \(n\ge8\); Ou and Sun
established the corresponding existence of large-mass stability for \(n=7\)
\cite{OSseven}, and Hu, Ou, and Sun gave explicit sufficient stability regions
across the eccentricity range for \(n\ge9\)
\cite[Theorem~1.4 and Remark~4.13]{HOS}. Here we identify the exact spatial mode
setting the terminal threshold \(b_n(e)\) for every \(n\ge8\) and \(0<e<1\), prove the discontinuous large-\(n\)
elliptic mass law, classify the near-circular stability diagram, determine
its last window height with error \(O(n^{-2})\), and establish uniform collision
scaling and explicit finite-order enclosures.

Let \(M\) denote the central mass, \(\mu\) one vertex mass, and
\(m=M/\mu\). We study the planar essential return over one revolution of the
Newtonian homographic solution of eccentricity \(0\le e<1\) after removing
translations and homographic Kepler motions, where linear stability means
that the return is diagonalizable over \(\mathbb C\) with unit-circle
spectrum and spectral stability requires unit modulus of every eigenvalue.
For each finite \(n\), let \(b_n(e)\) denote the lower endpoint of the
unbounded mass interval of linear stability, and set
\[
 \gamma=n^3/m,\qquad \Gamma_n(e)=n^3/b_n(e),\qquad
 q_*=\frac{7\zeta(3)}{32\pi^3}.
\]

\begin{theorem}[The terminal spatial mode]\label{iv:intro-finite}
For every integer \(n\ge8\) and \(0<e<1\), the terminal mode
\(\lfloor n/2\rfloor\) determines \(b_n(e)\). The ring is linearly stable
for \(m>b_n(e)\), spectrally stable with a size-two Jordan block in a
terminal sector at \(m=b_n(e)\), and spectrally unstable immediately below.
In one representative, the critical phase is \(-1\) when \(n\) is even and
nonreal when \(n\) is odd.
\end{theorem}

\begin{figure}[htbp]
\centering
\includegraphics[width=\linewidth]{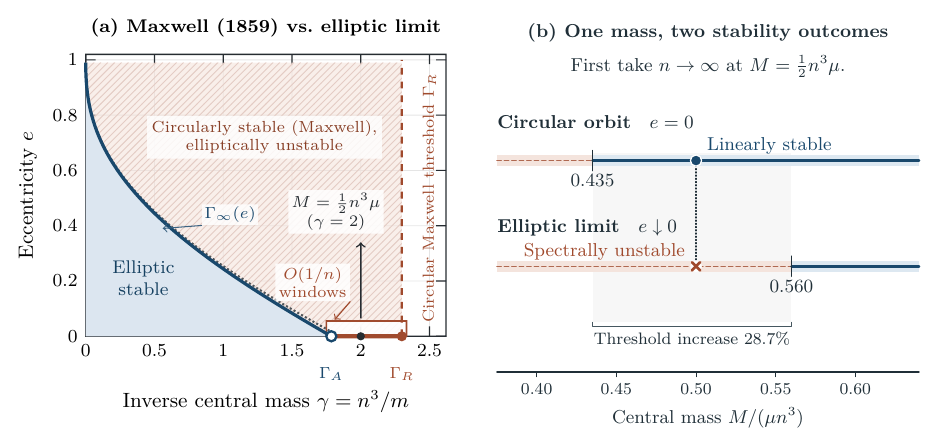}
\caption{Maxwell's circular criterion \cite{Maxwell} and the large-ring elliptic
law. (a)~In the limiting inverse-mass plane the solid curve
\(\Gamma_\infty(e)=t_1(e)/q_*\) bounds the blue stability region. The dotted
curve is \(\Gamma_8(e)\) for \(0.02\le e\le0.99\). In the hatched region
\(\Gamma_\infty(e)<\gamma<\Gamma_R\), the circular ring is linearly stable
and the elliptic ring at fixed \(e>0\) is spectrally unstable for all
sufficiently large \(n\). The open and filled circles mark the limiting
thresholds \(\Gamma_A\) and \(\Gamma_R\). The outlined rectangle indicates
the subthreshold enclosure of Theorem~\ref{iv:rectangle} for \(n\ge5000\),
with its vertical extent enlarged for visibility.
(b)~On the direct mass scale, the circular threshold is \(1/\Gamma_R
\approx0.435\). Taking \(n\to\infty\) at fixed \(e>0\) and then \(e\downarrow0\)
gives \(1/\Gamma_A\approx0.560\). At the marked mass ratio \(1/2\) the
circular ring is linearly stable for all sufficiently large \(n\). At each
sufficiently small fixed \(e>0\) it is spectrally unstable for all
sufficiently large \(n\) (Theorem~\ref{iv:intro-limit}).}
\label{iv:global-phase}
\end{figure}

\begin{theorem}[The elliptic mass law]\label{iv:intro-limit}
Let \(K\subset(0,1)\) be compact. Then there exists \(N(K)\) such that for
all \(n\ge N(K)\), all \(e\in K\), and all \(m>0\), the linearly stable
masses are precisely \(m>b_n(e)\), while every mass strictly below
\(b_n(e)\) is spectrally unstable. Uniformly on \(K\), \(\Gamma_n(e)\to t_1(e)/q_*\),
where \(t_1(e)\) is the smaller antiperiodic root in \((0,1/2)\) for the
two-position stiffness \(\operatorname{diag}(3-2t,4t)\) in
\eqref{iv-lim-operator}. In particular,
\[
 \lim_{e\downarrow0}\lim_{n\to\infty}\Gamma_n(e)
   =\frac{25-\sqrt{601}}{32q_*},\qquad
 \lim_{n\to\infty}\Gamma_n(0)=\frac{13-4\sqrt{10}}{18q_*}.
\]
\end{theorem}
For instance, taking \(M=n^3\mu/2\) yields a circular solution that is
linearly stable for all sufficiently large \(n\), whereas at every
sufficiently small \emph{fixed} positive eccentricity the elliptic solution
is spectrally unstable once \(n\) is sufficiently large;
Figure~\ref{iv:global-phase} compares Maxwell's circular criterion
\cite{Maxwell} with the large-ring elliptic law and follows this normalized
mass in both regimes.

The first limit in Theorem~\ref{iv:intro-limit} comes from the
half-frequency resonance and the second from the collision of the two
circular frequencies. To see how a finite ring passes between them,
fix the inverse mass coordinate \(\gamma\) and follow the return as
\(e\) increases from zero.

\begin{theorem}[Stable windows near the circle]\label{iv:intro-last}
There exist \(N\), \(E>0\) and \(0<a<1/2\) such that for every
integer \(n\ge N\) and \(0<e\le E\) the following description holds on
the entire positive mass axis. Write \(h=\lfloor n/2\rfloor\).
The modes \(\lceil an\rceil\le j\le h\) have real-analytic tongue edges
\(g_j^-(e),g_j^+(e)\), and \(H_n(e)\) is the smaller of the two terminal
Maxwell folds. The ring is linearly stable exactly for
\[
 0<\gamma<H_n(e), \qquad
 \gamma\notin\bigcup_{j=\lceil an\rceil}^{h}[g_j^-(e),g_j^+(e)] .
\]
For spectral stability the condition is \(\gamma\le H_n(e)\) and
exclusion of the open tongues. The large-mass interval ends at
\(g_h^-(e)=\Gamma_n(e)\). Each additional window of positive initial
width closes at a unique eccentricity.
\end{theorem}

\begin{figure}[htbp]
\centering
\includegraphics[width=\linewidth]{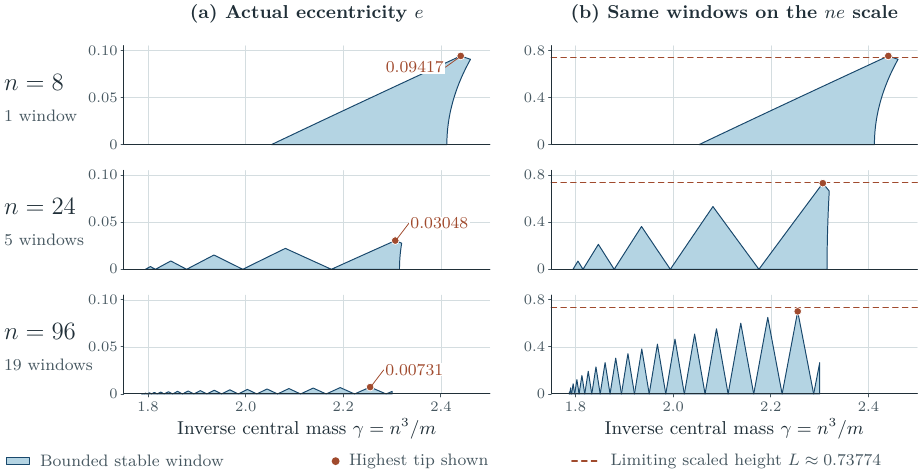}
\caption{Computed bounded stability windows on the \(e\) and \(ne\) scales.
All sectors were checked at sampled interior points. The bases are approached
as \(e\downarrow0\). The octagonal tip between sectors \(3\) and \(2\) exceeds
the dashed limiting height \(L\)
(Theorem~\ref{iv-new:last}).}
\label{iv:finite-windows}
\end{figure}

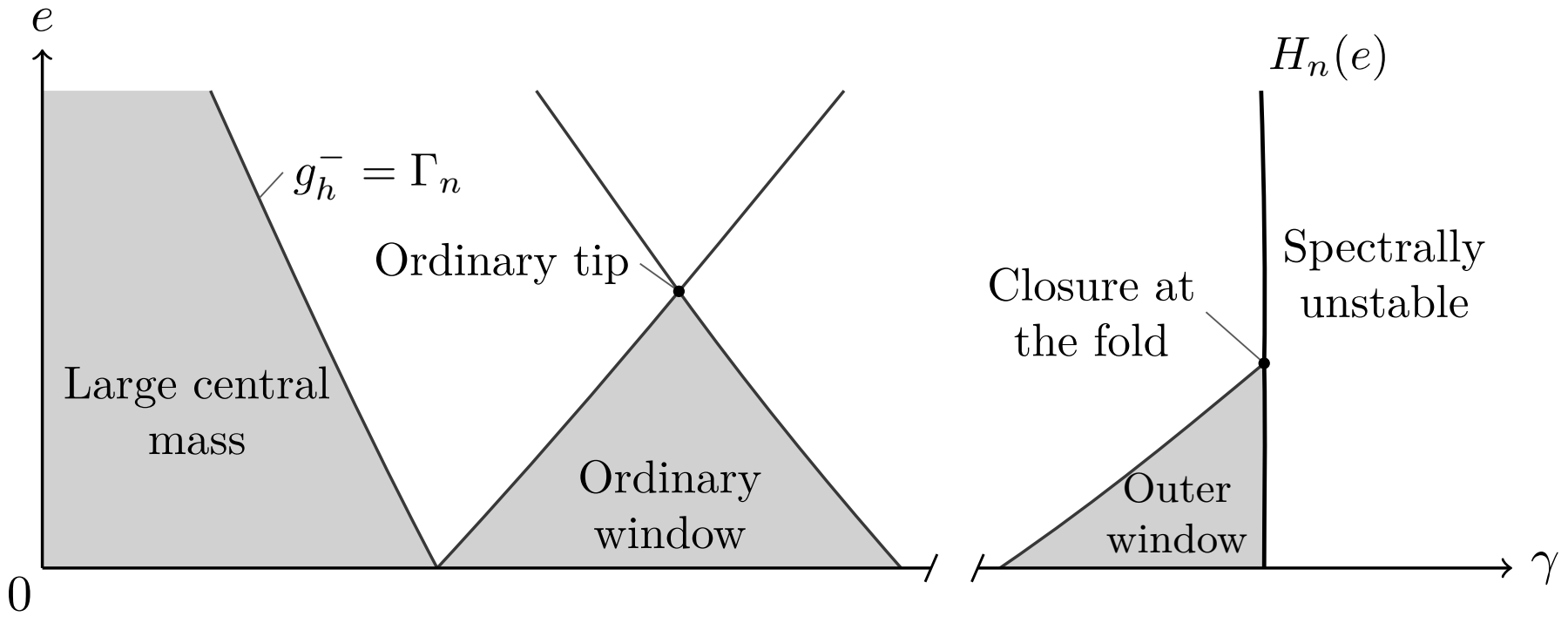
\begin{figure}[htbp]
\centering
\begin{tikzpicture}[
  x=1.14cm,y=1.05cm,
  stable/.style={fill=black!18},
  edge/.style={draw=black!78,line width=.65pt},
  axis/.style={->,line width=.65pt},
  note/.style={font=\small,align=center,inner sep=2pt}
]
  \coordinate (A) at (4.24,2.00);
  \def\firstleft{(2.63,0) .. controls (2.03,1.23) and (1.45,2.66) .. (1.12,3.45)}
  \def\firstright{(2.63,0) .. controls (3.20,.67) and (3.72,1.32) .. (A)}
  \def\secondleft{(5.72,0) .. controls (5.17,.68) and (4.68,1.34) .. (A)}
  \fill[stable] \firstleft -- (0,3.45) -- (0,0) -- cycle;
  \fill[stable] \firstright
    .. controls (4.68,1.34) and (5.17,.68) .. (5.72,0) -- cycle;

  \draw[edge] \firstleft;
  \draw[edge] \firstright
    .. controls (4.61,2.48) and (4.94,2.92) .. (5.34,3.45);
  \draw[edge] \secondleft
    .. controls (3.90,2.51) and (3.58,3.01) .. (3.29,3.45);

  \draw[axis] (0,0) -- (0,3.75) node[above] {$e$};
  \node[below left,inner sep=2pt] at (0,0) {$0$};
  \node[note] at (1.03,1.14) {Large central\\mass};
  \node[note] at (4.18,.46) {Ordinary\\window};

  \node[note,fill=white] (first) at (2.24,2.86) {$g_h^- = \Gamma_n$};
  \draw[black!65,line width=.35pt] (first.west) -- (1.45,2.68);
  \node[note] (ord) at (3.06,2.20) {Ordinary tip};
  \draw[black!65,line width=.35pt] (ord.east) -- (A);
  \fill (A) circle[radius=1.25pt];

  \begin{scope}[xshift=.75cm]
  \coordinate (B) at (7.48,1.48);
  \def\secondright{(5.72,0) .. controls (6.42,.52) and (6.96,1.01) .. (B)}
  \fill[stable] \secondright
    .. controls (7.49,.94) and (7.48,.42) .. (7.48,0) -- cycle;
  \draw[edge] \secondright;
  \draw[black,line width=.9pt] (7.48,0)
    .. controls (7.48,.42) and (7.49,.94) .. (B)
    .. controls (7.49,2.02) and (7.48,2.80) .. (7.46,3.45);

  \node[note,font=\footnotesize] at (6.90,.40) {Outer\\window};
  \node[note,above right] at (7.44,3.45) {$H_n(e)$};
  \node[note] at (8.28,2.13) {Spectrally\\unstable};
  \node[note] (cap) at (6.33,1.85) {Closure at\\the fold};
  \draw[black!65,line width=.35pt] (cap.east) -- (B);
  \fill (B) circle[radius=1.25pt];
  \end{scope}
  \draw[line width=.65pt] (0,0) -- (5.92,0);
  \draw[axis] (6.23,0) -- (9.79,0) node[right] {$\gamma$};
  \draw[line width=.55pt] (5.88,-.10) -- (5.96,.10)
                          (6.19,-.10) -- (6.27,.10);
\end{tikzpicture}
\caption{Schematic near-circular stability diagram in scaled inverse central
  mass \(\gamma=n^3/m\) and eccentricity \(e\). Shading shows the linearly
  stable interiors. An ordinary window closes where two neighboring
  half-frequency tongues meet. In the configuration shown, the outer window
  closes at the terminal Maxwell fold \(H_n\). The break in the horizontal
  axis omits intermediate tongues and windows.}
\label{iv:window-schematic}
\end{figure}

Figure~\ref{iv:window-schematic} in Section~\ref{iv-win-section} illustrates
the ordering of the two edge families, each strictly ordered by the integer
mode. An ordinary window closes where the upper edge of one tongue meets the
lower edge of its neighbor, whereas the outermost window can instead terminate
against \(H_n(e)\), a configuration that occurs for infinitely many even
orders; Theorem~\ref{iv-win-windows} describes the individual intervals and
their boundary behavior. Writing \(e_{\rm last}(n)\) for the supremum of
positive eccentricities that admit an additional open interval of linear
stability at \(m<b_n(e)\), we obtain, for all sufficiently large \(n\),
\[
 e_{\rm last}(n)=L/n+O(n^{-2}),\qquad L\approx0.73774,
\]
and show that \(e_{\rm last}(n)\) is also the largest eccentricity admitting
any subthreshold spectrally stable point (Theorem~\ref{iv-new:last}). Every
fixed closed subinterval of positive length in the ordinary-tip wave-number
range produces order \(n\) windows whose circular widths are of order \(1/n\)
and whose edges close at a speed bounded away from zero, giving heights of
order \(1/n\) by \eqref{iv-win-tip}, whereas at fixed lattice distance from
the terminal mode the spacing drops to order \(1/n^2\)
(Figure~\ref{iv:finite-windows}).

\paragraph{Global phase structure, collision scaling, and uniform enclosures.}
Theorems~\ref{iv:intro-finite}--\ref{iv:intro-last} give the main finite-ring
and limiting stability results, while Table~\ref{tab:iv-regimes} summarizes
the asymptotic and effective regimes across the paper.

\begin{table}[htbp]
\centering
\footnotesize
\setlength{\tabcolsep}{3pt}
\caption{Global stability regimes and thresholds of the planar elliptic Maxwell
ring (\(\gamma=n^3/m\), \(\Gamma_n(e)=n^3/b_n(e)\)).}
\label{tab:iv-regimes}
\begin{tabular}{@{}lll@{}}
\toprule
Regime & Main result & Location \\
\midrule
Terminal threshold (\(n\ge8\)) & Mode \(\lfloor n/2\rfloor\) sets \(b_n(e)\) for all \(0<e<1\) & Thm.~\ref{iv:intro-finite} (\S\ref{iv-fin:section}) \\
Elliptic Maxwell law (\(n\to\infty\)) & \(\Gamma_n(e)\to t_1(e)/q_*\) on compact \(K\subset(0,1)\); \(e=0\) jump & Thm.~\ref{iv:intro-limit} (\S\ref{iv-lim-section}) \\
Near-circular windows & Ordered tongues, unique closure, \(e_{\rm last}(n)=L/n+O(n^{-2})\) & Thm.~\ref{iv:intro-last}, \S\ref{iv-new:section} \\
Near-collision limit (\(e\uparrow1\)) & \(b_n(e)/n^3\asymp(1-e)^{-5/2}\) uniformly for large \(n\); hyperbolic band & \S\ref{iv-high:section} \\
Effective subthreshold exclusion & \((7/4,7/3)\times(0,1/n)\) (\(n\ge5000\)); \(0.98/n\le e<1\) (\(n\ge8\)) & \S\ref{iv:rectangle-sec}--\ref{iv:finite-section} \\
\bottomrule
\end{tabular}
\end{table}

At the collision end, Section~\ref{iv-high:section} derives the uniform
collision mass scaling \(b_n(e)/n^3\asymp(1-e)^{-5/2}\) by Lagrange comparison
and applies the singular collision Friedrichs criterion of \cite{HWasymptotics}
(alongside a direct twisted-boundary proof) to establish a band of spatial
frequencies carrying four expanding and four contracting multipliers in each
real block (Theorem~\ref{iv-high:band}). Combining this global control with the
near-circular analysis, Section~\ref{iv-new:section} establishes the
\(O(n^{-2})\) height law for \(e_{\rm last}(n)\) and encloses
\(0.73774438<L<0.73774442\) by integrating Euler's cosine product twice.
Section~\ref{iv:rectangle-sec} then combines these asymptotics with
two-singularity complex-time transport and cone monotonicity on
\(0.001\le e\le0.9\) (Proposition~\ref{iv:middle-transport}) to obtain the
uniform explicit enclosure for all \(n\ge5000\): whenever \(0<e<1\),
\(m<b_n(e)\), and every multiplier lies on the unit circle, one must have
\(7/4<\gamma<7/3\) and \(0<e<1/n\).
For related elliptic instability results for strictly concave four-body
relative equilibria, see \cite{HWconcave}.

\paragraph{Effective finite-order refinements.}
In Section~\ref{iv:finite-section}, Proposition~\ref{iv:finite-middle}, and
Appendix~\ref{iv:finite-proof-app}, we combine the same two-pole transport
method with analytic small-mass comparisons and rigorous interval enclosures
in the sense of Tucker \cite{Tucker2011} (with verification programs provided
in \texttt{anc/}). This establishes subthreshold instability for
\(0.98/n\le e<1\) and every \(n\ge8\) (sharpened to \(0.7398/n\) for
\(n\ge5000\)), real-analyticity and one-sided exclusion for the interpolated
ordinary tip curve when \(n\ge48\), and an octagonal stability window reaching
\(8e>L\) whose interpolated tip curve terminates in a semicubical cusp.

\section{The last stable interval of a finite ring}\label{iv-fin:section}

Place \(n\) particles of equal mass \(\mu\) at the vertices of a regular
polygon and a particle of mass \(M\) at its center, and study the planar
essential return map along the elliptic homographic orbit after removing
translations and the Kepler block. Throughout this section \(n\ge8\), and we
write
\[
 m=M/\mu,\qquad \rho=n/m,\qquad \gamma=n^3/m=n^2\rho,
 \quad h=\lfloor n/2\rfloor,\quad p(t)=1+e\cos t ,
\]
where \(t\) is true anomaly. Setting \(\vartheta_j=2\pi j/n\) and
\(d_j=2\sin(\pi j/n)\), define
\begin{equation}\label{iv-fin:sums}
 \nu=\sum_{j=1}^{n-1}\frac1{2d_j},\qquad
 Q_\ell=\sum_{j=1}^{n-1}
 \frac{\cos\vartheta_j-\cos(\ell\vartheta_j)}{2d_j^3},
 \qquad \tau=(m+\nu)^{-1},
\end{equation}
reading indices on \(Q\) modulo \(n\) so that \(Q_{-\ell}=Q_\ell\). We call
a return map \emph{linearly stable} when every multiplier has unit modulus
and is semisimple, and \emph{spectrally stable} when all multipliers have
unit modulus, denoting by \(b_n(e)\) the left endpoint of the unbounded
interval of linear stability.

\subsection{The physical forms}
In the normalization of Hu, Long, and Ou
\cite[\S2, modal Hessians and Theorem~2.3, and \S3.1]{HLO}, one
representative of mode \(\ell\) has two complex position coordinates solving
\begin{equation}\label{iv-fin:ode}
 L_\ell w=-w''+2iZw'+p^{-1}H_\ell w=0,\qquad
 Z=\operatorname{diag}(1,-1),\qquad H_\ell=
 \begin{pmatrix}a_\ell&c_\ell\\c_\ell&b_\ell\end{pmatrix},
\end{equation}
where \(a_\ell=3/2+A_\ell\tau\), \(b_\ell=3/2+B_\ell\tau\), and, with
\(D=4\nu-\cot(\pi/(2n))\),
\begin{equation}\label{iv-fin:coeff}
\begin{array}{c|ccc}
 &A_\ell&B_\ell&c_\ell\\ \hline
 \ell=1 &(n-\nu)/2&(D-\nu)/2&3\tau\sqrt{m(m+n)}/2\\[2pt]
 2\le\ell\le h&Q_{\ell-1}&Q_{\ell+1}&3\tau(m-2Q_\ell)/2 .
\end{array}
\end{equation}
Explicitly, starting from \(-x''-2Jx'+p^{-1}Rx=0\) with \(J(x,y)=(-y,x)\)
on each real plane, take \((x_1-ix_2,x_3+ix_4)\) in mode one and expand
\((x_1-ix_3,x_2-ix_4)\) in the circular basis
\((1,i)/\sqrt2,(1,-i)/\sqrt2\) in higher modes. In the first pair of
higher-mode coordinates, the unshifted diagonal entries are
\(P_\ell-3Q_\ell+2m\) and \(P_\ell+3Q_\ell-m\) with upper off-diagonal
entry \(iS_\ell\), where
\[
 P_\ell=\sum_{j=1}^{n-1}\frac{1-\cos(\ell\vartheta_j)\cos\vartheta_j}{2d_j^3},
 \qquad S_\ell=\sum_{j=1}^{n-1}\frac{\sin(\ell\vartheta_j)\sin\vartheta_j}{2d_j^3}.
\]
Adding the identity after dividing by \(m+\nu\) yields
\eqref{iv-fin:coeff}, since \(P_\ell\pm S_\ell=\nu/2+Q_{\ell\pm1}\) and
\(4P_1=D\). For even \(n\), the terminal position has two real coordinates,
and complexifying it in the same circular basis yields \eqref{iv-fin:coeff}
with \(Q_{h+1}=Q_{h-1}\); every other block is the realification of its
representative, with complexified return \(M_\ell\oplus\overline{M_\ell}\)
where \(M_\ell\) is the four-dimensional return of \eqref{iv-fin:ode}.

For \(\omega=\exp(i\theta)\), let \(H^1_\omega\) be the form domain on
\((0,2\pi)\) of two-component complex functions obeying
\(w(2\pi)=\omega w(0)\), and let \(H^2_\omega\) be the operator domain
imposing the same twist on \(w'\); for every \(0\le e<1\), these regular
self-adjoint problems have compact resolvent (all dimensions being counted
over \(\C\)). Passing to the congruent operator
\(\widehat L_\ell=p^{1/2}L_\ell p^{1/2}\) preserves index and nullity.
Notice that
\[
 P_\pm=p^{1/2}(-\partial_t^2\pm2i\partial_t+1/p)p^{1/2}
\]
are nonnegative for every twist: gauging the test function by \(\exp(\pm it)\)
yields the scalar form of \(-\partial_t^2-1+1/p\), whose value on \(f\) is
\(\int_0^{2\pi}p^2|(f/p)'|^2\,dt\) by \(-p''-p+1=0\) and boundary
cancellation. Thus
\begin{equation}\label{iv-fin:weighted}
 \widehat L_\ell=
 \begin{pmatrix}
 P_++1/2+A_\ell\tau&c_\ell\\
 c_\ell&P_-+1/2+B_\ell\tau
 \end{pmatrix}.
\end{equation}
At \(\tau=0\), every block has \(H_K=\tfrac32\left(\begin{smallmatrix}1&1\\1&1\end{smallmatrix}\right)\),
which the circular basis identifies with the real Kepler stiffness
\(\operatorname{diag}(3,0)\). By the Kepler spectrum of
\cite[Lemma~3.4 and the display immediately preceding Lemma~4.9]{HLO}
(proved directly via Kepler solutions and circular Fourier modes in
Lemmas~\ref{iv-high:period} and~\ref{iv-high:ap}), the periodic form is
nonnegative with nullity three and the antiperiodic form has index two and
zero nullity. Since the first-order coefficient in \((w,w')\) is traceless,
the return has determinant one, and three periodic solutions force all four
Kepler multipliers to equal one; hence the nonperiodic twists form a
connected set of invertible Kepler problems of index two (with continuity in
the twist following via the gauge \(w(t)=\exp(i\theta t/(2\pi))v(t)\) onto
the periodic domain).

\begin{lemma}[Monotonicity of the polygonal sums]\label{iv-fin:sums-order}
For \(n\ge8\), one has \(0=Q_1<Q_2<\cdots<Q_h\), \(\nu/n>7/20\), and
\(Q_3>\max(A_1,B_1)\).
\end{lemma}
\begin{proof}
Set \(p_k(s)=n^{-1}\sum_{j=0}^{n-1}e^{-sd_j^2}\cos(k\vartheta_j)\) with
\(d_0=0\), which are the heat kernels of the cycle
(\(p_k'=p_{k-1}-2p_k+p_{k+1}\)). The vector \(y_k=p_k-p_{k+1}\)
(\(0\le k<h\)) starts from the first coordinate vector, with generator having
adjacent entries \(1\), interior diagonal \(-2\), first diagonal \(-3\),
and last diagonal \(-3\) for even \(n\) and \(-2\) for odd \(n\) by
reflection. Adding \(3I\) produces a nonnegative matrix whose \(k\)th power
connects the first coordinate to the \((k+1)\)st, giving
\(y_k(s)\ge e^{-3s}s^k/k!>0\) for \(s>0\); the gamma integral for
\(d_j^{-3}\) (with the zeroth Fourier term canceling prior to integration)
then yields
\[
 Q_{k+1}-Q_k=\frac{n}{2\Gamma(3/2)}
 \int_0^\infty s^{1/2}(p_k(s)-p_{k+1}(s))\,ds>0 .
\]

For \(f(x)=\csc(\pi x)\), strict convexity at
\(j/n=(1-j/n)j/(n+1)+(j/n)(j+1)/(n+1)\) gives upon summing
\(\sum_{j=1}^{n-1}f(j/n)<(1-1/n)\sum_{j=1}^n f(j/(n+1))\); thus \(\nu/n\)
increases with \(n\), and at \(n=8\) equals
\((1+2\sqrt2+2\sqrt{8+4\sqrt2})/32>7/20\). Putting \(x=\pi/(2n)\),
expanding the numerator in \eqref{iv-fin:sums} and summing the first and
third odd sine harmonics gives \(Q_3=4\nu-\tfrac32\cot x-\tfrac12\cot(3x)\),
and \(\cot u<1/u\) yields
\[
 (Q_3-A_1)/n>43/40-10/(3\pi)>0,\qquad
 (Q_3-B_1)/n>7/8-7/(3\pi)>0 .
\]
\end{proof}

\subsection{Two mass crossings at each twist}
We call \(m>m_{*,\ell}\) the upper mass interval, where \(m_{*,1}=0\) and
\(m_{*,\ell}=2Q_\ell\) for \(\ell\ge2\).
\begin{lemma}[Two downward mass crossings]\label{iv-fin:mass}
At the reference mass \(m_{*,\ell}\), every twisted form is strictly
positive, and throughout the upper mass interval the periodic form is
strictly positive. At every nonperiodic twist, the total kernel dimension
of the mass crossings on the upper mass interval is two, and each crossing
is strictly downward as \(m\) increases.
\end{lemma}
\begin{proof}
For \(\ell\ge2\), \eqref{iv-fin:weighted} gives
\(\widehat L_*=\widehat L_\ell(m_{*,\ell})\ge I/2\), and affine dependence
on \(\tau\) combined with nonnegativity of the periodic Kepler endpoint yields
periodic positivity. At any nonzero kernel vector \(z\), the affine secant
identity gives
\begin{equation}\label{iv-fin:crossing}
 (\tau_*-\tau)\langle z,\partial_\tau\widehat L_\ell z\rangle
   =\langle z,\widehat L_* z\rangle>0 ,
\end{equation}
and since \(d\tau/dm=-\tau^2\), the nonperiodic index increases from zero
to two at the invertible Kepler endpoint, giving total signed crossing
dimension two.

For mode one, set \(A=A_1\), \(B=B_1\), \(X=P_++1/2\), and
\(g=c_1^2=\tfrac94(1-\nu\tau)(1+(n-\nu)\tau)\). Since
\(1/2+A\tau=(m+n)\tau/2>0\), Schur elimination of the first component
preserves index and kernel and transports the derivative on the kernel to
\[
 S(\tau)=P_-+1/2+B\tau-g(\tau)(X+A\tau)^{-1}.
\]
We claim \(S'\ge\kappa_n I\) with \(\kappa_n>0\). In the spectral variable
\(p_0\ge0\) of \(P_+\), put \(y=p_0+1/2\). When \(\nu<n/2\), differentiating
the bounded part gives
\[
 S'(0)=B-\frac{9(n-2\nu)}{4y}+\frac{9A}{4y^2},\qquad
 S''(\tau)=\frac{9\nu(n-\nu)p_0(p_0+n/(2\nu))}
                    {2(y+A\tau)^3}\ge0 ,
\]
and minimizing the quadratic in \(1/y\) gives
\(S'\ge B-9(n-2\nu)^2/(8(n-\nu))>0\); indeed, writing \(v=\nu/n\), we have
\((D-\nu)/n>3v-2/3\) and
\(4(1-v)(3v-2/3)-9(1-2v)^2=-48v^2+152v/3-35/3\ge14/75\) on
\(7/20\le v\le1/2\). When \(\nu\ge n/2\), we still have \(B>0\), while
\(dg/dm=9((2\nu-n)m+n\nu)/(4(m+\nu)^3)>0\); for \(\nu\le n\) the denominator
\(p_0+(m+n)\tau/2\) decreases weakly in \(m\), and for \(\nu>n\) writing
\(u=(m+n)\tau/2\) shows that \(g/(p_0+u)=\tfrac92 m\tau\,u/(p_0+u)\)
increases with \(m\), giving \(S'\ge BI\) in both cases (using only the
spectral resolution of \(P_+\)). Because the form is diagonal and positive
at \(m=0\) (as \(n,D>0\)) and its periodic Schur complement is nonnegative at
\(\tau=0\), integrating the derivative bound proves strict periodic
positivity, and the Kepler nonperiodic endpoint gives the same crossing
count.
\end{proof}

\begin{lemma}[Simplicity of the ground state and distinct crossings]\label{iv-fin:ground}
If \(0<e<1\), \(\omega\ne1\), and \(c\ne0\), then the lowest eigenvalue of
the Fourier form constructed below from \eqref{iv-fin:ode} is simple.
Consequently, for every physical mode, the two upper-interval mass crossings
at \(\omega\) are distinct and carry one-dimensional kernels.
\end{lemma}
\begin{proof}
Set \(d=\sqrt{1-e^2}\) and change angle via \(s(0)=0\), \(ds/dt=d/p(t)\),
so that \(s(2\pi)=2\pi\) and \(p(t(s))=d^2/(1-e\cos s)\). Multiplying the
physical form by \(d\), its Fourier matrix on \(k\in\mathbb Z+\theta/(2\pi)\)
has diagonal blocks \(k^2I-2dkZ+H\) and neighboring blocks \(-ek(k+1)I/2\)
on the domain \(\sum_k(1+k^2)|w_k|^2<\infty\). Multiplying both components by
\(\operatorname{sgn}k\) and reversing the sign of one component if \(c>0\)
makes every horizontal and vertical off-diagonal entry strictly negative on a
connected graph. Because taking coefficientwise moduli can only decrease the
form while preserving its domain and norm, the modulus of any ground state is
again a ground state; if any coordinate vanished, the eigenvalue equation
would force all neighbors and hence all coordinates to vanish, so two
independent ground states could not exist.

At the first mass crossing, the form is nonnegative with nontrivial kernel,
and since the angular change of variables is a congruence, that kernel is
one-dimensional. Because the crossing is strictly downward, precisely one
dimension remains by Lemma~\ref{iv-fin:mass}, proving both claims (including
for the complexified even terminal real block).
\end{proof}

\subsection{The phase of the last collision}
Let \(v_\ell(e,\theta)<u_\ell(e,\theta)\) be the two mass roots of
Lemma~\ref{iv-fin:ground}, separating the upper mass interval into regions of
index zero, one, and two. For \(0<e<1\), both roots are real-analytic in
\((e,\theta)\) on \(0<\theta<2\pi\) because a simple eigenvalue on the gauged
fixed domain is analytic with nonzero mass derivative; moreover, both tend
to infinity as \(\theta\to0,2\pi\) (since a bounded sequence approaching a
periodic end would yield a periodic kernel at or above the reference mass,
which also excludes bounded roots uniformly as \(e\) varies near any fixed
\(e_0\in(0,1)\)).

\begin{lemma}[Unique minimizing phase and stability threshold]\label{iv-fin:phase}
Put \(\mathfrak b_\ell(e)=\min_{0<\theta<2\pi}u_\ell(e,\theta)\). There is
a unique minimizing phase, and the minimum is nondegenerate, with both
depending real-analytically on \(e\in(0,1)\). The mode is linearly stable
for \(m>\mathfrak b_\ell(e)\), has one Jordan block of size two and two
other simple unit multipliers at \(m=\mathfrak b_\ell(e)\), and admits a
multiplier outside the unit circle on an open mass interval immediately
below \(\mathfrak b_\ell(e)\).
\end{lemma}
\begin{proof}
At any mass above \(\mathfrak b_\ell(e)\), the periodic index is zero and
the index at a minimizing angle \(\theta_*\) is two (both twists being
invertible). Along each of the two open arcs between \(1\) and
\(e^{i\theta_*}\), the absolute index jump is two and is bounded above by the
sum of the twisted kernel dimensions (by continuity of the remaining
eigenvalues); since twisted kernels correspond via initial data to
eigenspaces of the return matrix, their dimensions over the two disjoint
arcs sum to at least four, exhausting the state space and proving linear
stability.

Fix \(e\) and set \(\chi(z,m)=\det(zI-M_\ell)\). Differentiating
\(\chi(e^{i\theta},u_\ell(e,\theta))=0\) at \(\theta_*\) yields
\(\partial_z\chi(e^{i\theta_*},\mathfrak b_\ell)=0\); meanwhile, \(v_\ell\)
lies below \(\mathfrak b_\ell\) at \(\theta_*\) and tends to infinity at
both ends, supplying at least two additional unit roots, one on either side.
Since \(\deg\chi=4\), the root \(e^{i\theta_*}\) is exactly double and the
other two are simple, ruling out any second minimizing angle (which would
force a second double root distinct from the two lower-graph roots). By
Lemma~\ref{iv-fin:ground}, the double eigenspace is one-dimensional. On an
arc around \(e^{i\theta_*}\) where the lower graph remains strictly lower,
there is no unit root for masses just below \(\mathfrak b_\ell\), so the
double cluster persists as two off-circle roots; since the Hermitian
Wronskian \(w^*v'-w'^*v-2iw^*Zv\) of \eqref{iv-fin:ode} is conserved and
nondegenerate and \(\det M_\ell=1\), the roots come in conjugate-reciprocal
pairs, forcing one outside the unit circle. Finally,
\(F(\theta,m)=e^{-2i\theta}\chi(e^{i\theta},m)\) is real; at the double
point \(F_{\theta\theta}\ne0\) and
\(F_m\,\partial_\theta^2u_\ell=-F_{\theta\theta}\), proving nondegeneracy
and \(F_m\ne0\), so the analytic implicit function theorem applied to
\(F=F_\theta=0\) (together with compact localization of the minimum)
completes the proof.
\end{proof}

For even \(n\), reality of the terminal return in its original coordinates
makes complex conjugation exchange the upper mass graphs at \(\theta\) and
\(2\pi-\theta\), so uniqueness forces \(\theta_*=\pi\). For odd \(n\), the
next lemma separates the collision phase from \(\pm1\).

\begin{lemma}[Nonreal trace and antiperiodic simplicity]\label{iv-fin:trace}
Suppose \(0<e<1\), \(a,b>0\), \(c>0\), \(a\ne b\), and
\(T=3(a-b)^2+6(a+b)-4c^2-9\ne0\). Then the trace of the complex return of
\eqref{iv-fin:ode} with
\(H=\left(\begin{smallmatrix}a&c\\c&b\end{smallmatrix}\right)\) has nonzero
imaginary part, so any antiperiodic multiplier is algebraically simple.
\end{lemma}
\begin{proof}
Putting \(z=e^{it}\), \(D_z=z\partial_z\), and \(f(z)=2z/(ez^2+2z+e)\)
converts \eqref{iv-fin:ode} into \((D_z^2-2ZD_z)w=-f(z)Hw\), with interior
singularities \(0\) and \(r=(-1+\sqrt{1-e^2})/e\). Choosing a common base
point on \((r,0)\) with real stems conjugates the physical loop to the
product of two positively oriented local loops reversed by complex
conjugation, so the return is similar to \(\exp(iA)(I+iB)\) with real
nilpotent matrices satisfying \(A^3=B^2=0\), as verified below.

In the eigenbasis \((e_2,-2e_2),(e_1,0),(e_2,0),(e_1,2e_1)\) of \((w,D_zw)\)
at \(z=0\) with exponents \(\Lambda=\operatorname{diag}(-2,0,0,2)\), a
fundamental matrix has the form \(P(z)z^\Lambda\exp(N\log z)\) with
\(P(0)=I\); letting \(E\) be the eigenbasis matrix, the analytic coefficient
of \(D_z\) is \(\Lambda+\sum_{j\ge1}C_jz^j\) with
\(C_j=E^{-1}\left(\begin{smallmatrix}0&0\\-[z^j]f\,H&0\end{smallmatrix}\right)E\),
\([z]f=2/e\), and \([z^2]f=-4/e^2\). Only exponent differences \(2\) and
\(4\) resonate, and computing \((P_1)_{ij}=(C_1)_{ij}/(1-\Lambda_i+\Lambda_j)\)
and extracting the \(\Lambda_i-\Lambda_j=2\) entries of \(C_2+C_1P_1\) gives
the resonance blocks from \(-2\) to \(0\) and from \(0\) to \(2\)
(cf.\ \cite[Proposition~6.4]{HWmultiplicity}):
\[
 U=-\frac{2}{3e^2}\binom{c(a-3b+3)}{3b^2-3b-c^2},\qquad
 V=-\frac{2}{3e^2}\begin{pmatrix}3a^2-3a-c^2&c(3a-b-3)\end{pmatrix},
\]
while the order-\(4\) resonance contributes only to the bottom-left entry of
\(N\) (above order four, linear growth of homological denominators yields a
convergent gauge via the standard majorant). In particular,
\(N^2=KE_{41}\) with \(K=VU=4c(a-b)T/(9e^4)\). Letting
\(u=z^2(e_1+O(z))\) be the highest solution and \(v=z^2(e_2+O(z))\) be the
highest solution of the dual equation (with \(Z\) replaced by \(-Z\)), the
bilinear pairing \(W(v,w)=v^TD_zw-(D_zv)^Tw-2v^TZw\) is constant and
evaluates at \(0\) to give the coefficient \(\ell(w)=-W(v,w)/2\) of
\(z^{-2}e_2\), so \(A^2=(2\pi)^2K\,u\otimes\ell\) in the common fiber.

At \(z=r\), the residue in \((w,D_zw)\) has only the lower-left block
\(-H/\sqrt{1-e^2}\), which squares to zero and equals the connection under
an analytic gauge equal to \(I\) at \(r\). Hence \(Bu\) has zero limiting
position and limiting second component \(-2\pi H u(r)/\sqrt{1-e^2}\), so
evaluating the pairing gives the trace formula (as in
\cite[Proposition~6.4]{HWmultiplicity})
\begin{equation}\label{iv-fin:trace-formula}
 \operatorname{tr}(A^2 B)=(2\pi)^2K\ell(Bu)
 =\frac{4\pi^3K}{\sqrt{1-e^2}}\,v(r)^THu(r).
\end{equation}
On \(0<x=-z<-r\), putting \(k(x)=2/[x(ex^2-2x+e)]>0\) yields
\((u_1'/x)'=(k/x)(au_1+cu_2)\) and \((x^3u_2')'=x^3 k(cu_1+bu_2)\);
from \(u_1\sim x^2\), \(u_2=O(x^3)\) (with positive leading coefficient),
integration keeps both components positive and increasing up to \(x=-r\),
and the dual equations with \(v_2\sim x^2\) give the same positivity,
making \(v(r)^THu(r)>0\). Because \(A,B\) are real nilpotents,
\(\operatorname{Im}\operatorname{tr}M=-\operatorname{tr}(A^2B)/2\ne0\), and
writing the self-inversive characteristic polynomial as
\(z^4-s_1z^3+s_2z^2-\bar s_1z+1\) (\(s_2\in\mathbb R\)) gives
\(\chi'(-1)=-2i\operatorname{Im}s_1\ne0\) whenever \(\chi(-1)=0\).
\end{proof}

\begin{theorem}[The final mass threshold]\label{iv-fin:threshold}
For every \(n\ge8\) and \(0<e<1\), the terminal mode \(h\) strictly
determines the last stable interval:
\[
 b_n(e)=\mathfrak b_h(e)>\max_{\ell<h}\mathfrak b_\ell(e).
\]
The essential planar return is linearly stable for \(m>b_n(e)\), spectrally
stable and defective at \(m=b_n(e)\), and spectrally unstable immediately
below \(b_n(e)\). For odd \(n\), the terminal collision occurs at a unique
nonreal phase in the selected representative (with the conjugate phase in
its conjugate representative) and \(b_n(e)<u_h(e,\pi)\), whereas for even
\(n\) it occurs at \(-1\), \(b_n(e)=u_h(e,\pi)\), and the entire interval
\(v_h(e,\pi)<m<u_h(e,\pi)\) is spectrally unstable. In each terminal
representative, the threshold return has a single Jordan block of size two
and two other simple unit multipliers, and for fixed \(n\),
\(b_n(e)\to\infty\) as \(e\uparrow1\).
\end{theorem}
\begin{proof}
On \(m>2Q_h\), Lemma~\ref{iv-fin:sums-order} and \(\sqrt{m(m+n)}>m\) give
\(c_\ell>c_h>0\) for every \(\ell<h\), and we claim that on every common
twisted domain,
\begin{equation}\label{iv-fin:strict-order}
 \widehat L_h/c_h-\widehat L_\ell/c_\ell\ \ge\ \epsilon_{\ell,m} I,
 \qquad \epsilon_{\ell,m}>0 .
\end{equation}
Dividing by \(c_\ell\) equates all off-diagonal entries. For odd \(n\),
the terminal shifts \((Q_{h-1},Q_h)\) dominate all other shifts
componentwise by Lemma~\ref{iv-fin:sums-order} (and likewise for the even
terminal pair \((Q_{h-1},Q_{h-1})\) against mode one), with positive
terminal constants \(1/2+Q_{h\pm1}\tau\); for the remaining even-mode
comparisons, writing \(\Delta=Q_h-Q_{h-1}>0\), the numerator of the second
diagonal difference is bounded below by \((c_\ell-c_h)/2-c_h\tau\Delta>0\)
because \(c_\ell-c_h\ge3\tau\Delta\) and \(c_h<3/2\), while the
nonnegative terms \(P_\pm\) preserve the strict gap. Since at the terminal
minimum there exist one negative and one null direction, their span is
strictly negative in every other block, placing every other upper root
strictly below \(b_n\) at that twist; Lemma~\ref{iv-fin:phase} then yields
the upper-side and edge statements. For odd \(n\), \(a,b\ge3/2\) are
distinct and \(0<c_h<3/2\), giving \(T>0\) in Lemma~\ref{iv-fin:trace} and
excluding \(-1\) as the double phase (while periodic positivity excludes
\(+1\)).

For even \(n\), phase symmetry gives \(\theta_*=\pi\). Moreover,
\(\det(M_h+I)\) has a simple mass zero at \(u_h(e,\pi)\): if its derivative
vanished at this rank-three matrix, the adjugate formula would put
\(M_h'x\in\operatorname{ran}(M_h+I)\) for a generator \(x\) of its kernel,
and differentiating the solution starting at \(x\) and adjusting initial
data would produce an antiperiodic solution of
\(L_h v=-(\partial_m L_h)w\) at the crossing, contradicting
\eqref{iv-fin:crossing} upon pairing with \(w\). Because \(\det(M_h+I)>0\)
above \(u_h(e,\pi)\) by real-conjugate pairing of unit roots without \(-1\),
it stays negative throughout \((v_h(e,\pi),u_h(e,\pi))\), forcing a real
root of \(\chi\) below \(-1\).

Finally, to exclude bounded threshold masses as \(e\uparrow1\), note that
on any compact interval \([2Q_h,R]\), the terminal stiffness interpolates
in \(\tau\) between \(H_*>0\) and \(H_K\ge0\) with weight on \(H_*\)
bounded away from zero, giving \(\widehat L_h\ge(\tau/\tau_*)I/2\)
uniformly for \(e<1\) on the periodic weighted form. If a sequence of
twisted kernels existed there as \(e_j\uparrow1\), placing the collision at
zero with \(p_j=1-e_j\cos t\) and normalizing \(\|w_j\|_{L^2}=1\) would
give \(\|w_j'\|^2+\delta\int|w_j|^2/p_j\le2\|w_j'\|\) by integration by
parts. A subsequence would converge weakly in \(H^1\) and strongly in \(L^2\)
to a nonzero \(w\), with vanishing endpoint traces by Fatou's lemma; after
extracting a limiting mass, the equation and the uniform physical lower
bound \(L_h\ge(\tau/\tau_*)/(2p_j)\) would pass to the limit on compactly
supported tests and extend to \(H_0^1\) by Hardy's inequality, ruling out a
nontrivial kernel and hence forcing \(b_n(e)\to\infty\).
\end{proof}

\subsection{The circular edge}
At \(e=0\), the autonomous problem obeys a separate stability criterion that
explains why the final interval need not exhaust the stable set for small
positive eccentricities; following Roberts \cite{Roberts}, we give a
frequency characterization adapted to the comparison \eqref{iv-fin:strict-order}.

\begin{proposition}[Circular threshold and near-circular subthreshold stability]\label{iv-fin:circular}
The terminal block strictly determines \(b_n(0)\). For even \(n\),
\(b_n(0)<\lim_{e\downarrow0}b_n(e)\), and there exists an open mass
interval strictly below \(b_n(e)\) on which the entire ring is linearly
stable for all sufficiently small \(e>0\).
\end{proposition}
\begin{proof}
In a mode with coefficients \(a,b,c\), the Fourier matrix at real frequency
\(k\) and its determinant are
\begin{equation}\label{iv-fin:quartic}
 \begin{aligned}
 G(k)&=\begin{pmatrix}k^2-2k+a&c\\c&k^2+2k+b\end{pmatrix},\\
 P(k)&=k^4+(a+b-4)k^2+2(a-b)k+ab-c^2 .
 \end{aligned}
\end{equation}
An eigenfrequency $k$ yields the return multiplier $e^{2\pi i k}$. For the
terminal mode, $G$ is positive at its decoupled reference for every $k$, and
in the Kepler limit has positive trace and determinant $k^2(k^2-1)$;
interpolation thus gives positivity at $k=0$ and $|k|\ge1$ throughout the
finite upper interval. On each of $(-1,0)$ and $(0,1)$, a negative direction
at fixed $k$ persists as $m$ increases by affinity from the positive
reference. Defining $r_-,r_+$ as the first upper masses where $G(k)$ acquires
a zero on $(-1,0)$ and $(0,1)$, respectively, endpoint positivity,
compactness in $k$, and strict determinant negativity of the Kepler matrix
on both intervals show that both masses exist and are attained in the
interior. For $m>R=\max(r_-,r_+)$, testing a negative direction between the
positive endpoints gives two distinct real roots on each interval, yielding
four distinct eigenfrequencies and hence a diagonalizable generator and
return even if frequencies agree modulo integers. Just below $R$, one
interval lacks real roots; since all real roots would have to lie on the
other side of zero while their sum vanishes, some frequency is nonreal and
the mode is unstable. At $m=R$, all frequencies remain real by continuity,
while any interior multiple frequency in the critical interval has a
one-dimensional kernel because $c_h>0$, whose Jordan chain persists under
exponentiation.

At $m=R$, the terminal block has a nonpositive direction on each interval,
so evaluating \eqref{iv-fin:strict-order} on those Fourier vectors gives a
strictly negative direction on each interval for every other block (since
their integer-frequency matrices at $-1,0,1$ are positive by
Lemma~\ref{iv-fin:mass}). By the affine reference argument (or Schur order
for mode one), both negative directions persist at nearby lower masses and
at all higher masses, ensuring four distinct real frequencies in every other
block and proving strict terminal dominance.

For even $n$, setting $d_0=3/2+Q_{h-1}\tau$ gives $a=b=d_0$, and the
discriminant of $P$ as a quadratic in $k^2$ is $4[c_h^2-4(d_0-1)]$, whose
bracket increases strictly with $m$ above $2Q_h$ from negative to positive
and vanishes at $R$. For the antiperiodic twist, the circular upper-interval
roots are counted directly at $k=\pm1/2$, where the determinant changes from
positive at the reference to negative at the Kepler endpoint; by evenness in
$k$, the two roots coincide and exhaust multiplicity two at a mass $m_c$.
Since the antiperiodic indices immediately below and above $m_c$ are zero
and two, continuity brackets both mass roots for $e>0$ near $m_c$, giving
$u_h(e,\pi)\to m_c$. At $m_c$,
\[
 d_0+\tfrac14=\sqrt{1+c_h^2}<\sqrt{13}/2<2,\qquad
 P'(1/2)=2d_0-\tfrac72<0,
\]
supplying a negative direction on each half-axis at $m_c$ and slightly
below, whence $R<m_c$.

Finally, for $m>R$, any coincidence modulo integers within a single sector
would require roots of \eqref{iv-fin:quartic} differing by $1$. The
resultant of $P(k)$ and $P(k+1)$ is analytic in $m$ and does not vanish
identically: at the sector's decoupled reference, $P$ factors as
$((k-1)^2+d_+-1)((k+1)^2+d_--1)$ with $d_\pm>1$, so all roots have real
part $\pm1$ and none differ by $1$ (and for mode one $c$ enters through
$c^2$, extending the analytic comparison to $m=0$). Thus the finitely many
sectors share a common compact mass interval of positive length in $(R,m_c)$
where each carries only simple unit multipliers; conjugate-reciprocal
symmetry preserves isolated simple unit roots on the circle under small real
perturbations, and compactness yields simultaneous linear stability there
for small $e>0$, strictly below $b_n(e)\to m_c$.
\end{proof}
\begin{proposition}[Persistence of finite-ring windows]\label{iv:finite-open}
For each integer \(n\ge8\), there are a closed interval \(I_n\) of
positive length and a \(\delta_n>0\) such that, for \(0<e<\delta_n\),
every \(m\in I_n\) lies strictly below \(b_n(e)\) and the ring is
linearly stable.
\end{proposition}
\begin{proof}
For even \(n\), the assertion follows immediately from
Proposition~\ref{iv-fin:circular} by taking a compact subinterval of the open
interval constructed there. Suppose now that \(n=2h+1\ge9\), and set \(Q=Q_h\),
\(r=Q_{h-1}/Q\), \(v=\nu/Q\), and \(t=Q/(m+\nu)\). Because \(Q_{h+1}=Q_h\), the
terminal stiffness has diagonal entries \(3/2+rt,3/2+t\) and off-diagonal entry
\(3(1-(2+v)t)/2\), so on \(0<t<1/(2+v)\) its determinant increases strictly from
\(0\) to at least \(9/4\); choose the unique \(t\) for which this determinant
equals \(41/200\). Since \(0\le r\le1\), we have
\[
 41/200\ge (21/2)t-9t^2,\qquad t<1/50 ,
\]
as the quadratic on the right increases on \([0,1/2]\) and exceeds \(41/200\)
at \(t=1/50\). The resulting terminal frequency polynomial
\[
 P(k)=k^4-k^2+41/200+t\big((1+r)k^2-2(1-r)k\big)
\]
exceeds \(1/400\) for \(|k|\le1/2\) (since the bracket is at least \(-3/4\)),
falls below \(41/200-20/81+16/450<0\) at \(k=\pm2/3\), and is positive at
\(k=\pm1\), so it has four distinct real roots and any nonpositive Fourier
direction lies in \((-1,-1/2)\cup(1/2,1)\). Because these two intervals have
disjoint images modulo \(1\) and each frequency matrix has positive trace,
every twisted terminal form has at most one nonpositive eigenvalue, so its
second eigenvalue remains uniformly positive over the compact phase circle and
hence on a mass neighborhood for all sufficiently small \(e\); since
Lemma~\ref{iv-fin:phase} forces the minimizing terminal twist to have
nonpositive second eigenvalue at and above \(b_n(e)\), this entire neighborhood
lies strictly below \(b_n(e)\) for small positive \(e\).

At the two test frequencies \(k=\pm2/3\), the strict comparison of normalized
physical forms in the proof of Theorem~\ref{iv-fin:threshold} supplies a
negative direction in every lower mode at \(e=0\) as well, while the circular
comparison in Proposition~\ref{iv-fin:circular} makes their Fourier matrices
positive at \(-1,0,1\), so each mode possesses four distinct frequencies in
\((-1,1)\). The only possible coincidence modulo \(1\) within mode \(\ell\) is
detected by the resultant \(\operatorname{Res}_k(P_\ell(k),P_\ell(k+1))\), an
analytic function of mass that does not vanish at the decoupling reference of
that mode (as in the proof of Proposition~\ref{iv-fin:circular}). Avoiding the
finitely many isolated zeros of these resultants and choosing a nondegenerate
closed subinterval \(I_n\) in the complement, conjugate reciprocity preserves
the simple unit multipliers within each physical summand uniformly on \(I_n\)
for all sufficiently small real \(e\), while coincidences between distinct
physical summands preserve semisimplicity in the direct sum.
\end{proof}

\section{The elliptic Maxwell limit}\label{iv-lim-section}
On the inverse mass scale \(\gamma=n^2\rho=n^3/m\), increasing \(\gamma\)
decreases the central mass; write \(\Gamma_n(e)=n^3/b_n(e)\) for the
endpoint of the stable interval incident to \(\gamma=0\), using the
finite-ring threshold of Theorem~\ref{iv-fin:threshold}, and define
\begin{equation}
 q(x)=\frac1{8\pi^3}\sum_{j=1}^{\infty}\frac{1-\cos(2\pi j x)}{j^3},
 \qquad q_*=q(1/2)=\frac{7\zeta(3)}{32\pi^3}.
 \label{iv-lim-q}
\end{equation}
The limit is governed by a real two-position equation with \(p(s)=1+e\cos s\)
and \(J=\left(\begin{smallmatrix}0&-1\\1&0\end{smallmatrix}\right)\):
\begin{equation}
 L_{t,e}=-\partial_s^2-2J\partial_s+\frac{D(t)}{p(s)},
 \qquad D(t)=\operatorname{diag}(3-2t,4t).
 \label{iv-lim-operator}
\end{equation}
For \(|\omega|=1\), we work on \(L^2([0,2\pi];\mathbb C^2)\) with form
domain \(H^1_\omega\) and operator domain \(H^2_\omega\) (requiring
\(u(2\pi)=\omega u(0)\), and \(u'(2\pi)=\omega u'(0)\) in the operator
domain), referring to \(\omega=-1\) as antiperiodic.

\subsection{The two antiperiodic roots}\label{iv-fin:real-section}
\begin{lemma}[Simple antiperiodic roots in the limiting family]\label{iv-fin:real-simple}
Let $0<e<1$, $p(s)=1+e\cos s$, $J(x,y)=(-y,x)$, and
$D(t)=\operatorname{diag}(3-2t,4t)$. On the antiperiodic $H^2$ domain, the
family
\[
 \mathcal L_t=-\partial_s^2-2J\partial_s+D(t)/p(s)
\]
admits exactly two kernel parameters in $0<t<1/2$, each with
one-dimensional kernel (over $\mathbb R$ for the real operator and over
$\mathbb C$ for its complexification), and each eigenvalue crosses strictly
upward as $t$ increases.
\end{lemma}
\begin{proof}
Setting $C=2^{-1/2}\left(\begin{smallmatrix}1&1\\ i&-i\end{smallmatrix}\right)$
gives $C^*(-2J)C=2iZ$ and
\[
 C^*D(t)C=\begin{pmatrix}
 3/2+t &3/2-3t\\3/2-3t&3/2+t
 \end{pmatrix}.
\]
Because the constant unitary preserves the common antiperiodic domain on the
complexification and the off-diagonal coupling $3/2-3t$ is positive on
$(0,1/2)$, Lemma~\ref{iv-fin:ground} applies to the lowest eigenvalue in the
transformed Fourier form.

At $t=0$, the real Kepler operator has antiperiodic index two and zero
nullity \cite[Lemma~3.4 and the display before Lemma~4.9]{HLO}; at $t=1/2$,
its stiffness is $2I$, so either \eqref{iv-fin:weighted} with diagonal
shifts equal to $1$ or the scalar Picone identity after the periodic rotation
$u(s)=e^{-Js}v(s)$ yields strict positivity on every twist. At any nonzero
$u\in\ker\mathcal L_t$, affine dependence gives
\[
 (1/2-t)\langle u,(\partial_t\mathcal L_t)u\rangle
   =\langle u,\mathcal L_{1/2}u\rangle>0 ,
\]
so counted with kernel dimension, precisely two crossings occur between these
invertible endpoints (regular crossings being isolated and unable to
accumulate at the endpoints). Moving left from $t=1/2$, at the first crossing
the form is nonnegative, and since $0<e<1$ and $\operatorname{tr}D(t)=3+2t>2$,
\cite[Theorem~B]{HWmultiplicity} forces the antiperiodic kernel dimension to
be one (which also follows directly from Lemma~\ref{iv-fin:ground}, as zero
is the lowest eigenvalue of the congruent Fourier form). Exactly one
dimension remains for the second crossing, which must therefore occur at a
distinct parameter; for a real operator with real antiperiodic boundary
conditions, the complex kernel is the complexification of the real kernel,
fixing the real dimension as well.
\end{proof}
\begin{theorem}[The elliptic Maxwell law]\label{iv-lim-maxwell}
For every \(0<e<1\), the antiperiodic problem for \eqref{iv-lim-operator}
has exactly two roots \(0<t_1(e)<t_2(e)<1/2\) in \(0<t<1/2\), both simple
and real-analytic in \(e\). For every compact \(K\subset(0,1)\),
\[
 \sup_{e\in K}\left|\Gamma_n(e)-\frac{t_1(e)}{q_*}\right|\longrightarrow0 ,
\]
and there exists an integer \(N(K)\) such that for all \(n\ge N(K)\),
\(e\in K\), and \(m>0\), the planar essential system is linearly stable for
\(m>b_n(e)\), spectrally stable with a size-two Jordan block at
\(m=b_n(e)\), and spectrally unstable for \(m<b_n(e)\); in particular, the
critical ratio of total ring mass to central mass is
\((t_1(e)/q_*+o(1))/n^2\) uniformly on \(K\). Moreover, the two circular
constants are
\begin{align}
 t_A&=\frac{25-\sqrt{601}}{32},&
 t_R&=\frac{13-4\sqrt{10}}{18},\nonumber\\
 \lim_{e\downarrow0}\lim_{n\to\infty}\Gamma_n(e)
 &=\Gamma_A:=t_A/q_*=1.78606955\ldots,&
 \lim_{n\to\infty}\Gamma_n(0)
 &=\Gamma_R:=t_R/q_*=2.29865727\ldots .
 \label{iv-lim-circle}
\end{align}
\end{theorem}

\subsection{Sampling the spatial frequencies}
For every \(2\le\ell\le h\) (including the complexified even terminal
block), the three stiffness entries in the circular basis of
\eqref{iv-fin:coeff} depend on \(Q_{\ell-1},Q_\ell,Q_{\ell+1}\). Pairing
\(j\) with \(n-j\) in \eqref{iv-fin:sums} gives, uniformly in \(\ell\),
\begin{equation}
 n^{-3}Q_\ell=q(\ell/n)+O((1+\log n)/n^2),\qquad
 \nu=O(n\log n),
 \label{iv-lim-sampling}
\end{equation}
since for \(1\le j\le n/2\) and \(y=\pi j/n\), replacing \((y/\sin y)^3\)
and \(\cos(2y)\) by \(1\) costs \(O(1/(n^2j))\) per paired term while the
unpaired middle term and series tail cost \(O(n^{-2})\), and folding with
\(\sin y\ge 2y/\pi\) bounds \(\nu\). For \(0<x<1/2\) we have \(q'(x)>0\),
because for \(0<z<\pi\) absolute summability yields
\[
 \sum_{j\ge1}\frac{\sin(jz)}{j^2}
 =\int_0^\infty\frac{r e^{-r}\sin z}
 {1-2e^{-r}\cos z+e^{-2r}}\,dr>0 .
\]

If \(n\to\infty\), \(\gamma\to g\in[0,\infty)\), and \(\ell/n\to x\),
then \((a_\ell,b_\ell,c_\ell)\to(3/2+t,3/2+t,3/2-3t)\) with \(t=gq(x)\),
whose inverse circular polarization is \eqref{iv-lim-operator}. Every
\(t\in(0,gq_*)\) can be sampled by rounding \(nx\) for an interior \(x\),
while the terminal sector samples \(gq_*\). On compact \(\gamma\)-intervals,
differentiating the rational entries (with denominator \(1+\gamma\nu/n^3\))
shows that the terminal stiffness converges together with every fixed number
of \(\gamma\)-derivatives, so the Volterra equation and Gronwall's inequality
yield uniform convergence of the fundamental solution and its parameter
derivatives over a period for \(e\) in compact subsets of \([0,1)\).

\subsection{The first gap of the limiting equation}
At \(t=0\), the Kepler periodic form is nonnegative and the antiperiodic
form has negative index two and zero nullity \cite[Sections 3 and 4]{HLO};
at \(t=1/2\), \(D=2I\), and the periodic rotation \(u=\exp(-Js)v\) with
\(p''+p=1\) yields on every unit twist
\[
 \langle L_{1/2,e}u,u\rangle
  =\int_0^{2\pi}p^2|(v/p)'|^2\,ds+\int_0^{2\pi}|v|^2/p\,ds>0
 \qquad(u\ne0).
\]
Since these forms are closed with compact resolvent and depend affinely on
\(t\), the periodic form is strictly positive on \(0<t\le1/2\), and at any
antiperiodic zero
\begin{equation}
 (1/2-t)\langle\partial_t L_{t,e}u,u\rangle
   =\langle L_{1/2,e}u,u\rangle>0\qquad (0\ne u\in\ker L_{t,e}).
 \label{iv-lim-cross}
\end{equation}
On \(0<t<1/2\), \(D(t)\) is positive definite and nonscalar, so
Lemma~\ref{iv-fin:real-simple} bounds the nullity by one for \(0<e<1\);
hence each zero decreases the index by one, and the endpoint indices yield
precisely two distinct roots. Analytic perturbation of a simple eigenvalue
combined with \eqref{iv-lim-cross} gives local analytic graphs, which patch
across \(0<e<1\) by strict ordering.

For \(0<t<t_1(e)\), the periodic and antiperiodic indices are zero and two.
On each open arc between \(1\) and \(-1\), isolating the finitely many
crossings and continuing the complementary spectral projection in a periodic
gauge bounds the index variation by the sum of the twisted kernel
dimensions, which identify with eigenspaces of the return matrix; the two
arcs therefore account for all four algebraic dimensions, making every
multiplier semisimple on the unit circle. At \(t=t_1(e)\), a negative
antiperiodic direction persists for phases on both sides of \(-1\), forcing
another multiplier on each open arc starting from the positive periodic
form. Since the real symplectic characteristic polynomial has even algebraic
multiplicity at \(-1\) (by reciprocity, or via \(z^2P(z+z^{-1})\)), \(-1\)
is double with a single eigenvector while the other two multipliers are
simple and nonreal.

Let \(M(t)\) denote the limiting return. Then \(\det(M(t)+I)\) has nonzero
derivative at \(t_1\): since \(M+I\) has rank three, a vanishing derivative
and the adjugate formula would place \(M'w\in\operatorname{ran}(M+I)\) for
the antiperiodic initial vector \(w\), producing after variation and
initial-data adjustment an antiperiodic solution of
\(L_{t,e}v=-(\partial_tL_{t,e})u\) whose inner product with \(u\)
contradicts \eqref{iv-lim-cross}. Because \(\det(M+I)>0\) for \(t<t_1\) by
conjugate pairing of unit roots without \(-1\), it remains negative on
\(t_1<t<t_2\) (no further antiperiodic root intervening), forcing a real
root below \(-1\) together with its reciprocal.

\subsection{Excluding subthreshold windows at positive eccentricity}
Let \(e_j\to e\in(0,1)\) and \(n_j\to\infty\). For any fixed
\(g<t_1(e)/q_*\), the terminal antiperiodic forms on \(0\le\gamma\le g\)
converge to those of \eqref{iv-lim-operator}, all invertible of index two,
and compactness preserves this property on \([0,g]\) for large \(n_j\);
since \(gq_*<1/2\) implies \(m>2Q_h\), the phase comparison in
Theorem~\ref{iv-fin:threshold} places all positive masses on \([0,g]\) inside
the final stable ray. Conversely, if \(g>t_1(e)/q_*\), picking
\(t_1(e)<t'<\min(t_2(e),gq_*)\) yields a physical sector sampling
\(gq(x)=t'\) with a strictly expanding multiplier for all large \(j\) (even
along \(\gamma_j\to g\)). Bracketing from both sides forces
\(\Gamma_{n_j}(e_j)\to t_1(e)/q_*\), proving uniform convergence on compact
\(K\).

Two further arguments exclude subthreshold windows strictly beyond the
limiting threshold. At \(\Gamma=t_1(e)/q_*\), define the real-valued phase
function
\[
 F_n(\gamma,\theta)=e^{-2i\theta}
       \det(e^{i\theta}I-M_{n,h}(\gamma,e_j)),
\]
which is real on real arguments because each single complex sector has
conjugate-reciprocal symmetry from its conserved skew-Hermitian Wronskian
and determinant one from its traceless generator. Its limit satisfies
\(F_\gamma(\Gamma,\pi)\ne0\) (by \eqref{iv-lim-cross} and the adjugate
argument) and \(F_{\theta\theta}(\Gamma,\pi)\ne0\) (by exact double
multiplicity), yielding a local zero graph \(\gamma=g_0(\theta)\) with
\(g_0'(\pi)=0\) and \(g_0''(\pi)<0\) (since the pair leaves the circle for
\(\gamma>\Gamma\)) while the remaining two simple unit roots stay isolated.
Taking a closed arc about \(\pi\) on which \(g_0\) is strictly concave with
opposite endpoint slopes, \(C^2\) convergence and the implicit function
theorem preserve a unique such graph \(g_n\) for large \(n_j\); within a
smaller mass interval, continuity keeps two simple unit roots isolated and
confines the double cluster to this arc, so the finite terminal double root
at \(\Gamma_n(e_j)\) lies at the unique maximum of \(g_n\). Hence no unit
root remains in that cluster for \(\Gamma_n(e_j)<\gamma<\Gamma+\delta\)
with a uniform \(\delta>0\) for all sufficiently large \(j\) (including the
shifted collision phase of an odd ring).

Finally, suppose \(\gamma_j\to\infty\), allowing arbitrary positive masses.
Setting \(R^2=n^3/(m+\nu)=(\gamma^{-1}+\nu/n^3)^{-1}\to\infty\),
\eqref{iv-fin:coeff} shows that the terminal stiffness divided by \(R^2\)
has eigenvalues \(-A_n,B_n\) tending to \(-2q_*,4q_*\). Diagonalizing by a
constant unitary matrix and writing the equation in \((u,u'/R)\) gives the
generator
\[
 R\begin{pmatrix}0&I\\ \operatorname{diag}(-A_n,B_n)/p&0\end{pmatrix}+O(1).
\]
On \(0\le e\le E<1\), instantaneous diagonalization of the principal matrix
uses columns \((v,\lambda v)\) with coordinate vector \(v\) and
\(\lambda=\pm\sqrt{B_n/p},\,\pm i\sqrt{A_n/p}\), giving a uniformly bounded
periodic change of basis with bounded inverse and derivative. Letting \(y\)
be the expanding coordinate, \(z\) the other three, \(C\) a remainder bound,
and \(b>0\) a lower bound for \(\sqrt{B_n/p}\), on \(\|z\|\le|y|\) we have
\((|y|)'\ge(Rb-2C)|y|\) and on its nonzero boundary \((\|z\|)'\le2C|y|\)
(as the remaining three principal exponents have nonpositive real parts).
Whenever \(Rb>4C\), the cone is invariant and iterating full periods from
\((1,0)\) gives spectral radius at least \(\exp(2\pi(Rb-2C))>1\). Thus no
sequence of stable points with \(\gamma_j>\Gamma_{n_j}(e_j)\) can have a
subsequential limit in \([\Gamma,\infty]\), completing the all-mass proof.

At \(e=0\), the Fourier determinant of \eqref{iv-lim-operator} is
\begin{equation}
 P(k,t)=k^4+(2t-1)k^2+12t-8t^2 .
 \label{iv-lim-quartic}
\end{equation}
At \(k=\pm1/2\), its first positive zero is \(t_A\), where the two
independent harmonics account for the entire antiperiodic index loss by
\eqref{iv-lim-cross}; bracketing \(t_A\) by invertible antiperiodic
operators and perturbing \(e\) shows that both roots converge to \(t_A\).
The first zero of the \(k^2\)-discriminant \(1-52t+36t^2\) is \(t_R\), and
the circular threshold in \eqref{iv-lim-circle} also follows from the
finite physical folds constructed below. (In the local circular stream
model of Latter, Rein, and Ogilvie \cite[Eq.~(11)]{LRO}, setting their
growth exponent to \(ik\) and dimensionless coupling \(gF\) to \(2t\)
recovers \eqref{iv-lim-quartic}, making the half-frequency root already
visible in the circular dispersion relation, whereas the positive-eccentricity
threshold relies on the open antiperiodic gap and spatial sampling.)

\section{Half-frequency tongues and the height of the last stable window}
\label{iv-win-section}
A ring of large finite order samples the continuous dispersion curve at
discrete wave numbers; near \(e=0\), two adjacent samples can leave a stable
mass interval between their instability tongues, whose count must take into
account both the half-frequency resonances and the terminal Maxwell
collision.

\begin{theorem}[All near-circular windows]\label{iv-win-windows}
There exist \(N\), \(0<E<1\), and \(0<a<1/2\) with the following property
for every integer \(n\ge N\). For \(\lceil an\rceil\le\ell\le h\), there
are analytic edges \(g_\ell^-(e),g_\ell^+(e)\) issuing from a common
circular value, and \(H_n(e)\) is the smaller of the two terminal Maxwell
folds. For \(0<e\le E\), the planar essential system is linearly stable
precisely when
\begin{equation}
 0<\gamma<H_n(e),\qquad
 \gamma\notin \bigcup_{\ell=\lceil an\rceil}^{h}
 [g_\ell^-(e),g_\ell^+(e)],
 \label{iv-win-strict}
\end{equation}
and spectrally stable precisely when \(\gamma\le H_n(e)\) and \(\gamma\)
avoids the \emph{open} tongues; at \(e=0\), \(0<\gamma<H_n(0)\) is
linearly stable, \(H_n(0)\) is only spectrally stable, and \(\gamma>H_n(0)\)
is spectrally unstable.

Both families \(g_\ell^\pm\) decrease strictly with \(\ell\), and for
\(e>0\) the large central mass interval ends at \(g_h^-=\Gamma_n(e)\),
while the additional open stable intervals are precisely the nonempty
intervals
\begin{equation}
 \left(g_\ell^+(e),\,\min\{g_{\ell-1}^-(e),H_n(e)\}\right),
 \qquad \lceil an\rceil<\ell\le h .
 \label{iv-win-gap}
\end{equation}
Every interval of positive initial width shrinks strictly to a single point
at a unique eccentricity, with an ordinary tip carrying a size-two Jordan
block in each of its two adjacent sectors; moreover, for infinitely many
even \(n\), the outermost window closes against \(H_n\) while the next
tongue remains strictly beyond the fold.
\end{theorem}

\subsection{The two circular degeneracies}
For \(0<t<t_R\), let \(\pm u,\pm v\) be the four roots of
\eqref{iv-lim-quartic} with \(0<u<v<1\). Since \(u^2+v^2=1-2t\) and
\(uv=\sqrt{12t-8t^2}>t\), one has \(1<u+v<2\), \(0<v-u<1\), and \(1<2v<2\),
so the sole possible integer frequency difference is \(2u=1\), occurring
transversely at \(t_A\). At \(t=t_R\), on the other hand,
\(P(k,t_R)=(k^2-k_R^2)^2\) with \(k_R^2=(1-2t_R)/2\); the two phases
represented by \(k=\pm k_R\) are distinct since \(1<2k_R<2\), with
\(P_t=4\sqrt{10}>0\) and \(P_{kk}=8k_R^2>0\) at each.

To put all resonances on a common scale, fix a small \(a>0\) and, for
\(\ell/n\in[a,1/2]\), define
\[
 T=\gamma Q_\ell/n^3,\quad V=\nu/Q_\ell,\quad
 S=\frac{Q_{\ell+1}+Q_{\ell-1}-2Q_\ell}{2Q_\ell},\quad
 D=\frac{Q_{\ell+1}-Q_{\ell-1}}{2Q_\ell}
\]
(here \(D\) is a scalar shape parameter within this section). Setting
\(\sigma=(S,D,V)\), the stiffness entries take the exact form
\begin{equation}
 a_\ell,b_\ell=\tfrac32+\frac{T(1+S\mp D)}{1+TV},
 \qquad c_\ell=\frac{3(1-2T)}{2(1+TV)} .
 \label{iv-win-shape}
\end{equation}
Because \(\sigma\to0\) uniformly by \eqref{iv-lim-sampling}, all local
constructions below take place in a single analytic family on fixed
neighborhoods, independent of the number of physical blocks.

\subsection{Opening the half-frequency resonance}
In a gauge for twist \(\exp(2\pi i k)\), up to reversing the frequency
convention, the circular two-position Fourier matrices are
\[
 B(k)=\begin{pmatrix} k^2-2k+a_\ell&c_\ell\\
                c_\ell&k^2+2k+b_\ell\end{pmatrix}.
\]
At \(T=t_A\) and \(\sigma=0\), put \(d=3/2+t_A\), \(c_0=3/2-3t_A\),
\(A=d-3/4\), and \(B=d+5/4\), so that \(AB=c_0^2\) and the nullvectors at
\(k=1/2,-1/2\) are \(v_+=(c_0,-A)^t\) and \(v_-=(A,-c_0)^t\), both of
squared norm \(A(A+B)\). Denoting the circular stiffness there by \(H\)
gives \(v_-^*Hv_+=c_0A(2d-A-B)=-c_0A/2\). Since the first variation of
\(H/(1+e\cos s)\) at \(e=0\) is \(-H\cos s\), the modulus of the normalized
off-diagonal Fourier coefficient is \(g=c_0/[4(A+B)]>0\) while both
diagonal \(e\)-derivatives vanish. Meanwhile, the two normalized
\(T\)-derivatives equal \(\beta=P_t/(A+B)=\sqrt{601}/[2(A+B)]>0\) (the
other eigenvalue of each \(B\) being \(A+B\)) and the \(k\)-derivatives are
opposite, \(\pm b\), with \(b\ne0\) by simplicity of the signed frequencies,
yielding the half-width coefficient in \(T\):
\begin{equation}
 s_*=\frac g\beta=\frac{3/2-3t_A}{2\sqrt{601}}
       =0.02966635\ldots .
 \label{iv-win-opening}
\end{equation}

We now reduce a finite, possibly nonsymmetric block. Near the limiting
crossing at \(e=0\), let \(k_1,k_2\) be the two simple signed frequencies
near \(-1/2,+1/2\) and set \(D_0=(k_2-k_1-1)/2\); since
\(|\partial_TD_0|=\beta/|b|\) at the base point, \(D_0=0\) defines a unique
circular resonance \(T_0(\sigma)\). For \(k\) near the folded common phase,
project in the periodic gauge onto the small eigenlines of harmonics \(k\)
and \(k-1\). Because the other eigenvalues in those harmonics are positive
and isolated, the remaining two Floquet phases stay away from the common
phase, and the quadratic principal part bounds the high harmonics away from
zero, the orthogonal complement is uniformly invertible on a smaller
neighborhood. Schur elimination yields an analytic Hermitian \(2\times2\)
matrix for real parameters, diagonal at \(e=0\), with first-order terms at
the symmetric base point equal to \(\beta(T-t_A)\pm b(k-1/2)\) on the
diagonal and \(eg\) (up to phase) off the diagonal.

Equivalently, the two roots of the return characteristic in the local
\(k\)-coordinate satisfy a monic Weierstrass quadratic
\begin{equation}
 (k-k_c)^2-D_0^2+e^2U(T,e,\sigma)=0 .
 \label{iv-win-weier}
\end{equation}
Indeed, the double cluster has order two, its monic polynomial has real
coefficients by reflection \(k\mapsto\bar k\) from Wronskian symmetry, its
half-separation at \(e=0\) is \(D_0\), and translating \(s\mapsto s+\pi\)
conjugates the returns at \(e\) and \(-e\), making both coefficients even
in \(e\); comparing with the leading Schur determinant
\(\beta^2(T-t_A)^2-b^2(k-1/2)^2-g^2e^2\) gives \(U(t_A,0,0)=g^2/b^2>0\),
and away from coincidence both have two simple roots so their monic
Weierstrass factors agree everywhere by continuity. Solving
\(D_0=\pm e\sqrt U\) produces ordered analytic edges
\(T_-(e,\sigma),T_+(e,\sigma)\) with \(\partial_eT_\pm(0,0)=\pm s_*\),
satisfying \(\partial_eT_+>s_*/2\) and \(\partial_eT_-<-s_*/2\) on a
common neighborhood. Between the edges, \eqref{iv-win-weier} has nonreal
roots and hence an expanding multiplier; outside them, all four multipliers
are simple on the unit circle; and on either edge for \(e>0\), the Schur
off-diagonal entry is \(e\) times a nonvanishing factor (the harmonics
decouple identically at \(e=0\)), yielding algebraic multiplicity two with
one eigenvector (whereas at \(e=0\) the two Fourier eigenvectors are
independent). Because time reversal combined with exchanging the two
circular components maps \(D\mapsto -D\) and preserves the real-frequency
zero set up to \(k\mapsto -k\), each ordered edge \(T_\pm\) is even in
\(D\). The physical edges are
\begin{equation}
 g_\ell^\pm(e)=\frac{n^3}{Q_\ell}T_\pm(e,\sigma_\ell),
 \label{iv-win-physical}
\end{equation}
tracking the actual repeated phase of each complex sector (which need not
remain at \(-1\)).

\subsection{Ordering all the sampled edges}
Put \(C_\ell=Q_{\ell+1}+Q_{\ell-1}-2Q_\ell\) and \(y_j=\pi j/n\).
Trigonometric subtraction in \eqref{iv-fin:sums} and summing the geometric
series for the odd sine harmonic give
\begin{align}
 Q_{\ell+1}-Q_\ell&=\tfrac18\sum_{j=1}^{n-1}
           \frac{\sin((2\ell+1)y_j)}{\sin^2 y_j},\nonumber\\
 C_\ell&=\tfrac14\sum_{j=1}^{n-1}\frac{\cos(2\ell y_j)}{\sin y_j},
 &C_{\ell+1}-C_\ell&=-\tfrac12\cot(\pi(\ell+1/2)/n).
 \label{iv-win-differences}
\end{align}
Put $q_j=Q_j/n^3$. Folding the first sum for $n(q_\ell-q_{\ell-1})$ gives
the sine series for $q'((\ell-1/2)/n)$ truncated at $h$, with weights
$(y_j/\sin y_j)^2=1+O(j^2/n^2)$ and even endpoint half-weight.
The coefficient errors and tail sum to $O(h/n^2+1/h)$ since the
coefficients decay as $j^{-2}$. As $q''$ is bounded on $[a,1/2]$,
\begin{equation*}
 n(q_\ell-q_{\ell-1})=q'(\ell/n)+O(n^{-1})
 \qquad(\lceil an\rceil<\ell\le h).
\end{equation*}
For the second sum, boundedness of the partial sums of $\cos(2\pi j\ell/n)$
on $[a,1/2]$ and monotonicity of the folded amplitudes $1/(n\sin y_j)$ allow
summation by parts to bound the tail past \(J\) by \(C/J\), yielding
uniformly there
\[
 C_\ell/n=q''(\ell/n)+o(1),\qquad
 q''(x)=-\frac{\log(2\sin\pi x)}{2\pi},
\]
with \(C_\ell<-cn\) near \(x=1/2\). By reflection \(Q_{n-\ell}=Q_\ell\), we
have \(Q_h-Q_{h-1}=-C_h/2\) for even \(n\) and \(-C_h\) for odd \(n\);
summing back from \(h\) and using \(q'>0\) away from \(1/2\) yields, for
\(\lceil an\rceil\le\ell<h\),
\begin{equation}
 cn^{-2}\le d_\ell:=\frac{Q_{\ell+1}-Q_\ell}{Q_\ell}\le Cn^{-1},
 \qquad Q_\ell\asymp n^3
 \label{iv-win-spacing}
\end{equation}
(order \(n^{-2}\) is attained at fixed lattice distance from \(h\), whereas
on compact subintervals of \((0,1/2)\) the spacing is of order \(n^{-1}\)).

In \eqref{iv-win-shape}, we have \(S=O(n^{-2})\), \(D=O(n^{-1})\), and
\(V=O((1+\log n)/n^2)\), whose one-step changes from
\eqref{iv-win-differences} are \(O(n^{-3})\), \(O(n^{-2})\), and
\(O(V)d_\ell\), respectively (note \(C_{\ell+1}-C_\ell=O(1)\) and
\((Q_{\ell+2}-Q_\ell)-(Q_{\ell+1}-Q_{\ell-1})=C_{\ell+1}+C_\ell\)). By
evenness, \(\partial_D T_\pm=O(n^{-1})\), so the change in the numerator of
\eqref{iv-win-physical} is $O(n^{-3}+Vd_\ell)=O((1+\log n)/n^3)=o(d_\ell)$
uniformly for $0\le e\le E$, leaving the positive denominator change to dictate the
sign \(g_\ell^\pm-g_{\ell+1}^\pm\asymp d_\ell>0\) (including at the
terminal pair of wave numbers). Setting \(t_\pm(e)=T_\pm(e,0)\), analyticity
and evenness in \(D\) also yield, together with any fixed number of
\(e\)-derivatives on a smaller closed neighborhood,
\begin{equation}
 g_\ell^\pm(e)=\frac{t_\pm(e)}{q(\ell/n)}
             +O((1+\log n)/n^2),\qquad t_\pm(0)=t_A,\quad
 t_\pm'(0)=\pm s_* ,
 \label{iv-win-edge-error}
\end{equation}
since a pointwise \(O(n^{-1})\) bound would not resolve the order of the
final two tongues.

\subsection{The terminal Maxwell fold and the full mass axis}
Take disjoint small closed phase arcs around \(\pm k_R\bmod 1\). At
\(t=t_R\), a single Fourier eigenvalue vanishes at each center while all
other Fourier matrices are strictly positive (since
\(P(k,t_R)=(k^2-k_R^2)^2\) with positive traces and \(2k_R\notin\mathbb Z\)).
By the computed signs of \(P_{kk},P_t\) and positivity of the other
eigenvalue, the small eigenvalue has a strict quadratic minimum in \(k\) and
a positive \(T\)-derivative, so the implicit function theorem continues both
the minimizing phase and its critical mass. Because the arc endpoints remain
positive, the minimum is negative below the fold (two simple unit roots),
zero on it (a one-dimensional position kernel in a size-two cluster), and
positive above it (no unit root in that cluster). Converting both terminal
folds to \(\gamma\) and taking their minimum defines \(H_n(e)\); since both
candidate folds are even in \(e\) by half-period translation with uniformly
bounded second derivatives,
\begin{equation}
 |H_n(e_2)-H_n(e_1)|\le CE|e_2-e_1| \quad(0\le e_1,e_2\le E),
 \qquad H_n(0)=\Gamma_R+O((1+\log n)/n^2),
 \label{iv-win-cap}
\end{equation}
using \(S_h,D_h=O(n^{-2})\), \(C_h=O(n)\), \(q(h/n)=q_*+O(n^{-2})\), and
\eqref{iv-lim-sampling} (equality of both folds being permitted).

Whenever \(\gamma\le H_n\) and another mode also lies near the Maxwell
collision, taking a phase in each arc where the terminal form has a
nonpositive direction yields a strictly negative direction for the other mode
by \eqref{iv-fin:strict-order} (as \(m>2Q_h\)), while endpoint positivity
forces two distinct unit roots in each arc, exhausting four algebraic
dimensions. (To match neighborhoods, choose one for the terminal fold first;
if another mode lies in a sufficiently smaller neighborhood of \(t_R\), then
\(Q_\ell\le Q_h\), \(\gamma\le H_n(e)\), and
\(H_n(e)q_*=t_R+o_n(1)+O(E^2)\) place the terminal mode inside the larger
neighborhood, while above \(H_n\) the terminal sector itself loses a pair.)

To cover the entire modal parameter range \(T=\gamma Q_\ell/n^3\) and mass axis
uniformly with a common pair \((E,N)\), fix pairwise disjoint small closed
neighborhoods \(U_0=[0,\eta_0]\), \(U_A=[t_A-\eta_A,t_A+\eta_A]\), and
\(U_R=[t_R-\eta_R,t_R+\eta_R]\) inside \([0,1/2)\) around \(0\), \(t_A\), and
\(t_R\), together with an inner neighborhood
\(U_R'=[t_R-\eta_R',t_R+\eta_R']\subset U_R\) (\(0<\eta_R'<\eta_R\)):
(i)~on \(U_A\), shrink \(\eta_A\) so that the local half-frequency Weierstrass
factorization of Section~4.2 applies uniformly on
\((T,e,\sigma)\in U_A\times[0,E_A]\times\{|\sigma|\le\sigma_A\}\), with
\([T_-(e,\sigma),T_+(e,\sigma)]\subset\operatorname{int}(U_A)\);
(ii)~on \(U_R\), shrink \(\eta_R\) so that the local Maxwell fold analysis of
the preceding two paragraphs applies uniformly on
\((T,e,\sigma)\in U_R\times[0,E_R]\times\{|\sigma|\le\sigma_R\}\), and choose
\(\eta_R'<\eta_R\) so that whenever \(\gamma\le H_n(e)\) and a nonterminal
mode \(\ell<h\) has \(T_\ell\in U_R'\), the inequalities
\(t_R-\eta_R'\le T_\ell\le T_h\le H_n(e)Q_h/n^3=t_R+o_n(1)+O(e^2)\) place
\(T_h\in U_R\), giving linear stability of mode~\(\ell\) by
\eqref{iv-fin:strict-order};
(iii)~on the intermediate compact set
\(K_{\mathrm{mid}}=[\eta_0,t_A-\eta_A]\cup[t_A+\eta_A,t_R-\eta_R']\), the
four circular roots of \eqref{iv-lim-quartic} are simple and uniformly
separated modulo~\(1\) (Section~4.1), so by analyticity and
conjugate-reciprocal pairing there exist \(E_{\mathrm{mid}},\sigma_{\mathrm{mid}}>0\)
such that every block with \(T_\ell\in K_{\mathrm{mid}}\),
\(|\sigma_\ell|\le\sigma_{\mathrm{mid}}\), and \(0\le e\le E_{\mathrm{mid}}\)
has four simple unit multipliers; and
(iv)~at the circular Kepler endpoint (\(T=0\), \(\sigma=0\), \(e=0\)), each
antiperiodic Fourier matrix (\(k\in\mathbb Z+1/2\)) has determinant
\(k^2(k^2-1)\) and positive trace, giving an invertible operator of negative
index two with a spectral gap at zero, which persists uniformly for small
\(\eta_0,E_0>0\) and \(0\le e\le E_0\) on a fixed neighborhood of the circular
Kepler stiffness \(H_K\) containing all blocks with \(T_\ell\in[0,\eta_0]\)
and small shape parameter.
Now choose \(\delta>0\) small enough that \((\Gamma_R+\delta)q_*<t_R+\eta_R\)
(and \(<1/2\)), and choose \(a\in(0,1/2)\) small enough that
\((\Gamma_R+\delta)q(a)<\eta_0\) (in particular, \(t_A/q(a)>\Gamma_R+\delta\)
by a fixed margin, so all \(\ell<\lceil an\rceil\) avoid the half-frequency
resonance on \((0,\Gamma_R+\delta]\)). For every \(0<\gamma\le\Gamma_R+\delta\),
both the ordinary small wave numbers \(2\le\ell<\lceil an\rceil\) (whose shifted sums
obey \(\gamma Q_{\ell\pm1}/n^3\le(\Gamma_R+\delta)q(a)+o_n(1)<\eta_0\)) and
the first block (whose diagonal entries differ from \(3/2\) by
\(O((1+\log n)/n^2)\) and whose off-diagonal entry
\(3\sqrt{m(m+n)}/[2(m+\nu)]\) tends to \(3/2\) at the same rate) lie inside the
Kepler neighborhood above after decreasing $a$ if necessary, by the exact stiffness entries in \eqref{iv-fin:coeff}. Every finite periodic form is strictly
positive on this mass side by Lemma~\ref{iv-fin:mass}; hence the two-arc count
of Section~\ref{iv-lim-section} yields linear stability for these blocks and
for every mode \(\ell\ge\lceil an\rceil\) with \(T_\ell\in(0,\eta_0]\).

On the instability side \(\gamma>H_n(e)\), for
\(H_n(e)<\gamma\le\Gamma_R+\delta\) the terminal mode has
\(T_h\in(H_n(e)Q_h/n^3,t_R+\eta_R)\subset U_R\) and loses at least one pair of unit roots
at the fold. For bounded \(\gamma\in[\Gamma_R+\delta,M_0]\) (where \(M_0\) is
the cutoff for the expanding cone of Section~\ref{iv-lim-section}), continuity
of \(q\) on \([0,1/2]\) supplies a rounded interior mode \(\ell\) with
\(T_\ell=\gamma Q_\ell/n^3\) uniformly close to \(t_R+\tfrac12\delta q_*>t_R\),
where \(P\) has four nonreal frequencies, giving strict instability for small
\(e\le E_{\mathrm{inst}}\) and large \(n\ge N_{\mathrm{inst}}\); the
expanding cone of Section~\ref{iv-lim-section} handles \(\gamma\ge M_0\)
uniformly for \(0\le e\le E_{\mathrm{cone}}\) and \(n\ge N_{\mathrm{cone}}\).

Since \([0,t_R+\eta_R)=U_0\cup K_{\mathrm{mid}}\cup U_A\cup[t_R-\eta_R',t_R+\eta_R)\)
and \(\sup_{\ell\ge\lceil an\rceil}|\sigma_\ell|\to0\) by
\eqref{iv-lim-sampling}, taking
\(E\le\min\{E_0,E_A,E_R,E_{\mathrm{mid}},E_{\mathrm{inst}},E_{\mathrm{cone}}\}\)
small and \(N\) large so that \(H_n(e)<\Gamma_R+\delta\) and
\(\sup_{0\le e\le E}|H_n(e)Q_h/n^3-t_R|<{\eta_R^{\prime}}/2\) by \eqref{iv-win-cap} and \eqref{iv-lim-sampling},
with all preceding tolerances met (hence \(T_\ell\le T_h<t_R+{\eta_R^{\prime}}/2\) on the stable side)
establishes all regimes with a single common pair \((E,N)\). At \(e=0\), all
half-frequency coincidences on \(0<\gamma<H_n(0)\) have distinct Fourier
eigenvectors and are therefore semisimple, proving \eqref{iv-win-strict}, its
spectral counterpart, the circular criterion, and the circular limit in
\eqref{iv-lim-circle}.

\subsection{Window closure and truncation by the terminal Maxwell fold}
Strict ordering of both edge families and the choice of \(a\) place the
first stable interval on \(0<\gamma<g_h^-\) (identifying \(g_h^-\) with
\(\Gamma_n(e)\)), and the complement of the ordered tongues up to \(H_n(e)\)
yields precisely \eqref{iv-win-gap}. For an ordinary gap
\(g_{\ell-1}^--g_\ell^+\), the \(e\)-derivative is uniformly negative and
bounded away from zero, and for the gap \(H_n-g_\ell^+\) truncated by \(H_n\),
\eqref{iv-win-cap} together with the positive lower slope of \(g_\ell^+\)
gives the same strict decrease after shrinking \(E\). Because the initial
positive width is \(O(1/n)\) by \eqref{iv-win-spacing}, each window closes
at a unique eccentricity below \(E\) for large \(n\) (while nonpositive
initial widths remain negative for \(e>0\)); at an ordinary tip the two edges
meet transversely outside all open tongues, whereas on a single edge spectral
stability requires missing \emph{every} open tongue.

To exhibit truncation by \(H_n\), define \(x_R\) by \(q(x_R)=q_*t_A/t_R\);
since \(q(1/4)/q_*=5/8<t_A/t_R<1\), we have \(1/2<2x_R<1\). Taking an even
subsequence \(n=2+2j\to\infty\) with \(2jx_R\to0\bmod 1\) gives
\(f_n=\{nx_R\}\to2x_R>1/2\). At \(e=0\), the adjacent tongue centers at
\(\lceil nx_R\rceil\) and \(\lfloor nx_R\rfloor\) straddle \(H_n(0)\) at
distances \((1-f_n)t_Aq'(x_R)/(nq(x_R)^2)+o(n^{-1})\) and
\(f_n t_Aq'(x_R)/(nq(x_R)^2)+o(n^{-1})\) by \eqref{iv-win-edge-error} and
\eqref{iv-win-cap}, with inward speeds approaching \(s_*/q(x_R)\); on
\(e=O(n^{-1})\), the fold shifts by \(O(n^{-2})\) by evenness of both
folds, so the right edge of the lower-\(\gamma\) tongue hits \(H_n\) while
the left edge of the next tongue still lies strictly beyond it.

\begin{figure}[tb]
 \centering
 \includegraphics[width=\linewidth]{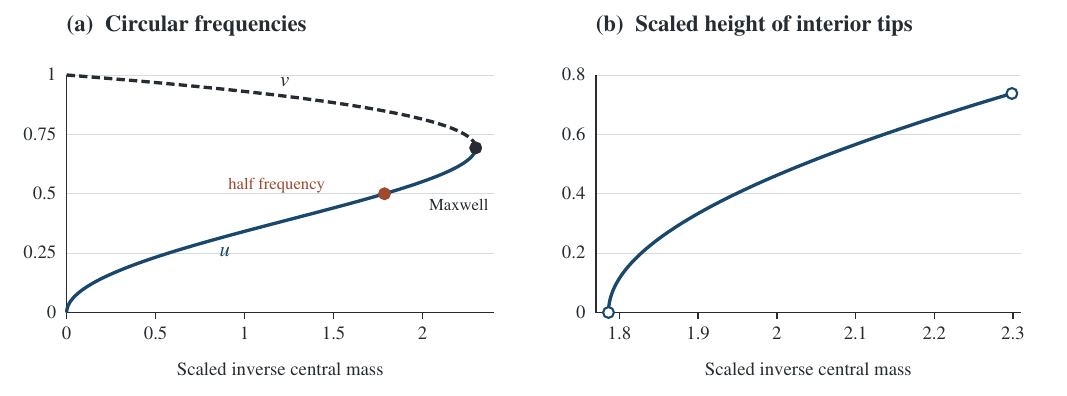}
 \caption{(a) Nonnegative roots \(u,v\) (positive for \(t>0\)) of the circular dispersion relation at
 terminal wave number, \(t=\gamma q_*\), where the inner frequency reaches
 \(1/2\) at \(\Gamma_A\) and the two frequencies merge at \(\Gamma_R\).
 (b) Limit of \(n\widehat e_\ell\) in \eqref{iv-win-tip} for \(x_R<x<1/2\)
 plotted against \(\gamma=t_A/q(x)\), with open endpoints marking one-sided
 limits of the interior law; \eqref{iv-win-endtip} resolves fixed-distance
 terminal gaps, whereas the outermost gap can be truncated by \(H_n\).}
 \label{iv-win-profile}
\end{figure}

For each adjacent pair in \eqref{iv-win-gap} put $x=\ell/n$,
$W=g_{\ell-1}^--g_\ell^+$ and let $\widehat e_\ell$ be its zero before
truncation by $H_n$. Writing $C_j^0=T_0(\sigma_j)$, the adjacent
numerator estimate above gives $C_{\ell-1}^0-C_\ell^0=O((1+\log n)/n^3)$.
Subtracting $C_\ell^0/q_\ell$ from $C_{\ell-1}^0/q_{\ell-1}$ using
$n(q_\ell-q_{\ell-1})=q'(x)+O(n^{-1})$ and \eqref{iv-lim-sampling} gives
$W(0)=t_Aq'(x)/(nq(x)^2)+O(n^{-2})$. By \eqref{iv-win-edge-error},
$W'(e)=-2s_*/q(x)+O(n^{-1})$ on $e=O(n^{-1})$. Thus solving $W=0$
and expanding $g_\ell^+(\widehat e_\ell)$ gives, uniformly up to $h$,
\begin{align}
 \widehat e_\ell&=\frac{t_A q'(x)}{2s_*nq(x)}+O(n^{-2}),\nonumber\\
 g_\ell^+(\widehat e_\ell)&=\frac{t_A}{q((\ell-1/2)/n)}
                  +O((1+\log n)/n^2).
 \label{iv-win-tip}
\end{align}
These give the physical tip coordinates (written \(e_{\rm tip}=\widehat e_\ell\)
below) when the fold does not truncate the window, and the height error is
absolute at the terminal index. At fixed lattice distance from \(h\), setting \(A_0=\log2/(4\pi)\),
\(\epsilon=n/2-h\), and \(d=n/2-\ell\) and summing \(C_\ell/n\to-2A_0\)
from the reflection endpoint along fixed parity gives
\(Q_h-Q_\ell=A_0n(d^2-\epsilon^2)+o(n)\) and
\(Q_\ell-Q_{\ell-1}=A_0n(2d+1)+o(n)\); since the adjacent variation of
\(T_\pm(0,\sigma_\ell)\) is \(o(n^{-2})\), dividing the initial mass
spacing by the limiting closure speed \(2s_*/q_*\) yields
\begin{equation}
 n^2 e_{\rm tip}\ \longrightarrow\
       \frac{\Gamma_A A_0(2d+1)}{2s_*},
 \label{iv-win-endtip}
\end{equation}
for gaps bounded away from \(H_n\). Figure~\ref{iv-win-profile} illustrates
these frequency tests and interior height coefficients.

\section{All masses near collision}\label{iv-high:section}

We set $p=1+e\cos t$ and $\epsilon=1-e$, and write $b_n(e)$ for the finite
terminal mass threshold of Theorem~\ref{iv-fin:threshold}; all monodromies
in this section are taken at $e<1$.

\begin{theorem}[Uniform near-collision mass classification]\label{iv-high:collar}
There exist $N$ and $e_0<1$ such that, for every integer $n\ge N$ and
$e_0<e<1$, the planar essential system has a multiplier outside the unit
circle whenever $0<m<b_n(e)$, is spectrally stable with a defective double
multiplier in a terminal sector at $m=b_n(e)$, and is linearly stable for
$m>b_n(e)$. Uniformly for $n\ge N$ and $e_0<e<1$,
$b_n(e)/n^3\asymp(1-e)^{-5/2}$ with absolute
comparison constants.
\end{theorem}

\subsection{The band of hyperbolic ordinary modes}

\begin{theorem}[Uniformly hyperbolic wave-number band]\label{iv-high:band}
Given $0<g_0\le g_1<\infty$, there exist $0<x_0<x_1<1/2$, $N$, and $e_0<1$
such that for all $n\ge N$, $g_0\le n^3/m\le g_1$, $e_0<e<1$, and
$x_0\le\ell/n\le x_1$, the actual ordinary mode has four multipliers outside
and four inside the unit circle (counted algebraically, or two and two in a
single complex sector). As $e\uparrow1$, the least exterior modulus diverges
and the greatest interior modulus vanishes uniformly over these masses,
integers, and modes.
\end{theorem}

\begin{proof}
Pairing $j$ with $n-j$ in \eqref{iv-fin:sums} and using
$\sin(\pi j/n)\ge 2j/n$ for $j\le n/2$, dominated convergence with majorant
$C/j^3$ gives, for $\ell/n\to x$ and fixed integer $r$,
\[
 n^{-3}Q_{\ell+r}\longrightarrow
 q(x)=\frac1{8\pi^3}\sum_{j\ge1}\frac{1-\cos(2\pi jx)}{j^3},
 \qquad \nu=O(n\log n).
\]
Since $q(0)=0$, $q(x)>0$ on $(0,1/2]$, and $q(1/2)=q_*=7\zeta(3)/(32\pi^3)$,
continuity allows us to choose $[x_0,x_1]$ so that $t_*=\gamma q(x)$ varies
over a compact subinterval of $(0,1/2)$ for $g_0\le\gamma=n^3/m\le g_1$;
the entries of the physical matrix \eqref{iv-fin:ode} then stay uniformly
close to $3/2+t_*,3/2+t_*,3/2-3t_*$ (diagonals first), with uniformity
following by extracting convergent subsequences of $\ell/n$ and $\gamma$.

Setting $J=\left(\begin{smallmatrix}0&-1\\1&0\end{smallmatrix}\right)$ and
conjugating the complex sector by
$U=2^{-1/2}\left(\begin{smallmatrix}1&1\\ i&-i\end{smallmatrix}\right)$ gives
$U(iZ)U^*=-J$; for any real symmetric sector stiffness
$H=\left(\begin{smallmatrix}a&c\\c&b\end{smallmatrix}\right)$, putting
$D=\operatorname{diag}((a+b+2c)/2,(a+b-2c)/2)$ and $\delta=(a-b)/2$ yields
real and imaginary parts with fixed gyroscope $J\oplus J$ and stiffness
\[
 R=\begin{pmatrix}D&-\delta J\\ \delta J&D\end{pmatrix},
\]
whose limit is two copies of $D(t_*)=\operatorname{diag}(3-2t_*,4t_*)$.

Translating the collision to $0\equiv2\pi$ gives weight $p_1=1-\cos s$. The
periodic Kepler form with $D(0)$ is nonnegative at every finite $e$ (as also
proved below), so its limit is nonnegative on compactly supported smooth test
functions, whereas for $D(1/2)=2I$ the periodic rotation removing
$-2J\partial_s$ produces $-\partial_s^2-1+2/p_1$, whose form equals
$\int p_1^2|(v/p_1)'|^2+\int |v|^2/p_1$ on such tests (using $-p_1''-p_1+1=0$).
By the convex combination $D(t_*)=(1-2t_*)D(0)+2t_*D(1/2)$, both positivity
of the stiffness matrix and a weighted lower bound
$c\int|u|^2/p_1$, with $c>0$, persist on a sufficiently small compact
neighborhood of this limiting family containing all realified physical matrices
for large $n$. Since positivity and the bounded gyroscope control the shifted
$H^1$ norm while Hardy's inequality controls the potential, the Friedrichs form
domain is $H_0^1((0,2\pi);\mathbb R^4)$, on which density extends the weighted
lower bound and guarantees trivial kernel throughout the compact family. By the
full-group case of the exterior-power estimate and its Friedrichs criterion
\cite[Theorem~9.1 and Corollary~9.2]{HWasymptotics} (extending the
four-dimensional singular-limit analysis of \cite{MSS2006}), the fourth exterior
coefficient $C_4$ is nonzero on this family; by continuity and compactness,
$\inf|C_4|>0$, and the uniform estimates of
\cite[Theorem~9.1]{HWasymptotics} yield the claimed uniform divergence and
decay.

The same uniform divergence and decay also follow directly from the twisted
boundary problem. Fix $K>1$ and suppose a sequence $e_j\uparrow1$ admitted a
multiplier $K^{-1}\le|\lambda_j|\le K$ in this compact family. Passing to
$R_j\to R$, taking a complexified Floquet solution $y_j$, setting
$a_j=(2\pi)^{-1}\log|\lambda_j|$, and normalizing $v_j(s)=e^{-a_js}y_j(s)$
with $\|v_j\|_2=1$ gives $v_j,v_j'$ with unit twist $\lambda_j/|\lambda_j|$
and replaces $\partial_s$ by $\partial_s+a_j$; in the real part of the
integrated equation, the cross terms involving $a_j\partial_s$ and $a_jJ$
vanish by the boundary condition and $J^*=-J$, leaving (with $R_j\ge dI$,
$p_j=1-e_j\cos s$, and $\mathcal J=J\oplus J$)
\[
 \|v_j'\|_2^2+d\int_0^{2\pi}|v_j|^2/p_j
 \le 2\|\mathcal J\|\|v_j'\|_2+a_j^2 .
\]
Since $a_j$ is bounded, passing to a subsequence $a_j\to a$ yields a weak
$H^1$ and uniform limit $v$ of norm one whose endpoint traces vanish by
Fatou's lemma. On compactly supported interior tests, the equations converge
to the collision equation for $e^{as}v\in H_0^1$, which extends to the
Friedrichs form domain by Hardy's inequality and density, contradicting the
strict lower bound. Hence for each $K>1$, the annulus
$K^{-1}\le|\lambda|\le K$ is excluded throughout a uniform near-collision
interval. Real symplectic reciprocity (together with the conserved Hermitian current
pairing $\lambda$ with $1/\bar\lambda$ inside each complex sector) yields
four expanding and four contracting multipliers (two each per complex
sector). Hu and Ou \cite[Theorem~1.3]{HO} give a collision-index hyperbolicity criterion
for nondegenerate minimizing central configurations satisfying their
collision-nondegeneracy condition; here the verified block-form bound gives a
single wave-number band and a common high-eccentricity interval for the whole
family.
\end{proof}

\subsection{Uniform estimates at the Kepler mass}

Put $X=\left(\begin{smallmatrix}0&1\\1&0\end{smallmatrix}\right)$,
$H_K=3(I+X)/2$, and let $L_L(k)$ denote the operator \eqref{iv-fin:ode}
with stiffness $H_K-kX$, whose conjugation by $U$ is the real Lagrange
operator
\[
 L_L(k)=-\partial^2-2J\partial+
  p^{-1}\operatorname{diag}(3-k,k),\qquad \beta=4k(3-k).
\]
Write $P(k)=\det(M_L(k)-I)$ in one four-state system, using the physical
normalization of the determinant.

\begin{lemma}[Uniform periodic Kepler asymptotics]\label{iv-high:period}
For $0<k<3$, the periodic Lagrange operator is strictly positive and
$P(k)>0$, with $P$ nondecreasing on $(0,3/2)$. Uniformly as $e\uparrow1$
with $0<k=o(\sqrt\epsilon)$,
\[
 P(k)=C(e)k^3(1+O(k/\sqrt\epsilon)),\qquad
 C(e)=\frac{48\pi^4(1+e^2-\sqrt{1-e^2})^2}
                 {e^4(1-e^2)^3}\sim24\pi^4\epsilon^{-3}.
\]
Furthermore, adding a nonnegative multiplication potential to any strictly
positive periodic operator of this form increases its physical determinant
whenever the starting determinant is positive.
\end{lemma}

\begin{proof}
Working in real coordinates (and complexifying to impose a twist), for a
bounded self-adjoint potential variation $W$ at fixed $e<1$, the projections
$C=(I,0)$ and $E=(0,I)^T$ give $\delta M=M\int\Phi^{-1}EWC\Phi$, whereas
solving $Lu=f$ at an invertible twist gives diagonal Green kernel
$C\Phi(M-\omega I)^{-1}M\Phi^{-1}E$ (the jump term vanishing since $CE=0$).
Jacobi's formula therefore yields
\begin{equation}\label{iv-high:var}
 \delta\log\det(M-\omega I)=\operatorname{Tr}(L^{-1}W),
\end{equation}
proving the final monotonicity statement by integrating along the positive
path.

To compute the leading coefficient from finite Kepler solutions, set
$d_e=\sqrt{1-e^2}$; for $0<e<1$, three linearly independent periodic
solutions at $k=0$ are $c=(0,1)$, $v=(p\cos t,-\sin t(2+e\cos t))$, and
$w=(p\sin t,p^2/e)$ (since $z=y'+2x$ is constant and
$-x''+(3/p-4)x=-2z$). In canonical coordinates $Q_c=(x,z)$, $P_c=(x',-y)$
with skew form $\Omega(u,v)=Q_{c,u}\cdot P_{c,v}-P_{c,u}\cdot Q_{c,v}$, we
have $\Omega(w,c)=\Omega(w,v)=0$ and $\Omega(v,c)=-e$. For initial data
$Q_c=(1,0),P_c=(0,0)$, direct substitution verifies the radial coordinate
\[
 g=(1+e)\left(\frac{\cos t}{p}
      -2e\sin t\,p\int_0^t\frac{\cos s}{p(s)^3}\,ds\right),
\]
and differentiating $\int_0^{2\pi}p^{-1}=2\pi/d_e$ gives
$\int_0^{2\pi}\cos t/p^3=-3\pi e/d_e^5$, whence
$g'(2\pi)=6\pi e^2(1+e)^2/d_e^5\ne0$. By symplecticity, the rank-one image
of $M_0-I$ is the $\Omega$-orthogonal complement $\mathbb Rw(0)$ of its
fixed space, yielding the physical shear
\[
 M_0-I=s_e\,w(0)\Omega(w(0),\cdot),\qquad s_e=-6\pi e^2/d_e^5 .
\]
At $e=0$, the periodic form at $k=0$ is nonnegative because the
integer-frequency matrices have determinants $j^2(j^2-1)$ and positive
traces; its nullity stays three for all $0\le e<1$ by the three solutions
and nonzero shear, so continuity on compact eccentricity intervals preserves
index zero. At $k=3/2$, scalar rotation and the ground-state identity with
$p$ yield $L_L(3/2)\ge(2p)^{-1}$ for every twist, so interpolation gives
strict periodic positivity on $(0,3/2]$ and conjugation by $Z$ in the
circular basis ($k\leftrightarrow 3-k$) extends it to $(0,3)$.

In the periodic basis $(w,v,c)$, set $G_{ij}=\int_0^{2\pi}(y_iy_j-x_ix_j)/p\,dt$,
so that the Wronskian identity gives $\Omega(u_i(0),M_0'u_j(0))=G_{ij}$.
Normalizing $(v,c)$ to a symplectic pair with $\sigma=\Omega(v,c)$,
completing with a conjugate vector $w^*$ to $w$, and ordering the basis as
$(w,v,w^*,c)$, the sole nonzero entry of $M_0-I$ is $s_e$ at $(1,3)$ and
the first-order entries of its minor are the $G$-rows for $-c,w,v$,
yielding $[k^3]P=-s_e\det G/\sigma^2$. Elementary trigonometric integration
gives $G_{cc}=2\pi/d_e$, $G_{wc}=2\pi/e$, $G_{vv}=2\pi(1+e^2-d_e)/e^2$,
$G_{ww}=2\pi(1+e^2)/e^2$, and $G_{cv}=G_{wv}=0$, whence
$\det G=(2\pi/d_e)G_{vv}^2$ and $[k^3]P=C(e)$. Positivity near $k=0$ and
strict periodic positivity imply $P(k)>0$ on $(0,3)$, while
\eqref{iv-high:var} gives $(\log P)''=-\operatorname{Tr}((L^{-1/2}L'L^{-1/2})^2)\le0$
on $(0,3)$, proving monotonicity on $(0,3/2)$ by $k\leftrightarrow 3-k$
symmetry.

To obtain the uniform remainder when $k$ and $e$ vary together, work on
$t\in[-\pi,\pi]$, write $a_0$ for the periodic Kepler form and
$u=\alpha c+f$ with $f_y(\pm\pi)=0$ and $f_x(-\pi)=f_x(\pi)$, and complete
the square to obtain
\[
 \begin{aligned}
 a_k[u]&=kI(\alpha+j(f)/I)^2+a_0[f]+kB[f],
       & I&=\int p^{-1},\\
 B[f]&=\int(f_y^2-f_x^2)/p-j(f)^2/I,
       & j(f)&=\int f_y/p .
 \end{aligned}
\]
Set $K_e=\operatorname{span}(v,w-\epsilon^2 c/e)$ and $Z_e=K_e^\perp$ in
$L^2$. We claim that uniformly near $e=1$,
\begin{equation}\label{iv-high:gap}
 a_0[f]\ge c_0\left(\|f\|_{H^1}^2+\int f_x^2/p\right)\qquad(f\in Z_e).
\end{equation}
Indeed, by Young's inequality the right-hand norm is bounded uniformly by a
constant multiple of $a_0[f]+C\|f\|_2^2$. A violating sequence normalized in
that norm has a weak $H^1$ and strong $L^2$ limit $f$ with nonpositive
limiting Kepler form (by Fatou for the radial term and compactness for the
first-derivative term) and vanishing radial and tangential end traces. Since
the limiting form stays nonnegative on the larger space with zero radial
traces and unrestricted periodic tangential traces (testing at finite $e$
and passing to the limit via $p_e\ge(1+\cos t)/2$ and Hardy's inequality),
equality forces the interior equation with constant $z$, whose admissible
radial solutions are spanned by $v_1$ (realizing $z=1$) and
$f=(1+\cos t)\sin t$ (the second radial solution $f\int f^{-2}$ growing as
$(t-\pi)^{-2}$ at the endpoint, with uniqueness continuing across interior
zeros). Integrating $y'=z-2x$ adds only a constant, which vanishes by the
zero tangential trace, and orthogonality to $K_e$ passes to $v_1,w_1$,
forcing $f=0$ and contradicting the normalization.

Equipping $Z_e$ with inner product $a_0$, Hardy's inequality for $f_y$ and
\eqref{iv-high:gap} for $f_x$ keep $B$ uniformly bounded, with trace norm
$O(\epsilon^{-1/2})$ (by the $H^1$ embedding and Parseval, the positive
coordinate-square forms have trace at most $C\int p^{-1}$ while the variance
subtraction is positive and dominated by the tangential square form); denote
this operator by $T$. On $K_e$, the Gram calculation and variance subtraction
show that $B|_{K_e}=G_{vv}I_2$, while the cross operator $V$ between $K_e$
and $Z_e$ has uniformly bounded norm by weighted Cauchy--Schwarz (both
kernel vectors having bounded $H^1$ norms, zero tangential traces, and
bounded radial weighted norms). Eliminating $Z_e$ and $\alpha$ yields the
Schur product
\[
 kI\ \det\big(k B|_{K_e}-k^2 V^*(1+kT)^{-1}V\big)\det{}_F(1+kT),
\]
which agrees with $P(k)$ up to a nonzero $k$-independent factor: in
$(\alpha,K_e,Z_e)$ with their Euclidean, Euclidean, and $a_0$ norms, the
relative form operators are identity plus trace class at fixed $e$ (as the
one-dimensional $H^1\hookrightarrow L^2$ embedding is Hilbert--Schmidt),
the coordinate changes are finite-rank unit triangular maps, and cyclicity
of the trace gives the same logarithmic derivative \eqref{iv-high:var}.
Consequently, the ratio to the cubic Taylor term coincides with that of
$P(k)$, where the $2\times 2$ determinant contributes $1+O(k)$ and
$\det_F(1+kT)=1+O(k/\sqrt\epsilon)$ for $k=o(\sqrt\epsilon)$, proving the
uniform asymptotic.
\end{proof}

\begin{lemma}[Collision scales of the Lagrange antiperiodic roots]\label{iv-high:ap}
In $0<k<3/2$, the two antiperiodic Lagrange roots near collision satisfy
$k_B\asymp\epsilon^{5/2}$ and $k_A\ge c\sqrt\epsilon$, with strict negative
indices $2,1,0$ in order of increasing $k$.
\end{lemma}

\begin{proof}
Because $\beta=4k(3-k)\sim12k$ at $k=0$, the branch expansions in
\cite[Theorem~1.2]{HWcurves} give $k_B\asymp\epsilon^{5/2}$ and
$k_A\asymp\epsilon^{1/4}$, whence $k_A\ge c\sqrt\epsilon$ near collision.
For completeness, we also record a direct proof of the estimates used here.
Reflection $t\mapsto-t$ paired with $(x,y)\mapsto(x,-y)$ splits the real
antiperiodic problem on $[0,\pi]$ into sector~$A$ ($y(0)=x(\pi)=0$) and
sector~$B$ ($x(0)=y(\pi)=0$), with the remaining component derivative
vanishing at each end in the operator domain. Since all four multipliers at
$k=0$ equal $1$, the antiperiodic index is independent of $e$ and equals $2$
(as at $e=0$ the half-integer-frequency determinants $j^2(j^2-1)$ are
negative only for $j=\pm1/2$ with positive traces), while at $k=3/2$ the
form is strictly positive; at any intermediate kernel,
$(3/2-k)\langle L_L'u,u\rangle=\langle L_L(3/2)u,u\rangle>0$, giving
precisely two roots counted with multiplicity.

In sector~$B$, the interior Kepler solution $F=(p\sin t,(p^2-\epsilon^2)/e)$
satisfies, by integration by parts for all $W$ in the form domain,
\[
 a_0[F,W]=-\epsilon W_x(\pi),\quad a_0[F]=0,\qquad
 I_F=\int_0^\pi(F_y^2-F_x^2)/p\longrightarrow 2\pi
\]
(by dominated convergence with $p\to 1+\cos t$). On its $L^2$-orthogonal
complement $F^\perp$ in the form domain, $a_0$ controls
$\|W\|_{H^1}^2+\int W_x^2/p$ uniformly: weak limits of bounded-energy
sequences satisfy $x(0)=x(\pi)=y(\pi)=0$, where the limiting form
$\int(|x'|^2+(3/p_1-4)x^2)+\int|y'+2x|^2$ ($p_1=1+\cos t$) vanishes only on
the span of $F_1$ (by the ground-state identity on $H_0^1(0,\pi)$ with
$p_1\sin t>0$, one-end reduction of order, and $y(\pi)=0$), giving
complement coercivity just as in \eqref{iv-high:gap}. On $F^\perp$, the
squared $a_0$-dual norm of $\ell(W)=W_x(\pi)$ is comparable to
$h=\sqrt\epsilon$: integrating the endpoint trace bound on $[\pi-h,\pi]$
(where $p\le Ch^2$) yields
$|W_x(\pi)|^2\le Ch\int|W_x'|^2+Ch^{-1}\int_{\pi-h}^\pi|W_x|^2\le Ch\,a_0[W]$,
whereas taking $W=(\max(1-(\pi-t)/h,0),0)$ and subtracting its $F$-projection
preserves $W_x(\pi)=1$ (since $F_x(\pi)=0$) with energy $O(h^{-1})$. Setting
$V[W]=\int(W_y^2-W_x^2)/p$ and writing $R_k$ for the inverse of $a_0+kV$ on
$F^\perp$ (where $V$ is uniformly energy-bounded and $V[F,\cdot]$ has bounded
dual norm), we obtain $\langle\ell,R_k\ell\rangle\asymp h$ for small $k$,
and the scalar Schur form on $F$ is
$kI_F-\langle-\epsilon\ell+kV[F,\cdot],R_k(-\epsilon\ell+kV[F,\cdot])\rangle$;
testing $k=s\epsilon^2h$ with small and large fixed $s$ makes the mixed
$O(\epsilon k\sqrt h)$ and $O(k^2)$ terms $o(\epsilon^2h)$ and gives
opposite signs, locating $k_B\asymp\epsilon^{5/2}$.

In sector~$A$, the limiting vector $v_1$ above satisfies all essential
conditions with $a_{0,1}[v_1]=0$; choosing a smooth $Y=(0,\eta)$ with
$\eta(0)=0$ and $\eta(\pi)=1$ gives $a_{0,1}[v_1,Y]=(v_1)_y'(\pi)=1$ and
hence $a_{0,1}[v_1-sY]<0$ for small $s>0$. Since the finite-$e$ Kepler
energy converges to $a_{0,1}[v_1-sY]$ while the tangential positive mass
term is at most $Ck\int_0^\pi p^{-1}\le Ck/\sqrt\epsilon$, this trial vector
stays strictly negative up to $k=c\sqrt\epsilon$ for a fixed $c>0$, placing
the second crossing in sector~$A$ with $k_A\ge c\sqrt\epsilon$ and giving
strict negative indices $2,1,0$.
\end{proof}

\subsection{Proof of the uniform mass partition}
For the terminal block, set
\[
 \begin{gathered}
 Q=Q_h,\qquad x=Q/(m+\nu),\qquad
 a=Q_{h-1}/Q,\qquad b=Q_{h+1}/Q,\\
 d=\nu/Q,\qquad k=3(d+2)/2,\qquad x_s=1/(2+d),
 \end{gathered}
\]
so that $a,b\to1$ and $d\to0$ on either parity as $n\to\infty$. The physical
stiffness is $H_K+xK$ ($K=\operatorname{diag}(a,b)-kX$), which is diagonal
and at least $3I/2$ at $x_s$. Putting $B=\max(a,b)$, $c_-=k+\sqrt{ab}$, and
$c_+=k+3B$, the physical sector $L_p(x)$ obeys on its form domain for all
twists
\begin{equation}\label{iv-high:comp}
 L_L(c_-x)\ \le\ L_p(x)\ \le (1+2Bx)L_L\!\left(\frac{c_+x}{1+2Bx}\right),
\end{equation}
because the first difference is the nonnegative matrix
$x\left(\begin{smallmatrix}a&\sqrt{ab}\\\sqrt{ab}&b\end{smallmatrix}\right)/p$
and the second is $x(2BL_L(3/2)-\operatorname{diag}(a,b)/p)$ with
$L_L(3/2)\ge(2p)^{-1}$ at every finite $e$ and unit twist.

\begin{proof}[Proof of Theorem~\ref{iv-high:collar}]
Consider a sequence $n\to\infty$, $e\uparrow1$ along which the essential
spectrum lies on the unit circle. Any subsequential limit $\gamma\to g\in(0,\infty)$
is ruled out by Theorem~\ref{iv-high:band}, which supplies an ordinary block
with off-circle spectrum. If $\gamma\to\infty$, put $S^2=n^3/(m+\nu)\to\infty$,
so that the unscaled terminal stiffness $H$ obeys
$H/S^2\to q_*\left(\begin{smallmatrix}1&-3\\-3&1\end{smallmatrix}\right)$.
Denoting the eigenvalues of the unscaled matrix $H$ by $-A_n^2<0$ and
$D_n^2>0$ ($A_n,D_n>0$), we have
\[
 A_n/S\longrightarrow\sqrt{2q_*},\qquad D_n/S\longrightarrow2\sqrt{q_*},
\]
and in particular $D_n\to\infty$. Changing time via $d\sigma=dt/\sqrt p$ and using
the state $(|H|^{1/2}u,\sqrt p\,u')$ yields $y_\sigma=(A_0+E)y$ with
\[
 A_0=\begin{pmatrix}0& |H|^{1/2}\\
          \operatorname{sgn}(H)|H|^{1/2}&0\end{pmatrix},
 \qquad E_{22}=2i\sqrt p\,Z+\frac{p'}{2\sqrt p}I
\]
(all other entries of $E$ vanishing). Here $A_0$ is normal with spectrum
$\{D_n,-D_n,iA_n,-iA_n\}$ and $\|E\|^2=4p+(p')^2/(4p)\le4(1+e)$ (as
$15p/4+1/2+(e^2-1)/(4p)$ increases with $p$). Setting $T=\int dt/\sqrt p$,
Fourier series on any unit twist of the $\sigma$-interval give
$\|(\partial_\sigma+\xi-A_0)^{-1}\|\le 1/\operatorname{dist}(\xi,\{-D_n,0,D_n\})$
whenever the distance is positive, forbidding any multiplier of modulus
$e^{\xi T}$ for $A_0+uE$ ($0\le u\le1$) when the distance exceeds
$2\sqrt{1+e}$; as $D_n\to\infty$, the circle $\xi=D_n/2$ isolates one simple
expanding root at $u=0$ and therefore at $u=1$, a contradiction. Thus we
are left with $\gamma\to0$, whence $x\to0$.

For the periodic twist, $L_L(c_-x)$ is strictly positive for small $x$, so
Lemma~\ref{iv-high:period} yields $16\ge|\det(M_p-I)|\ge P(c_-x)$; since
$P$ increases on $(0,3/2)$ and $P(\epsilon^{3/4})\to\infty$, we first obtain
$c_-x<\epsilon^{3/4}$ and then $16\ge c\epsilon^{-3}x^3$, or $x=O(\epsilon)$.
Let $r_B<r_A$ be the two physical antiperiodic roots in $(0,x_s)$, where the
negative index takes the values $2,1,0$ in order of increasing $x$ by the
finite-ring proof. Applying \eqref{iv-high:comp} to the strict negative
index and using Lemma~\ref{iv-high:ap} gives
\begin{equation}\label{iv-high:bracket}
 \frac{k_B}{c_+-2Bk_B}\le r_B\le\frac{k_B}{c_-},\qquad
 r_A\ge c\sqrt\epsilon
\end{equation}
(using that the upper comparator retains one negative direction at
$c'\sqrt\epsilon$), with all test parameters uniformly in $(0,x_s)$ and
$r_B\asymp\epsilon^{5/2}$.

To control the remaining characteristic masses of the antiperiodic problem,
set $L_s=L_p(x_s)$ and $\mathcal B=L_s^{-1/2}(K/p)L_s^{-1/2}$ on the
antiperiodic space. Since $L_s\ge1/(2p)\ge1/4$ and
$L_s\ge-\partial^2/2-2I$ by Cauchy--Schwarz, a convex combination gives
$L_s\ge c(1-\partial^2)$, and in the half-integer Fourier basis
$(1-\partial^2)^{-1}$ has bounded diagonal kernel, yielding
\[
 \|\mathcal B\|_1\le
 \|K\|\,\|p^{-1/2}L_s^{-1/2}\|_{\mathrm{HS}}^2
 \le C\int_0^{2\pi}p^{-1}\,dt=O(\epsilon^{-1/2})
\]
uniformly in $n$. By \eqref{iv-high:var}, the nonzero eigenvalues $\lambda_j$
of $\mathcal B$ give the exact entire-function product normalized at the
Kepler point ($r_j=x_s-1/\lambda_j$),
\[
 \det(M_p(x)+I)/16=\prod_j(1-x/r_j),
\]
since both sides have the same logarithmic derivative when normalized at
$x_s$ and all Kepler multipliers at $x=0$ equal $+1$. Every $r_j$ is real,
with only $r_B,r_A\in(0,x_s)$; negative $r_j$ contribute factors at least
$1$, while for $r_j>x_s$ one has $0<1/r_j\le|\lambda_j|$, bounding their
product below by $\exp(-2x\|\mathcal B\|_1)$ for $x<x_s/2$. Because
$x/r_A=O(\sqrt\epsilon)$, an all-unit spectrum forces
$16\ge|\det(M_p+I)|\ge16|1-x/r_B|(1-o(1))$, whence $x\le(2+o(1))r_B$
(including defective unit roots).

Now assume $m<b_n(e)$. By Theorem~\ref{iv-fin:threshold}, $x>r_B$ for both
parities, so $r_B<x<r_A$ and $\det(M_p+I)<0$. For even $n$, the real
four-dimensional monic characteristic polynomial negative at $-1$ immediately
has a real root below $-1$. For odd $n$, the upper comparison parameter
$k'=c_+x/(1+2Bx)$ satisfies $k_B<k'<k_A$ by \eqref{iv-high:bracket}, $x>r_B$,
and $x=O(\epsilon^{5/2})$; writing the real symplectic comparator polynomial
as $(z^2-uz+1)(z^2-vz+1)$, it equals $16$ at $z=-1$ for $k=0$ and changes
sign at the simple crossing $k_B$ before $k'$ by Lemma~\ref{iv-high:ap} and
\eqref{iv-high:var}. Thus $(2+u)(2+v)<0$, forcing real $u<-2<v$ after
relabeling, while $(2-u)(2-v)=P(k')>0$ gives $v<2$, yielding a negative
real reciprocal pair $z,z^{-1}$ and a conjugate unit pair $e^{\pm i\phi}$ as
in \cite[Theorem~1.2(x)]{HLS}. By Lemma~\ref{iv-high:period},
$(2-z-z^{-1})(2-2\cos\phi)=P(k')=O(\epsilon^{9/2})$ with first factor at
least $4$, so the unit pair approaches $+1$; hence the comparator has no
twisted kernel on $\pi/3\le\theta\le5\pi/3$ and maintains antiperiodic
index one across this arc. By \eqref{iv-high:comp}, the physical sector has
a strict negative direction at every phase in this arc, forcing
$m>v_h(e,\theta)$ while $m<b_n\le u_h(e,\theta)$ in the two-root
description of Theorem~\ref{iv-fin:threshold} and thus ruling out unit
multipliers on $[\pi/3,5\pi/3]$. If all four multipliers lay on the unit
circle, their arguments could be chosen in $(-\pi/3,\pi/3)$ and would sum to
zero (since $\det M_p=1$), giving
$\det(M_p+I)=16\prod_{j=1}^4\cos(\theta_j/2)>0$, a contradiction. Therefore a
joint pair $(N,e_0)$ exists, and the equality and stable-ray assertions
follow from Theorem~\ref{iv-fin:threshold}. Finally, at $m=b_n(e)$ the
all-unit spectrum gives $r_B\le x\le(2+o(1))r_B$ as $n\to\infty$,
$e\uparrow1$, whence $x\asymp\epsilon^{5/2}$, and since $Q/n^3\to q_*>0$ and
$\nu/Q\to0$, we obtain $b_n(e)/n^3\asymp\epsilon^{-5/2}$ with absolute
comparison constants.
\end{proof}

\subsection{The height scale on the whole eccentricity interval}
The near-circular classification describes each individual gap.
The collision estimate and the elliptic mass law exclude the return of
additional stable intervals at larger eccentricities.
\begin{corollary}[Height of the last window]\label{iv-win-last}
Let \(e_{\rm last}(n)\) be the supremum of eccentricities admitting an open
interval of linear stability outside the unbounded central mass interval.
There exist \(0<c<C\) and \(N_0\) such that for every integer \(n\ge N_0\),
\[
 c/n\le e_{\rm last}(n)\le C/n ,
\]
and for every \(C/n\le e<1\) and \(m>0\), the classification coincides with
Theorem~\ref{iv-lim-maxwell} using the finite threshold \(b_n(e)\).
\end{corollary}
\begin{proof}
The uniform bounds on initial width and closure speed give an upper bound
\(C_1/n\) in the near-circular regime (including for isolated tips), while
\eqref{iv-win-tip} on a compact subinterval of \((x_R,1/2)\) gives a lower
bound \(c/n\) for at least one open window. Choosing \(C>C_1\) and
combining the classification of Theorem~\ref{iv-high:collar} on
\(E_1<e<1\) with Theorem~\ref{iv-lim-maxwell} on \([E,E_1]\) (enlarging
\(N_0\) if needed, and noting that equality \(m=b_n(e)\) is covered by
Theorem~\ref{iv-fin:threshold}) proves the corollary, with all constants
existential and no numerical onset \(N_0\) specified.
\end{proof}

\section{The limiting height of the last window}\label{iv-new:section}
\begin{theorem}[Height of the last window]\label{iv-new:last}
Along the full sequence of integers,
\[
 e_{\rm last}(n)=\frac{L}{n}+O(n^{-2}),\qquad
 L=\frac{t_Aq'(x_R)}{2s_*q(x_R)},\qquad q(x_R)=q_*t_A/t_R .
\]
Here $1/4<x_R<1/2$, with constants from \eqref{iv-lim-circle} and
\eqref{iv-win-opening}. For large $n$, this is the largest eccentricity
of a subthreshold spectrally stable point.
\end{theorem}
\begin{proof}
Write $x_j=j/n$, $r_n=(1+\log n)/n^2$, and $f=t_Aq'/(2s_*q)$, so that
\eqref{iv-win-tip} gives the pre-truncation closure height
$\widehat e_j=f(x_j)/n+O(n^{-2})$ uniformly over all adjacent pairs.
Every physical window has positive initial width $g_j^+(0)<H_n(0)$, which
forces $x_j\ge x_R-O(r_n)$ by \eqref{iv-win-cap} and $(t_A/q)'(x_R)<0$;
since $q''<0$ on $[1/4,1/2]$, the function $f$ decreases there with bounded
derivative, yielding $e_{\rm last}(n)\le L/n+O(n^{-2})$ even when the
outermost window is truncated by $H_n$. Conversely, taking
$j=\lceil nx_R\rceil+2$ places $1/n\le x_{j-1}-x_R<2/n$ and hence
$H_n(0)-g_{j-1}^-(0)\ge c/n$ for large $n$; because the tongue edge
$g_{j-1}^-(e)$ decreases in $e$ while each terminal fold shifts by only
$O(e^2)$ by evenness, this window avoids truncation and reaches its
ordinary tip at $\widehat e_j=L/n+O(n^{-2})$.

Finally, by Corollary~\ref{iv-win-last} and Theorem~\ref{iv-win-windows},
every subthreshold spectrally stable point lies in one of these closed
gaps; since their widths decrease strictly in $e$, each positive closure
has an open linearly stable interval immediately below it, so the largest
closure height coincides with $e_{\rm last}(n)$ and is attained at a
spectrally stable point.
\end{proof}

\begin{corollary}[An enclosure of the limiting coefficient]\label{iv:height-decimal}
The constant of Theorem~\ref{iv-new:last} satisfies
\(0.73774438<L<0.73774442\).
\end{corollary}
\begin{proof}
Write $y=1-2x$ and $J(y)=8\pi^3q(x)$, so that
$J''(y)=-\pi^2\log(2\cos(\pi y/2))$ with $J'(0)=0$ and $J(0)=7\zeta(3)/4$.
Euler's cosine product yields
$-\log\cos(\pi y/2)=\sum_{k\ge1}M_k y^{2k}/k$ with
$M_k=\sum_{j\ge0}(2j+1)^{-2k}$; retaining ten terms with the exact first
three moments and approximating $M_k$ by $1+3^{-2k}$ for $4\le k\le10$
leaves omitted odd summands totaling less than $3\cdot5^{-2k}/2$, so
integrating twice produces a rational polynomial approximating $J$ within
$6\cdot10^{-11}$ and $-J'$ within $2\cdot10^{-9}$ throughout
$0\le y\le9/20$. Evaluating $J(1-2x)-J(0)t_A/t_R$ at $x=0.3106655667$ and
$x=0.3106655669$ gives opposite signs in increasing order, enclosing $x_R$,
and the corresponding derivative bounds yield the stated enclosure for $L$
because $q''<0$ on this interval (the geometric remainders and rational
substitutions are recorded in \texttt{symbol-enclosures.md} in the
finite-ring supplement).
\end{proof}

\section{An explicit rectangle for subthreshold stability}\label{iv:rectangle-sec}

The subthreshold stable set can be enclosed uniformly for all \(n\ge5000\) by
combining a near-circular resonance test with two-pole comparison at
intermediate eccentricities, explicit estimates near collision, and trial-form
bounds at two fixed inverse masses.

\begin{theorem}[The subthreshold rectangle]\label{iv:rectangle}
Let \(n\ge5000\) be an integer and let \(0<e<1\). If \(0<m<b_n(e)\) and
the physical planar essential return is spectrally stable, then
\[
                   \frac74<\gamma<\frac73,\qquad 0<e<\frac1n .
\]
In particular, subthreshold spectral stability on any of the three positive
parameter edges is excluded, including at isolated parameter values.
\end{theorem}

\begin{proof}
Write \(q_j=Q_j/n^3\), \(T_j=Q_j/m\), and \(t_j=Q_j/(m+\nu)\), and work with
the physical stiffnesses of \eqref{iv-fin:coeff} on their original twisted form
and operator domains. All decimals below denote exact rationals, and the guide
to the finite-ring supplement collects the polygonal sum, near-circular, and
collision estimates under the heading \emph{The subthreshold rectangle}.

\emph{Propagation from a terminal mass.}
Suppose \(m_0>2Q_h\) and the terminal form at \(m_0\) has index one and zero
nullity throughout the closed left semicircle of twists. For even \(n\), the
antiperiodic test places \(m_0\) between the terminal mass roots
\(v_h(e,\pi)\) and \(u_h(e,\pi)=b_n(e)\), so the intervening interval is
unstable by Theorem~\ref{iv-fin:threshold}. For odd \(n\), the two simple
downward crossings yield \(v_h(e,\theta)<m_0<u_h(e,\theta)\) at every twist on
that arc, and since \(b_n(e)=\min_\theta u_h(e,\theta)\), the same inequalities
hold for every \(m_0\le m<b_n(e)\). At each such mass the antiperiodic
characteristic determinant \(\det(I+M_h)\) is negative because a single simple
transverse antiperiodic crossing intervenes as the mass decreases from the
Kepler limit, where the determinant equals \(16\) (Lemmas~\ref{iv-fin:mass}
and~\ref{iv-fin:ground}). If all four multipliers had unit modulus, left-arc
exclusion would force their arguments \(\theta_k\) into \((-\pi/2,\pi/2)\);
since \(\det M_h=1\) and \(|\sum_k\theta_k|<2\pi\) imply \(\sum_k\theta_k=0\),
we would obtain \(\det(I+M_h)=16\prod_k\cos(\theta_k/2)>0\), a contradiction.
Conjugate reciprocity therefore supplies an expanding multiplier in the
physical system.

\emph{The inverse-mass bounds for \(e\le 0.01\).}
Work in circular coordinates and let \(X\) interchange the two coordinates.
At a terminal reference value \(\gamma=G\), define
\[
 q_0=0.00848,\qquad A_0=\tfrac32+Gq_0,\qquad C=\tfrac32-3Gq_0 .
\]
Because the polygonal sum estimates give \(|q_h-q_0|<0.000001072\),
\(\nu/n^3<0.000000061\), and an intrinsic terminal polarization error of at most
\(0.111G/n^2\) for either parity, the terminal matrix differs from \(A_0I+CX\)
in norm, for \(G=7/4,\,7/3\), by at most
\[
 4G(0.000001072)+1.5G(0.000000061)
   +4G^2(0.00855)(0.000000061)+0.00000025 .
\]
At \(G=7/4\) this norm bound is less than \(0.000008\). Compress the
antiperiodic form to the Fourier harmonics \(k=1/2,-1/2\), polarized
respectively by the unit vectors along \((1,v)\) and \(X(1,v)\) with
\(v=-0.52622\). For the comparator, the diagonal entry at \(e=0\) is
\[
 D=\frac{-0.75+1.25v^2}{1+v^2}+U,\qquad
 U=A_0+\frac{2Cv}{1+v^2},
\]
while the complex Fourier coefficient of \(e^{it}\) in \(1/p\) multiplies the
off-diagonal factor \(W=C+2A_0v/(1+v^2)\). Direct substitution yields
\(D<-0.0010654\), \(U<0.3153\), and \(|W|<0.207\). On \(e\le 0.01\) the mean of
\(1/p\) exceeds \(1\) by less than \(0.000051\) and its first Fourier
coefficient has modulus less than \(0.005001\), so the larger compressed
eigenvalue is bounded above by
\[
 -0.0010654+0.3153(0.000051)+0.207(0.005001)+0.000008/0.99<-0.000006.
\]
Since \(m>2Q_h\) at this mass, two strictly negative directions place \(m\)
strictly above \(u_h(e,\pi)\ge b_n(e)\), excluding every subthreshold mass with
\(\gamma\le7/4\).

At \(G=7/3\), the norm error is less than \(0.000011\). Setting
\(A=A_0-0.000011\) and \(H_*=AI+CX\succ0\), the potential is bounded below by
\((1-e\cos t)H_*\). After constant congruence by \(H_*^{-1/2}\), retain the two
polarizations at \(k=\alpha-1\) for a twist \(\exp(2\pi i\alpha)\) with
\(0\le\alpha\le1/2\) (reflecting the retained frequency and interchanging
polarizations in the comparator for negative twists), so that the complement
has squared frequencies \(z\in[0,1/4]\cup[1,\infty)\). Before congruence, the
single-frequency matrix with stiffness factor \(f\) has trace \(2(z+fA)\) and
determinant
\[
              D_f(z)=z^2-2(2-fA)z+f^2(A^2-C^2).
\]
At \(f=0.96\) its vertex lies in \((1/4,1)\) with \(fA>1\),
\(D_f(1/4)>0.00789\), and \(D_f(1)>0.13387\), so the complement after congruence
has spectral gap at least \(0.04-e\). Because the coupling to the two adjacent
harmonics has norm \(e/\sqrt2\), the Schur loss at the retained frequency is at
most \(e^2/[2(0.04-e)]\le1/600\); since \(fA>1\) and
\(\min_{z\in\mathbb R}D_f(z)>0.0004395\) at \(f=599/600\), the retained form
remains strictly positive after this loss. By affinity in \((m+\nu)^{-1}\),
positivity at every twist persists down to the positive decoupling mass
\(2Q_h\) of Lemma~\ref{iv-fin:mass} (whose inverse mass exceeds \(50\)), so the
terminal sector admits no unit multiplier throughout this interval. Since the
large-inverse-mass estimate in the supplement covers \(\gamma\ge32\) (including
equality) for \(n\ge512\) and all \(e<1\), the overlap excludes every
\(\gamma\ge7/3\) on \(e\le 0.01\).

\emph{The near-circular strip \(1/n\le e\le 0.001\).}
The lateral bounds reduce the range to \(7/4<\gamma<7/3<2.35\). Set
\(t_A=(25-\sqrt{601})/32\). If \(T_h\ge t_A\), choose the physical \(t_j\)
closest to \(t_A/(1+\gamma\nu/n^3)\): the polygonal spacing bound in the
finite-ring supplement gives \(n|T_j-t_A|<0.024970\), while the block's own
circular center \(T_0(j)\) satisfies \(n|T_0(j)-t_A|<0.00034\), whence
\[
                  |T_j-T_0(j)|<0.02531/n<0.026e.
\]
The exact two-harmonic reduction and inner-band estimate in the near-circular
calculation locate two zeros of the phase determinant in
\(|\kappa-\kappa_0|<0.012\) (with twist \(\exp(2\pi i(1/2+\kappa))\)) and bound
its unique maximum on the closed real diameter by \(-0.006e^2\), forcing both
zeros to have \(\operatorname{Im}\kappa\ne0\); their multipliers therefore lie
off the unit circle, and conjugate reciprocity yields an expanding multiplier
(in the first-site estimate for the eliminated half-line one may use
\(3.56\cdot1.254/[4(1-0.006)]<1.13\)). If instead \(T_h<t_A\), apply the same
local exclusion at the terminal reference mass where \(T_h=t_A\) (so
\(m_0>2Q_h\)), together with the form comparison on the rest of the left
semicircle in the terminal comparison, to obtain index one and zero nullity on
the entire closed arc; terminal propagation then excludes the remaining
subthreshold masses because \(T_h<t_A\) implies \(m>m_0\).

\emph{Intermediate and high eccentricities.}
Set \(t_\star=0.01514683\) as in Proposition~\ref{iv:middle-transport}. When
\(t_h\ge t_\star\), select the physical \(t_j\) closest to \(t_\star\) (using
the terminal index up to the odd terminal half-cell) and compare its stiffness
in the constant real frame with \(\operatorname{diag}(4t_\star,3-2t_\star)\)
ordered weak-first. Combining the spacing, diagonal, and polarization
allowances from the polygonal sum estimates yields norm error bounds
\[
 4(0.027625)/5000+0.000000235+0.00001188<0.000035 \qquad (\gamma\le2.5)
\]
and
\[
 4(0.0000855)+0.000003904+0.0001689<0.00052 \qquad (\gamma\le32).
\]
Because \(t_1=0\) and both spacing bounds are smaller than \(t_\star\), the
selected index satisfies \(j\ge2\), so Proposition~\ref{iv:middle-transport}
excludes \(e\in[0.001,0.01]\) with \(\gamma\le2.5\) as well as
\(e\in[0.01,0.9]\) with \(\gamma\le32\). When \(t_h<t_\star\), the same
comparison at the terminal reference mass \(m_0=Q_h/t_\star-\nu>2Q_h\) (whose
inverse mass is below \(1.89\), since \(q(1/2)\ge1/(4\pi^3)\) and
\(|q_h-q(1/2)|<7.2\cdot10^{-8}\) for the limiting symbol in \eqref{iv-lim-q})
yields index one and zero nullity on the closed left semicircle, so terminal
propagation covers \(m>m_0\). The lateral bound above handles the remaining
inverse masses on \(e\in[0.001,0.01]\), while the analytic \(\gamma\ge32\) bound
covers those on \(e\in[0.01,0.9]\).

Finally, on \(0.9\le e<1\) the explicit collision comparison in the supplement
excludes every subthreshold mass for \(n\ge5000\), using the real Lagrange
spectral classification and physical terminal twisted forms (including the
nonreal minimizing phase for odd \(n\)). Hence every subthreshold parameter
outside the open rectangle has an expanding multiplier in at least one physical
sector.
\end{proof}

The estimates entering Theorem~\ref{iv:rectangle} may be verified in the order
summarized below, where file names refer to the links under \emph{The
subthreshold rectangle} in the finite-ring supplement.
\begin{center}\small
\begin{tabular}{@{}p{.24\linewidth}p{.69\linewidth}@{}}
\toprule
Range or input & Estimate and location \\
\midrule
Physical integer modes & The mesh and stiffness errors are bounded in
\texttt{MESH\_5000.txt}. The two lateral mass bounds are proved above.\\
$1/n\le e\le 0.001$ & \texttt{FOURIER.txt}, \texttt{INNER\_BAND.txt}
and \texttt{TERMINAL.txt} give the resonance width and the terminal comparison.\\
$0.001\le e\le 0.9$ & Proposition~\ref{iv:middle-transport} gives the two-pole
comparison on two closed bands. \texttt{middle-transport.py} recomputes
the finite rational inequalities.\\
$0.9\le e<1$ & \texttt{high/PROOF.txt} gives the collision comparison for
both parities. \texttt{LARGE\_N\_TAIL.txt} covers $\gamma\ge32$ for all $e<1$.\\
\bottomrule
\end{tabular}
\end{center}
All of these estimates have written proofs, with an optional check in
rational arithmetic on the intermediate eccentricity intervals. The next
section uses finite-ring interval certificates for the sharper bounds.

\section{Effective bounds for finite rings}\label{iv:finite-section}

Whereas the \(1/n\) scale and its limiting coefficient describe large rings,
we now classify all masses for every \(n\ge8\) above the sufficient
eccentricity bound \(e\ge0.98/n\), analyze ordinary tongue contacts at
finite wave number, and illustrate the effects of retaining physical integer
modes through two octagonal calculations.
\subsection{Subthreshold instability above an explicit eccentricity for \texorpdfstring{\(n\ge8\)}{n >= 8}}
\begin{theorem}[Mass classification above an explicit eccentricity]\label{iv-new:mass}
For every integer \(n\ge8\) and every \(0.98/n\le e<1\), the following
statements classify the physical planar essential return.
\[
\begin{array}{ll}
 0<m<b_n(e) & \text{a multiplier has modulus strictly greater than one},\\
 m=b_n(e) & \text{spectral stability with a terminal Jordan block of size two},\\
 m>b_n(e) & \text{the return is linearly stable}.
\end{array}
\]
For \(n\ge5000\) the same conclusions hold on \(0.7398/n\le e<1\).
In fact the sufficient lower endpoints for \(8\le n\le23\),
\(24\le n\le174\), and \(175\le n\le5000\) are
\(0.94714/n,0.98/n,0.86307/n\), respectively.
\end{theorem}

The proof in Appendix~\ref{iv:mass-proof} covers the mass axis by physical
integer modes: near the circle it compares each detuning against the width of a
half-frequency resonance, while away from the circle either a comparison on the
closed left semicircle or a positive form across all twists detects an
expanding multiplier. For \(175\le n<5000\) the intermediate-eccentricity
comparison relies on the same two-pole pencil as Theorem~\ref{iv:rectangle},
whereas the terminal form estimates at the outer inverse-mass endpoints and
the smaller-ring certificates are supplied separately.

\subsection{The ordinary tip curve at finite wave number}\label{iv-abel:section}

While the height in Theorem~\ref{iv-new:last} tracks the last surviving
physical window, continuing the collision of two adjacent tongue edges in the
spatial wave number defines a mass-dependent curve whose precise form depends
on the interpolation of the polygonal symbol. Put
$\delta=1/n$, $h=\lfloor n/2\rfloor$, $y_j=\pi j/n$, and set
\begin{equation}\label{iv-abel:symbol}
 P(x)=\sum_{j=1}^{h}{}'
 \frac{\cos(2y_j)-\cos(2\pi jx)}{n^3(2\sin y_j)^3},
\end{equation}
where the prime gives weight $1/2$ to the last summand when $n$ is even, so
that $P(j/n)=Q_j/n^3$ and $P(1-x)=P(x)$. Setting $P_\pm=P(x\pm\delta)$, we
extend the shape variables of \eqref{iv-win-shape} by
\[
 S=\frac{P_++P_--2P}{2P},\qquad D=\frac{P_+-P_-}{2P},\qquad
 V=\frac{\nu}{n^3P},\qquad T=\gamma P,\qquad \gamma=\frac{n^3}{m}.
\]
Write $\sigma=(S,D,V)$ and $G^\pm(x,e)=T_\pm(e,\sigma(x))/P(x)$, where $T_\pm$
are the two edges emerging from the circular frequencies whose difference is
one, as in \eqref{iv-win-physical}; at an integer spatial mode these give edges
of the physical Floquet spectrum, while at general $x$ the same formulas define
an auxiliary two-position equation.

\begin{theorem}[The finite-ring ordinary tip curve]\label{iv-abel:graph}
For every integer $n\ge48$ and $1/4\le x\le1/2$, there is exactly one
$E_n(x)\in(0,0.032]$ for which
\begin{equation}\label{iv-abel:contact}
 G^+(x,E_n(x))=G^-(x-\delta,E_n(x))=:\gamma_n(x).
\end{equation}
The inverse mass $\gamma_n(x)$ is strictly decreasing, and the curve is
a real-analytic graph $e=R_n(\gamma)$ across both ends of the interval
\[
 J_n=\gamma_n([1/4,1/2])=[\gamma_n(1/2),\gamma_n(1/4)],
 \qquad 0<R_n(\gamma)<1.478/n.
\]
If $\gamma\in J_n$, $R_n(\gamma)<e<1$, and $m=n^3/\gamma<b_n(e)$,
the planar essential return has a multiplier of modulus greater than
one. For $\gamma=\gamma_n(x)$ and $E_n(x)<e\le0.032$, the sector
$j=\lfloor nx\rfloor$ itself has such a multiplier. If $nx$ is
nonintegral, the same sector already expands at $e=E_n(x)$.
\end{theorem}

\begin{proof}
We treat the spectral and spatial estimates in turn. For the spectral estimate,
work on the real parameter box
\[
 0\le e\le 0.032,\quad -0.006\le S\le0,\quad |D|\le0.11,
 \quad 0\le V\le0.06 .
\]
At the circular center $T_0(\sigma)$ the two resonant frequencies are
$\kappa_0\pm1/2$. In the two-site Fourier reduction, setting $T=T_0+eg$ and
$\kappa=\kappa_0+ew$, the determinant divided by $e^2$ extends analytically to
$e=0$; its maximum in $w$ is strictly negative for $|g|\le 0.026$ and positive
at $g=\pm0.035$, while on either outer strip its $g$-derivative has the sign of
$g$. The two zeros of the maximum therefore determine the actual tongue edges
while the other two real phases remain simple, so the reciprocal-conjugate pair
between the edges provides an expanding multiplier. Interval enclosures of the
stationary equation and its derivatives yield
\begin{align}
&T_0<0.015188,\quad T_\pm>0.013699,\quad
  \pm\partial_eT_\pm>0.010,\nonumber\\
& |\partial_ST_\pm|<0.016,\qquad |\partial_DT_\pm|\le 0.18|D|,
 \qquad |\partial_VT_\pm|<0.018,\label{iv-abel:shape}
\end{align}
with the strip $|T-T_0|\le0.026e$ lying strictly inside the unstable band for
$e>0$, while for $T_0$ the three derivative bounds sharpen to $0.0046$,
$0.0012|D|$, and $0.006$. The electronic supplement \texttt{ordinary\_tips}
records the determinant, the full real-phase count, and these enclosures; after
nine sites on each side, any term of the Neumann series based at the second
site requires at least sixteen steps to reach an omitted site and return, and
the resulting tail bound also controls derivatives via Cauchy's estimate, so
the interval computation applies to the full infinite Fourier equation.

For the spatial estimate, set $A=1/4$, $a=A-\delta$, $r=3/8$, $u=\pi x$,
$s=\sin u$, and $r_j=(y_j/\sin y_j)^3$, noting that $s>3/5$ on
$[A-2\delta,1/2+\delta]$. Subtracting the Fourier series
$2\pi q''=-\log(2s)$ from $2\pi P''$ yields coefficients $f_j=(r_j-1)/j$ for
$1\le j\le h$ and $f_j=-1/j$ thereafter, prior to the even endpoint correction.
With $f_0=0$, one summation by parts gives
\[
 2s\sum_{j\ge1} f_j\cos(2ju)
 =\sum_{j\ge0}(f_j-f_{j+1})\sin((2j+1)u).
\]
Because $(y/\sin y)^3$ has positive even Taylor coefficients, $(r_j-1)/j$
increases convexly up to $h$ with final increment at most
$(2r_h+1)/h^2<9/h^2$, whereas beyond the jump the increments decrease in
modulus from a value below $1/h^2$. A second summation by parts, bounding
consecutive sine sums by $1/s$, controls both remainders by $10/(h^2s)$, while
the jump $r_h/h-1/[h(h+1)]$ has leading sine combining (for even $n$) with the
half-weight correction into $\cos u\sin(2hu)$. For either parity we therefore
obtain
\begin{equation}\label{iv-abel:curv}
 |2\pi P''+\log(2s)|\le
 \frac{2/h+1/(2h^2)}{s}+\frac{5}{h^2s^2}.
\end{equation}
Since $h\ge24$, this implies $0<-P''<0.126$ on the extended interval and
$-P''>0.080$ on $[r,1/2]$, whence $P'>0$ on $[a,1/2)$ before its reflected zero
at $1/2$.

Two further ingredients convert this curvature estimate into a height bound.
First, comparing the positive Fourier series for $P+\nu/(2n^3)$ with $q$ via
$r_j\ge1+y_j^2/2$ yields $P(a)>0.0046909$ and $P(A)>0.0051862$, so the centered
second and first differences satisfy $|S|<0.005830$, $0\le D<0.109456$, and
$0<V<0.059201$, placing $\sigma$ inside the spectral box. Second, on the
quarter-wave interval $[a,A]$ we require the \emph{signed mean} of $P'-q'$:
summing its sine series twice by parts leaves an endpoint term of frequency
$n\pi$ in both parities whose weight is proportional to $1/s$ for odd $n$ and
to $\cot u$ for even $n$. For either decreasing positive weight $b$,
\[
 \left|\delta^{-1}\int_a^A b(x)\cos(n\pi x)\,dx\right|
 \le 2b(a)/\pi ,
\]
which keeps the mean error below $0.000140$. Putting
$W(x)=[P(x)-P(x-\delta)]/[P(x)+P(x-\delta)]$, positivity, monotonicity, and
concavity of $P$ make $W$ decreasing; the mean estimate then gives
$nW(A)<2.422$, while integrating $P'(x)\le0.126(1/2-x)$ gives $nW(r)<1.820$.

For clarity, the derivative bounds entering the final comparison are
\[
 P|\partial_xT_\pm|\le 0.01168 P',\qquad
 P|\partial_x T_0|\le
 \begin{cases}0.000673 P'& (a\le x\le r),\\
 0.002233 P'& (r<x\le1/2).
 \end{cases}
\]
They follow by differentiating the two centered differences and applying
\eqref{iv-abel:shape}: on $[a,r]$ one divides by $P'(r)>0.010$, whereas on
$[r,1/2]$ both the derivative of the second difference and the first difference
itself vanish at $1/2$, so integrating their derivative bounds from $1/2$
retains the common factor $1/2-x$ present in $P'$ (the supplement records both
normalized estimates and the exact rational arithmetic for these constants).
Because $0.01168<T_\pm$, we have $G^\pm_x<0$ for $x<1/2$, while reflection and
evenness of the edges in $D$ yield $G^\pm_x(1/2,e)=0$.

Setting $F(x,e)=G^+(x,e)-G^-(x-\delta,e)$, we have $F(x,0)<0$ and $F_e>0$.
Taking $K_0=0.000673$ for $x\le r$ and $0.002233$ otherwise (the latter bound
being valid on all of $[a,1/2]$), integrating $|\partial_x T_0|\le K_0P'/P$
gives
\[
 \frac{|F(x,0)|}{1/P(x)+1/P(x-\delta)}
       \le (0.015188+K_0)W(x).
\]
Since the strict inner band ensures that the normalized increase of $F$ exceeds
$0.026e$, its unique zero lies below
\[
 \frac{\max\{(0.015188+0.000673)2.422,\,
                (0.015188+0.002233)1.820\}}{0.026n}
 <\frac{1.478}{n}<0.032 .
\]
Implicit differentiation of \eqref{iv-abel:contact} at this zero yields
$\gamma_n'=(G_e^+G_x^--G_e^-G_x^+)/(G_e^+-G_e^-)<0$, where the minus edge is
evaluated at $x-\delta$ and therefore retains a negative slope even at $x=1/2$;
the analytic implicit and inverse function theorems then supply the stated
extensions.

Finally, $x-\delta\le j/n\le x$ for $j=\lfloor nx\rfloor$, so the spatial
monotonicity of both edges gives
$G^-(j/n,E_n(x))\le\gamma_n(x)\le G^+(j/n,E_n(x))$, with both inequalities
strict whenever $nx$ is nonintegral. Because the edges move outward as $e$
increases at fixed $\gamma_n(x)$, this proves the physical claim up to $0.032$
(including the odd terminal half-step), while for $0.032<e<1$ we have $e>1/n$
and Theorem~\ref{iv-new:mass} yields expansion on the stated side of $b_n(e)$.
\end{proof}

At an integer contact the two selected sectors lie on their respective edges,
whereas full-ring stability also depends on the remaining sectors and the
terminal Maxwell boundary can truncate the outer window, so the graph provides
a one-sided exclusion over its mass projection. Notice that the spatial proof
above holds uniformly for all $n\ge48$ and all real $x\in[1/4,1/2]$, while the
local spectral bounds in \eqref{iv-abel:shape} still use interval arithmetic.

\subsection{Window height and a cusp of the interpolated tip curve in the octagon}
Figure~\ref{iv:finite-windows} compares the bounded windows of three finite
rings. The octagon illustrates that the scaled height at a fixed order can
exceed the large-ring limit. Specifically, in the positive-eccentricity
half-plane let \(H\) be the supremum of \(e\) over the connected component of
the open full-ring linear stability region containing
\((\gamma,e)=(2.440553,0.09416)\); then
\[
   0.75328<8H<0.8,\qquad 8e_{\rm last}(8)\ge8H.
\]

For each physical sector write \(T=\operatorname{tr}M\) and let \(\sigma\) be
the second coefficient of its characteristic polynomial \(\chi\), so that under
\(z=(1+ix)/(1-ix)\) the real quartic \(p(x)=(1-ix)^4\chi(z)\) takes the form
\[
 p(x)=(2+2\Re T+\sigma)x^4+4\Im T(x^3+x)
       +(2\sigma-12)x^2+2-2\Re T+\sigma .
\]
Its leading coefficient is \(\chi(-1)\), which is nonzero at the test points,
so the real roots of \(p\) account for all unit multipliers with multiplicity.
At \((2.440553,0.09416)\) the Sturm count gives four distinct
real roots in each of the four physical sectors, whereas at the same
eccentricity sectors 3 and 2 have only two unit roots at \(\gamma=2.440425\)
and \(2.440680\), respectively. The exact frequency-difference-one resonances
of these two sectors lie at \(\gamma_L=2.0528938020\ldots\) and
\(\gamma_R=2.9732939123\ldots\). Along these vertical lines let \(D_j\) denote
the homogeneous Cayley discriminant of mode \(j\), which vanishes at the
circular resonance and is even in \(e\) by the half-period shift. On
\(0\le e\le0.1\) the removable quotients \(-D_3/e^2\) and \(-D_2/e^2\) have
lower bounds \(5.76\cdot10^7\) and \(4.38\cdot10^7\), respectively, while on
the top edge \(e=0.1\) one has \(-D_3>38353\) on \([\gamma_L,2.44]\) and
\(-D_2>30602\) on \([2.44,\gamma_R]\). The supplement records outward-rounded Taylor
enclosures of the shooting map, Chebyshev interpolation remainders, and dyadic interval
bounds for all four segments. Because a negative binary quartic discriminant
forces a nonreal projective conjugate pair, the stability component lies
strictly between the two unstable vertical boundaries and strictly below
\(e=0.1\), while the open stability neighborhood of this point gives the
strict lower bound. In particular, every constant \(C\) valid in
\(e_{\rm last}(n)\le C/n\) for all \(n\ge8\) must exceed \(0.75328\).

\begin{proposition}[Termination of the interpolated tip curve at a semicubical cusp in the octagon]
\label{iv-abel:octagon}
At $n=8$, continue the contact of the right edge of sector $3$ with
the left edge of sector $2$ towards smaller $\ell=8x$. The projection
to $(\gamma,e)$ has a semicubical cusp at
$(\ell,\gamma,e)\simeq(2.35192417,3.32515635,0.16318721)$.
Neither one-sided branch extends across this inverse mass as a $C^2$
graph. The actual fourth sector has an expanding multiplier throughout
a neighborhood of the cusp in the physical parameter plane.
\end{proposition}

\begin{proof}
At $\ell=3$ the two circular resonances open with opposite inverse-mass slopes,
and continuing their indicated edges produces a unique contact in
$0\le e\le 0.095$ at $(\gamma,e)\simeq(2.44054886,0.09416568)$. For general
$\ell$ let $d_\ell(\theta)$ denote the real characteristic determinant on the
unit circle, with the dependence on $(\gamma,e)$ suppressed, so that the common
contact solves
\[
 d_\ell(\theta)=d_\ell'(\theta)=0,\qquad
 d_{\ell-1}(\phi)=d_{\ell-1}'(\phi)=0.
\]
The octagon certificate in \texttt{ordinary\_tips} continues this zero from the
integer contact via overlapping interval implicit-function neighborhoods to an
endpoint where the $\theta$ root has order three, the $\phi$ root has order
two, and the four-equation Jacobian with respect to $(\ell,\gamma,e,\phi)$
remains invertible. Parametrizing by $\theta$ gives $(\ell',\gamma',e')=0$,
$\ell''>0$, $\gamma''<0$, and $\gamma''e'''-e''\gamma'''\ne0$, which are the
semicubical cusp conditions: even a one-sided $C^2$ graph would satisfy
$e-e_* = R'(\gamma_*)(\gamma-\gamma_*)+O((\gamma-\gamma_*)^2)$, and since
$\gamma-\gamma_*=O((\theta-\theta_*)^2)$, expanding through cubic order
contradicts the nonvanishing determinant.

For the physical fourth sector, let $a$ and $b$ denote the first trace and
second elementary symmetric coefficient of its return, so that the reciprocal
polynomial reduces in $y=\lambda+\lambda^{-1}$ to $y^2-ay+b-2$. On a closed box
containing the cusp in its interior, the enclosed discriminant satisfies
$a^2-4(b-2)<-42$ (using the full-period Taylor remainder documented in the
supplement), excluding unit-circle multipliers and yielding expansion by
reciprocity.
\end{proof}

Because this obstruction occurs at a nonintegral spatial frequency and at
$e>1/8$, it concerns continuation of the specified auxiliary graph; for
$9\le n\le47$, the behavior of this graph across the full interval $[1/4,1/2]$
remains open here.

\appendix
\section{Two-pole transport at intermediate eccentricities}\label{iv:middle-appendix}

\begin{proposition}[Two-pole transport at intermediate eccentricities]\label{iv:middle-transport}
Put \(t_\star=0.01514683\). Let \(D=\operatorname{diag}(d_1,d_2)\), where
\((d_1,d_2)=(4t_\star+\varepsilon,3-2t_\star+\varepsilon)\) and
\(\varepsilon=\pm r\). For each of the two choices
\[
 (r,E)=(0.000035,[0.001,0.01]),\qquad (0.00052,[0.01,0.9]),
\]
and every \(e\in E\), the two reduced characteristic roots of either
real comparator, in the coordinate \(\varrho=2-\lambda-\lambda^{-1}\), satisfy \(0<\varrho_-<2<4<\varrho_+\).
For any Hermitian stiffness between the two comparators in the same
physical frame, the twisted form has exactly one negative eigenvalue and
zero nullity on the closed left semicircle. Its four-state return has an
expanding multiplier.
\end{proposition}

\begin{proof}
\emph{The endpoint pencil.}
In the variable \(s=-z/\kappa\), \(z=\exp(it)\), set
\[
 \kappa=\frac{e}{1+\sqrt{1-e^2}},\qquad a=\kappa^2,\qquad
 b=1+a,\qquad \eta=\frac{1-a}{b},\qquad \Theta=s\partial_s ,
\]
so that \(s=0,1\) are the two singularities inside the unit circle. Writing
\(X(x_1,x_2)=(x_2,x_1)\) and expressing the weak-first position as
\(\operatorname{diag}(1,i)x\), the real position equation along their
connecting interval reads
\[
 \Theta^2x=2X\Theta x+fDx,\qquad f=\frac{bs}{(1-s)(1-as)}.
\]
Put \(\mu_D=(d_1+d_2)/2\), \(\ell_D=(d_2-d_1)/2\),
\(h_0=\mu_D-\mu_D^2+\ell_D^2/3\), \(h_1=\ell_D(1-2\mu_D/3)\), and
\(p_+=(1,1)\), \(p_-=(-1,1)\). The two regular solutions at zero have position
columns \(\phi,\psi\) with \(\phi/s^2\to p_+\) and
\(\psi(0)=-h_1p_++h_0p_-\), which by the resonance calculation below form a
basis of \(\operatorname{im}A\), where \(I+iA\) denotes the local monodromy at
zero. With \(I+iB\) for the second factor, the symmetric pencil of
\cite[Proposition~5.2 and Lemma~5.4]{HWmultiplicity} consists of the origin form \(g_A(Au,v)=\omega(u,v)\) and
the endpoint form \(\omega(u,Bv)\) on \(\operatorname{im}A\). Fixing the
remaining freedom in the regular basis by requiring \(g_A(\psi,\psi)=0\) in the
origin square-zero monodromy form gives \(g_A(\phi,\phi)=0\) and
\(g_A(\phi,\psi)=g=-4/(\pi b^2)\), while at the second pole the endpoint form
equals \(2\pi k/\eta\) on the limiting positions, where
\(k(x,y)=d_2x_2y_2-d_1x_1y_1\). Representing the origin and endpoint forms by
\(G\) and \(H\) in this null basis gives \(G_{11}=G_{22}=0\) and \(G_{12}=g\),
so the two-factor determinant identity of \cite[Proposition~5.2]{HWmultiplicity} yields
\[
 \det(M-\lambda I)=\lambda^2\,\frac{\det(H+\varrho G)}{\det G},
 \qquad \varrho=2-\lambda-\lambda^{-1}.
\]
Consequently, whenever the two columns lie in the same positive cone of \(k\),
the larger reduced characteristic root is
\[
 \varrho_+(a)=\frac{\pi^2}{2}\frac{b^3}{1-a}
       \left(k(\phi,\psi)+\sqrt{k(\phi,\phi)k(\psi,\psi)}\right)_{s=1},
\]
and all subsequent invocations of this real-pencil formula apply exclusively to
the real comparators.

We record the origin coefficients explicitly. Set $\Delta=d_1d_2$,
$(p_u,p_v)=(\ell_D\Delta/3,(1-\mu_D)\Delta/3)$ in the $p_+,p_-$ basis, and
define
\[
 c_u=\ell_D[(2\mu_D-3)^2+(4\mu_D-5)\Delta]/18-h_1h_0/4,\qquad
 c_v=\Delta(3-2\mu_D-\Delta)/24.
\]
Writing $x_0=(-h_1-h_0,-h_1+h_0)$, $p=(p_u-p_v,p_u+p_v)$, and
$c=(c_u-c_v,c_u+c_v)$ in the original weak-first coordinates, the first three
position coefficients of $\psi$ are
\[
 x_0,\qquad b p,\qquad b^2 c+a c_*(1,1),\qquad c_*=\ell_D(2\mu_D-3)/3 .
\]
Let $\psi^0$ have the prescribed value $\psi(0)$ with zero free plus
coefficient at degree two, and for the exponent $-2$ solution with leading
minus coefficient one, set both degree-zero resonant constants and the free
degree-two constant to zero. Applying the Euler divisors
$(n+\partial_L)(n\mp2+\partial_L)$ with $L=\log s$ produces the logarithmic
column $b^2\psi^0/2+\xi\phi$, where
\[
 \xi=-\ell_D b^2(2\mu_D-3)[b^2(\ell_D^2-\mu_D^2-2\mu_D)+3(1+a^2)]/18.
\]
Since the Wronskian of the exponent $-2$ solution with $\psi^0$ equals
$w_0=-8b^2\ell_D(-\ell_D h_1+\mu_D h_0)/9-2b^2h_0h_1$, writing
$\psi=\psi^0+C\phi$ yields the null shift $C=w_0/8+\xi/b^2=b^2c_u+ac_*$;
likewise, the degree-two resonance of the exponent-zero solution with leading
data $(u,v)$ is $b^2(h_0u+h_1v)/2$, whose Wronskian with $\psi^0$ for
$h_0u+h_1v=1$ equals $-4$, determining both the value and the sign of $g$.
More explicitly, writing $s^nt_n(L)$ for the successive terms at exponent $-2$
and setting
\(F_n=\left(\begin{smallmatrix}\mu_D&\ell_D\\\ell_D&\mu_D\end{smallmatrix}\right)
\sum_{j=1}^{n+2} f_jt_{n-j}\) with \(f_j=b(1+\cdots+a^{j-1})\), the two Euler
divisors act on the components of \(t_n\) with right-hand side \(F_n\), giving
\[
 t_{-1}=(b\ell_D/3,-b\mu_D),\quad t_0=b^2(-h_1,h_0)L/2,\quad
 t_{1,+}=-F_{1,+},\quad t_{1,-}=F_{1,-}/3-4\partial_LF_{1,-}/9
\]
and \(F_{2,+}=2\xi\). In the \(p_+,p_-\) basis the Wronskian of solutions with
coordinates \((u,v)\) and \((U,V)\) is
\(-2[u\Theta V+v\Theta U-(\Theta v)U-(\Theta u)V+2(uV-vU)]\), so in the
constant coefficient of its pairing with \(\psi^0\) the degree pairs
\((-2,2)\), \((-1,1)\), and \((0,0)\) contribute \(0\) and the two displayed
terms of \(w_0\), respectively; from \(A\theta=\pi b^2\psi^0+2\pi\xi\phi\)
for the exponent \(-2\) solution \(\theta\), the null condition reduces to
\(g_A(\psi^0,\psi^0)+2(w_0/8+\xi/b^2)g=0\).

\emph{Comparison along the interval between the poles.}
Put $K_t=\{y_1\ge0,\ y_2\ge t y_1\}$ and $L_\pm(y)=\sqrt{d_2}y_2\pm\sqrt{d_1}y_1$,
so that $K_{1/4}$ lies inside the cone $L_\pm\ge0$ for all four comparator
matrices. Setting $X_0=x_0+p+c$ and $z=-2x_0-p$, direct rational substitution
verifies the margins
\[
\begin{gathered}
 p_1>0.117,\quad 4p_2-p_1>0.106,\quad c_1>0.0166,\quad 4c_2-c_1>0.0374,\\
 (X_0)_1>0.222,\quad (X_0)_2>0.00936,\quad
 4d_2(X_0)_2-d_1(X_0)_1>0.0978,\\
 5z_2+z_1>0.0251,\quad 5z_2-z_1>0.614,\quad d_2>25d_1 ,
\end{gathered}
\]
which in particular give $Dx_0+Dp+Dc\in K_{1/4}$ and $L_\pm(z)>0$.

Let $x_n(a)$ denote the coefficient of $s^n$ in a regular position column, so
that for $n\ge3$,
\[
 x_n=\frac{I+2X/n}{n^2-4}\;D\sum_{j=1}^n f_jx_{n-j},
 \qquad f_j=b(1+a+\cdots+a^{j-1}),
\]
where both $D$ and $(I+2X/n)/(n^2-4)$ preserve $K_t$ for $t=1/4,1$. For $\psi$,
every coefficient in $a$ of $x_n$ belongs to $K_{1/4}$ for $n\ge1$: extracting
$f_nD(x_0+p+c)$ from the first three source terms leaves coefficientwise
positive multiples of cone vectors because $bf_{n-1}\ge f_n$ and
$b^2f_{n-2}\ge f_n$, starting the induction. Moreover, $x_n'(0)-2x_n(0)\in K_{1/4}$
for all $n\ge2$: at $n=2$ this equals $c_*(1,1)$, whereas for $n\ge3$ the
origin term cancels since $f_n'(0)=2$ and each $i\ge1$ contributes (before
applying $D$ and the inverse)
\[
 (f_{n-i}'(0)-1)x_i(0)+[x_i'(0)-x_i(0)]\in K_{1/4}.
\]
Summing at the right pole leaves the linear-term residual $z$ from the first
two terms, whence
\[
 L_\pm(\psi(1,a))\ \ge\ (1+2a)L_\pm(\psi(1,0)).
\]
For $\phi$, the degree-two coefficient is $(1,1)$ and all subsequent
coefficients lie in $K_1$ coefficientwise in $a$, with their linear
coefficients dominating their constant coefficients in $K_1$ by the same
recurrence and $f_j'(0)\ge1$; since the degree-three coefficient at $a=0$ is
$v_3=(\mu_D/3-\ell_D/15,\mu_D/3+\ell_D/15)$ and satisfies
$3v_3-(1,1)\in K_1$, summation gives
\[
 L_\pm(\phi(1,a))\ \ge\ (1+a/4)L_\pm(\phi(1,0)).
\]
Both position columns have finite limits at \(s=1\): in the \(p_+,p_-\) basis
the two Euler variation kernels on \(s_0\le t\le s<1\) (\(s_0>0\)) are
\(((s/t)^2-1)/(2t)\) and \((1-(t/s)^2)/(2t)\), each of which multiplied by
\(f(t)\) is bounded by \(C(s-t)/(1-t)\le C\) locally uniformly for \(a<1\), so
Volterra iteration extends both columns continuously to \(s=1\). After removing
the initial terms, the series coefficients are componentwise nonnegative, so
their sums at \(s=1\) coincide with their Abel limits, and on compact
subintervals of \([0,1)\) the positive majorants at a larger \(a<1\) justify
continuity down to \(a=0\).

At $a=0$, understanding the positions as limits in the scaled coordinate,
continuity of the physical return identifies the limiting pencil roots with the
two circular values $2-2\cos(2\pi\sqrt z)$, where $z$ solves
$z^2+(2\mu_D-4)z+\Delta=0$. Since these two roots are distinct (by the bounds
below) and $k(\phi,\phi)>0$, the discriminant of the null-frame pencil gives
$k(\psi,\psi)>0$, while $\psi_2(1,0)>0$ by $(X_0)_2>0$ and the cone-positive
tail. Both columns therefore have positive $L_\pm$ at the circle, a property
preserved by the comparisons above. Recognizing that the parenthetical factor
in $\varrho_+$ equals
\[
 \tfrac12\left(\sqrt{L_+(\phi)L_-(\psi)}
                   +\sqrt{L_-(\phi)L_+(\psi)}\right)^2
\]
and that the same bounds control the mixed term via
$2k(\phi,\psi)=L_+(\phi)L_-(\psi)+L_-(\phi)L_+(\psi)$, the elementary
inequality $b^3/(1-a)\ge1+4a$ yields
\[
 \varrho_+(a)\ge (1+4a)(1+2a)(1+a/4)\varrho_+(0).
\]

Taking $(l,e_0)=(0.00394,0.01)$ for the large radius and $(0.000264,0.001)$ for the
small radius, evaluating the circular polynomial at
$z=(0.5\pm l)^2,0.84^2,0.86^2$ gives signs $+,-,-,+$ for each corresponding
stiffness, so the near-half frequency supplies the larger circular root
$\varrho_+(0)\ge 4(1-10l^2)$ (using $\pi^2<10$). Setting $a_0=e_0^2/4$, direct
rational multiplication verifies
$(1+4a_0)(1+2a_0)(1+a_0/4)(1-10l^2)>1$ in both cases; since $a\ge e^2/4$, it
follows that $\varrho_+>4$ throughout both bands.

\emph{The smaller root and the physical sector.}
Rotate the axes to place the strong axis first and apply the unitary phase
change $\operatorname{diag}(1,i)$, so that on the harmonic of frequency $k$ the
kinetic matrix is $K_k=\left(\begin{smallmatrix}k^2&-2k\\-2k&k^2\end{smallmatrix}\right)$
and the stiffness is bounded above by $D_*=\operatorname{diag}(3,1/16)$. At
twist $i$, evaluate the Rayleigh form on the original operator domain using the
three-harmonic trial function
\[
 \kappa v\,e^{-7it/4}+w\,e^{-3it/4}+\kappa u\,e^{it/4},\qquad
 v=(-2/5,1/2),\quad w=(-9/20,1),\quad u=(-3/10,-1/4).
\]
Normalizing mean integrals by $2\pi$ and using the Poisson kernel coefficient
$(-\kappa)^{|j|}/\eta$ of $(1+e\cos t)^{-1}$ at frequency $j$, multiplying the
Rayleigh form for $D_*$ by $6400(1-a)$ yields exactly
\[
 -23-115a-1520a^2+4508a^3 .
\]
Because $4a/(1+a)^2=e^2$ is increasing and takes the value $40/49$ at $a=2/5$,
we have $0\le a<2/5$ for $0\le e\le0.9$, where
$a(4508a-1520)\le 2832/25<115$; the displayed polynomial is therefore at most
$-23$, so the variational principle ensures a strictly negative first
eigenvalue for both comparators.

In weak-first coordinates we have \(0<d_1<3\) and \(d_1+d_2>3\), so the periodic
form dominates the Lagrange form of stiffness \(\operatorname{diag}(d_1,3-d_1)\),
which is strictly positive by Lemma~\ref{iv-high:period} after interchanging
the axes. By continuity of the first eigenvalue in the value-and-derivative
twist (after gauging to a periodic domain), a kernel occurs at some
\(\alpha\in(0,1/4)\), whose \(\varrho=2-2\cos(2\pi\alpha)\in(0,2)\) must be
the smaller root. Between periodic and antiperiodic twists this is the sole
singular twist, and its kernel is one-dimensional because the reduced root is
simple; since the negative index changes by at most one there and is already
positive at \(\alpha=1/4\), it equals one throughout the closed left semicircle
(including the conjugate half by reality). Twisted min--max between the two
real stiffnesses then transfers one negative eigenvalue and a strictly positive
second eigenvalue to every intermediate Hermitian stiffness, even when nonreal.

Finally, \(\det(I+M)=(4-\varrho_-)(4-\varrho_+)<0\) holds at both real
comparators. Along the straight stiffness homotopy to the physical matrix,
which remains inside the same order interval, \(\det(I+M)\) stays real by
conjugate reciprocity and \(\det M=1\), and stays nonzero by the antiperiodic
comparison. If all four multipliers lay on the unit circle, they would have to
lie in the open right semicircle with arguments summing to zero (by
\(\det M=1\)), giving \(\det(I+M)=16\prod\cos(\theta_j/2)>0\), a contradiction;
reciprocal-conjugate pairing therefore yields an expanding multiplier.
\end{proof}

\subsection{Finite-ring comparators on \texorpdfstring{$[0.01,0.9]$}{[0.01,0.9]}}

\begin{proposition}[Finite-ring comparators at intermediate eccentricities]\label{iv:finite-middle}
Let \(D_0=\operatorname{diag}(4t_\star,3-2t_\star)\). For each row of
the following tables, use the comparators
\(D_\pm=D_0\pm\operatorname{diag}(r_1,r_2)\) throughout the indicated
closed interval. Their larger reduced root exceeds \(4\) and their
smaller one is in \((0,2)\). For every Hermitian stiffness between these comparators, the twisted
operator has index one and zero nullity on the closed left semicircle,
and the return has an expanding multiplier.
With \(t_j=Q_j/(m+\nu)\) and \(\gamma=n^3/m\), the first table for \(n\ge175\) bounds the selected physical stiffness
when \(t_h\ge t_\star\) and \(\gamma\le G\).
For \(n\ge400\) the second table suffices under the same conditions.
The column \(l\) is used in the circular frequency test, and the margin
is a lower bound for \(10^6(\varrho_+-4)\) for both comparators.
\[
\begin{array}{c|rrrrr|r}
 e&G&w&r_1&r_2&l& \text{margin}\\\hline
 {}[0.01,0.011]&2.35&3&0.00082&0.00131&0.00658&239\\
 {}[0.011,0.02]&2.5&3&0.00089&0.00145&0.00717&324\\
 {}[0.02,0.045]&3&2&0.00135&0.00158&0.0106&3310\\
 {}[0.045,0.10]&6&2&0.00269&0.00315&0.0216&19643\\
 {}[0.10,0.18]&12&2&0.00537&0.0063&0.0455&94221\\
 {}[0.18,0.25]&24&2&0.0108&0.0126&0.107&15132\\
 {}[0.25,0.9]&32&3/2&0.0152&0.0143&\text{--}&381513
\end{array}
\]
\[
\begin{array}{c|rrr}
 e&G&r_1=r_2&l\\\hline
 {}[0.01,0.045]&3&0.00052&0.00394\\
 {}[0.045,0.18]&12&0.0021&0.0165\\
 {}[0.18,0.9]&32&0.0054&0.045
\end{array}
\]
\end{proposition}

\begin{proof}
\emph{Physical comparison.}
Apply the nearest-mode mesh estimates in the finite-ring supplement (Sections~1--2
of the mesh and mass-cap derivation linked in the finite-transport guide),
setting
\[
 \begin{gathered}
 H_h=\sum_{k=1}^h k^{-1},\qquad B=(0.15924H_h+0.091)/n^2,\\
 A=0.026+0.202/n+1/(8n^2),\qquad \epsilon=GA/n .
 \end{gathered}
\]
In weak-first axes, the diagonal perturbation from \(D_0\) equals
\((4\delta+s+3\xi/2,-2\delta+s-3\xi/2)\), where \(\delta=t_j-t_\star\),
\(\xi=\nu/(m+\nu)\), \(|\delta|\le\epsilon/2\), \(|s|\le\xi/2\), and
\(\xi\le GB\), while the imaginary skew coupling has magnitude at most
\(\epsilon\) (including at the odd terminal mode). Young's inequality with
weight \(w\) therefore gives radii \((2+w^{-1})\epsilon+Z\) and
\((1+w)\epsilon+Z\) with \(Z=2GB\), while in the first two rows the localized
estimates use, at \(x=0.29\) and \(0.278\) respectively,
\[
 A=0.0233-0.053(x-0.25-2/n)+0.1/n+0.3/n^2,\qquad
 Z=G[1.5B+(0.111+1/n)/(2n^2)] .
\]
Because these envelopes decrease in \(n\), evaluating at \(n=175\) gives strict
bounds by the tabulated radii of the first table. For the second table, the
mesh-shift matrix with diagonal \((4\delta,-2\delta)\) and skew magnitude
\(|d|\) has eigenvalues \(\delta\pm\sqrt{9\delta^2+d^2}\) and hence norm at
most \((1+\sqrt{13})\epsilon/2<7\epsilon/3\); at \(n=400\), the total bound
\(7\epsilon/3+2GB\) is strictly below \(0.000504\), \(0.002013\), and \(0.005367\)
in the three rows, respectively.

\emph{Connection estimates through degree twelve.}
Retain the origin data and recurrence of Proposition~\ref{iv:middle-transport}.
For all fourteen matrices of the first table, direct substitution verifies
\(d_2>25d_1>0\), \(\operatorname{tr}D>3\), \(p,c,D(x_0+p+c)\in K_{1/4}\), and
\(c_*>0\); consequently, \(x_j(a)\) has cone coefficients for \(j\ge1\) in the
null column (cone \(K_{1/4}\)) and for \(j\ge2\) in the high column (cone
\(K_1\)). Because \(L_\pm\) are nonnegative on both cones, the endpoint factors
are nondecreasing in \(a\), and the Volterra and Abel arguments of
Proposition~\ref{iv:middle-transport} again apply, with the linear coefficient
at \(a=0\) summed via comparison with the positive majorant at any fixed larger
\(a<1\).

Set \(N=12\), \(S_k=\sum_{j=0}^k x_j\), and \(T_k=(I+2X/k)D/(k^2-4)\) for
\(k\ge3\), and put \(B_T=\sum_{k>N}T_k=(gI+h_TX)D\), where partial fractions
give
\[
 g=\tfrac14\left(\tfrac1{N-1}+\tfrac1N+\tfrac1{N+1}+\tfrac1{N+2}\right),
 \qquad
 h_T=\tfrac14\left(\tfrac1{N-1}+\tfrac1N-\tfrac1{N+1}-\tfrac1{N+2}\right).
\]
At \(a=0\), the recurrence and its linear term read
\[
 x_k=T_kS_{k-1},\qquad x'_k=T_k(S'_{k-1}+S_{k-1}+S_{k-2}).
\]
Since each \(T_k\) preserves the corresponding cone \(K\) and the increments of
the right-hand sums lie in \(K\) past the truncation, writing \(v\succeq_K u\)
for \(v-u\in K\) yields
\[
 S_\infty\succeq_K(I+B_T)S_N,\qquad
 S'_\infty\succeq_K S'_N+B_T(S'_N+S_N+S_{N-1}).
\]
On the other hand, nonnegativity of the entries of \(T_k\) implies
\(S_\infty\le S_N+B_TS_\infty\) componentwise, and because the row sums of
\(B_T\) are strictly less than one, we obtain the componentwise upper bound
\(S_\infty\le(I-B_T)^{-1}S_N\) (using the upper strong coordinate and lower
weak coordinate to bound \(L_-\) from above).

In the last row, evaluate directly at \(a_0=1/64\). With \(b=1+a_0\) and
\(U_k=\sum_{j=1}^k f_jx_{k-j}\), we have \(U_k=bS_{k-1}+a_0 U_{k-1}\), and the
same initial-term grouping gives \(DU_k\in K\) for \(k\ge3\); hence
\(x_k\succeq_K bT_kS_N\) for \(k>N\) and \(S_\infty\succeq_K(I+bB_T)S_N\),
retaining the signed initial term in the full sum.

For either comparator, set
\[
 W=\sqrt{L_+(\phi)L_-(\psi)}+\sqrt{L_-(\phi)L_+(\psi)}
\]
at the right pole, so that the pencil formula reads
\(\varrho_+=(\pi^2/4)(1+a)^3 W^2/(1-a)\). In the first six rows, the tail
bounds provide strictly positive lower bounds for all four factors at \(a=0\)
and for their linear coefficients, while \(w_0^4+(\operatorname{tr}D-4)w_0^2+\det D\)
takes signs \(+,-\) at \(w_0=1/2-l,1/2+l\), giving two positive squared
frequencies and hence \(4(1-10l^2)\le\varrho_+(0)\le4\) and
\(W(0)\le 4/\pi<1.274\). For a paired pair of factors \(A,B_1\) with circular
bounds labeled \({\rm lo},{\rm hi}\) and lower linear bounds labeled
\({\rm lin}\), the increase of \(\sqrt{AB_1}\) at \(a_0=e_0^2/4\) (where
\(e_0\) is the left endpoint) is bounded below by
\[
 \sqrt{A_{\rm lo}(B_1)_{\rm lo}}
 \left[
 \sqrt{(1+a_0A_{\rm lin}/A_{\rm hi})
        (1+a_0(B_1)_{\rm lin}/(B_1)_{\rm hi})}-1\right],
\]
and denoting the sum of these two lower bounds by \(I_0\) yields
\(\varrho_+(a_0)\ge 4(1-10l^2)(1+4a_0)(1+I_0/1.274)^2\). For the final row we
substitute the four positive lower factors at \(a_0\) directly into \(W\). With
directed rational square-root bounds, both comparator signs satisfy the
tabulated strict margins, and since \(a(e)\ge a_0\), monotonicity propagates
the bound across each closed band.

\emph{Three-band comparison.}
The six matrices of the second table satisfy the same cone inequalities, along
with \((x_0+p+c)_2>0\), \(5z_2>|z_1|\) for \(z=-2x_0-p\), and
\(\mu_D-\ell_D/5>1\) (which implies \(3v_3-(1,1)\in K_1\)), so the argument of
Proposition~\ref{iv:middle-transport} delivers the gain
\((1+4a)(1+2a)(1+a/4)\). The circular frequency polynomial takes signs
\(+,-,-,+\) at \(1/2-l,1/2+l,0.80,0.89\), and multiplying the gain at
\(a_0=e_0^2/4\) by \(4(1-10l^2)\) gives lower bounds exceeding
\(4.00000398\), \(4.00174150\), and \(4.11984623\), respectively.

\emph{Quarter twist.}
In strong-first phase coordinates, take harmonics \(j+1/4\) with amplitudes
\(\kappa^{|j+1|} V_j\). By the Poisson kernel identity, the mean energy
multiplied by \(1-a\) has kinetic term
\((1-a)\sum_j a^{|j+1|}V_j^T K_{j+1/4}V_j\) and pairwise potential contribution
\[
 (1+a)(-1)^{|i-j|}
 a^{(|i+1|+|j+1|+|i-j|)/2}V_i^TDV_j ,
\]
with \(D\) written strong-first. Taking scalar upper radii \(0.0065\), \(0.013\),
and \(0.017\) for rows 1--5, row 6, and row 7, respectively, the table below
lists \(1000V_j\) consecutively starting from \(j_0\) together with a strict
upper bound on all Bernstein coefficients of the resulting polynomial on each
indicated interval.
\[
\begin{array}{c|r|l|r}
 a&j_0&1000V_j&\text{upper bound}\\\hline
 {}[0,0.0083]&-2&(-400,500),(-450,1000),(-300,-250)&-0.0038\\
 {}[0.0081,0.0162]&-2&(-621,717),(-427,1000),(-793,-2345)&-0.0022\\
 {}[0.0161,0.11]&-2&\begin{gathered}(-614,710),(-430,1000),\\(-808,-2306),(-1899,-3051)\end{gathered}&-0.00074\\
 {}[0.11,0.392865]&-3&\begin{gathered}(-60,30),(-450,548),(-483,1000),\\(-454,-516),(-265,-514)\end{gathered}&-0.00017
\end{array}
\]
The first two overlaps contain the images of \(e=0.18,0.25\) under
\(e^2=4a/(1+a)^2\), while \(e=0.9\) maps strictly below \(0.392865\). For the
three-band table, the first trial alone suffices with radius \(0.0054\): on
\([0,2/5]\) its four Bernstein coefficients lie below
\((-5147,-6576,-20567,-2478)\cdot10^{-6}\), respectively.

Combining the periodic lower comparison against the trace-three Lagrange
stiffness, the strictly negative quarter-twist trial, and the two-factor pencil
locates the smaller root and determines the left-semicircle inertia exactly as
in Proposition~\ref{iv:middle-transport}, after which twisted min--max and the
antiperiodic sign transfer apply in the same value-twisted form domain to every
physical Hermitian stiffness in the order interval. The rational cone, margin,
and trial calculations, together with an independent verification, are archived in
\path{anc/finite-ring-laws/finite-transport/}.
\end{proof}

\section{Twisted-form comparisons and finite-ring verification}\label{iv:finite-proof-app}
\subsection{Comparisons on the unit circle}
To compare complex physical sectors with real planar systems, let \(K_\alpha\)
denote the kinetic operator in \eqref{iv-fin:ode} on the twist
\(z=\exp(2\pi i\alpha)\), whose circular polarizations have symbols
\(k^2-2k\) and \(k^2+2k\) for \(k\in\mathbb Z+\alpha\); eigenvalues on this
complex twisted space are ordered from below, counting multiplicity.

For a continuous periodic Hermitian potential \(U\) in circular coordinates,
write \(M\) for the period return of \(K_\alpha+U\) at spectral parameter zero
(which does not depend on the twist) and set \(F_M(z)=z^{-2}\det(zI-M)\).
Because the first-order generator in \((w,w')\) is traceless and preserves the
Wronskian of Section~\ref{iv-fin:section}, we have \(\det M=1\) and \(M^{-1}\)
similar to \(M^*\), so conjugate reciprocity of the characteristic polynomial
ensures \(F_M(z)\in\mathbb R\) whenever \(|z|=1\). At every regular twist
\(z=e^{2\pi i\alpha}\),
\begin{equation}\label{iv-fin:twist-sign}
 \operatorname{sgn}F_M(z)=(-1)^{i^-(K_\alpha+U)} .
\end{equation}
Indeed, deform \(U\) along the affine path \(U_s\) to \(CI\) with
\(C>1+\sup_t\|U(t)\|\): its derivative is uniformly positive, so the
eigenvalues at fixed twist increase strictly, and the terminal operator is
strictly positive since \(K_\alpha\succeq-I\). At any crossing, the derivative
of \(M_s-zI\) induces an isomorphism from its kernel to its cokernel: otherwise,
for some nonzero kernel vector \(v\) we could solve
\((M_s-zI)c=-\dot M_s v\), and differentiating the solution with initial data
\(v\) before adding the homogeneous solution with initial data \(c\) would give
\((K_\alpha+U_s)w=-\dot U_s y\) on \(H^2_z\) for the kernel solution \(y\),
whose pairing with \(y\) contradicts strict positivity. Since kernel and
cokernel have equal dimension \(d\), taking the Schur complement of an
invertible complementary block produces a determinant zero of order \(d\)
(because the derivative of the reduced \(d\)-dimensional block is invertible),
and strict monotonicity with compact resolvent identifies the sum of these
orders with the initial negative index. At \(CI\) the four multipliers are
\(\exp(\pm2\pi\sqrt{C-1})\), each of multiplicity two, so
\(F_M(z)=(z+z^{-1}-2\cosh(2\pi\sqrt{C-1}))^2>0\), proving
\eqref{iv-fin:twist-sign}.

\begin{lemma}[Comparison at two phases]\label{iv-fin:two-phase}
In a real plane frame let \(W_-\) and \(W_+\) be continuous real
symmetric periodic potentials. Suppose that a Hermitian potential \(W\)
satisfies \(W_-\preceq W\preceq W_+\) pointwise. If
\[
 \lambda_1(K_\alpha+W_+)<0<\lambda_2(K_\alpha+W_-)
 \qquad\text{at }\alpha=1/4,\ 1/2,
\]
then \(K_\alpha+W\) is invertible of negative index one for every
\(1/4\le\alpha\le3/4\).
\end{lemma}

\begin{proof}
By the min--max principle, each real comparator has exactly one negative
eigenvalue and zero nullity at both specified twists. Fixing either comparator
\(U=W_\pm\) with real symplectic return \(M\) and characteristic polynomial
\(\chi(z)=\det(zI-M)\), reciprocity gives
\[
 z^{-2}\chi(z)=X^2-(\operatorname{tr}M)X+\sigma_2(M)-2,
 \qquad X=z+z^{-1},
\]
which by \eqref{iv-fin:twist-sign} is negative at \(X=-2,0\) and hence negative
throughout \([-2,0]\) by convexity. Because the twist varies continuously after
gauging to a fixed periodic domain, the negative index of either comparator
remains one on the closed left semicircle, and a second min--max comparison
transfers the strict inequalities to \(W\).
\end{proof}

\paragraph{Comparison on a closed eccentricity interval.}
Writing \(p_e(t)=1+e\cos t\), a single real comparison potential \(D/p_f\) can
serve multiple physical sectors: if \(D\) is positive definite and diagonal in
the sum-and-difference basis, then \(D/p_f\preceq H/p_e\) throughout
\(l\le e\le r<1\) is equivalent to
\[
 (1+f)H\succeq(1+r)D,\qquad (1-f)H\succeq(1-l)D ,
\]
since after multiplying by the positive denominators the difference is affine
in \(\cos t\) and attains its extreme values at the endpoints. For an upper
comparison the inequalities reverse and \(l,r\) are interchanged. The lower and
upper references may carry different stiffnesses and eccentricities, and their
one-sided eigenvalue tests at \(i,-1\) in Lemma~\ref{iv-fin:two-phase} need
only be checked once per reference (while testing only at \(-1\) gives the
corresponding conclusion at that twist).

\begin{lemma}[A trace criterion on the closed left semicircle]\label{iv-fin:trace-arc}
Let \(M\) be a four-dimensional complex return with \(\det M=1\) and
\(M^{-1}\) similar to \(M^*\). Write
\[
 u+iv=\operatorname{tr}M,\qquad
 \sigma=\tfrac12\big((\operatorname{tr}M)^2-\operatorname{tr}(M^2)\big),
 \qquad a_+=\max(a,0).
\]
Then \(\sigma\) is real. If for some \(0<b<1\)
\begin{equation}\label{iv-fin:trace-secants}
 \begin{aligned}
  2-\sigma&>0,\\
  (2-\sigma)^2&>(2u+4b)_+^2+4v^2,\\
  (2+4b-\sigma)^2&>(2u+4+4b)_+^2+4v^2,
 \end{aligned}
\end{equation}
then \(F_M(z)<0\) for every \(|z|=1\) with \(\Re z\le0\).
Suppose in addition that \(M\) is the return of \(K_\alpha+U\) above
and that, in the orthonormal sum and difference basis of the two circular
coordinates, \(U(t)\succeq\operatorname{diag}(h,0)\) for a constant
\(h>7/4\). Then \(K_\alpha+U\) has precisely one negative eigenvalue and
zero nullity for every \(1/4\le\alpha\le3/4\).
\end{lemma}
\begin{proof}
Reciprocity yields characteristic coefficients \(1,-(u+iv),\sigma,-(u-iv),1\)
with \(\sigma=\bar\sigma\), so for \(z=e^{i\theta}\) and
\(x=-\cos\theta\in[0,1]\),
\[
 F_M(z)=\sigma-2+4x^2+2ux+2v\sin\theta .
\]
Bounding \(4x^2\) above by its two secants \(4bx\) on \([0,b]\) and
\(4(1+b)x-4b\) on \([b,1]\), Cauchy--Schwarz (using \(x\ge0\) and
\(x^2+\sin^2\theta=1\)) gives the upper bounds
\(\sigma-2+\sqrt{(2u+4b)_+^2+4v^2}\) on \([0,b]\) and
\(\sigma-2-4b+\sqrt{(2u+4+4b)_+^2+4v^2}\) on \([b,1]\), both strictly
negative by \eqref{iv-fin:trace-secants}.

At \(z=-1\), the constant rank-one lower comparison has Fourier matrix
\[
 \begin{pmatrix} k^2+h&-2k\\ -2k&k^2\end{pmatrix}
\]
for each \(k\in\mathbb Z+1/2\), with determinant \(k^2(k^2+h-4)\): this matrix
is positive definite for \(|k|\ge3/2\), and at \(k=\pm1/2\) its second
diagonal entry is positive, so min--max bounds the antiperiodic negative index
of \(K_{1/2}+U\) by two. Since \eqref{iv-fin:twist-sign} makes the determinant
sign negative, the index must equal one, and the strict determinant bound
forbids any kernel across the closed arc; gauging to a fixed periodic domain
ensures continuity of the ordered eigenvalues and propagates index one to both
endpoints.
\end{proof}

To bound \(F_M\) from below across the entire unit circle, write \(z=x+iy\) so
that in the trace coefficients \(u,v,\sigma\) of Lemma~\ref{iv-fin:trace-arc},
\[
 F_M(z)=4x^2-2ux+2vy+\sigma-2,\qquad x^2+y^2=1.
\]
Replacing \(4x^2\) by its tangent \(8sx-4s^2\) produces an affine lower bound
whose minimum over the unit disk equals
\begin{equation}\label{iv-fin:circle-tangent}
 d_M(s)=\sigma-2-4s^2-2\sqrt{(u-4s)^2+v^2},\qquad -1\le s\le1 ,
\end{equation}
so a single \(s\) with \(d_M(s)>0\) excludes every unit-circle multiplier.

\begin{lemma}[Minimum of the determinant on the unit circle]\label{iv-fin:circle-minimum}
If \(M\in\mathbb C^{4\times4}\) has \(\det M=1\) and \(M^{-1}\) is
similar to \(M^*\), then
\[
 \min_{|z|=1}F_M(z)=\max_{-1\le s\le1}d_M(s).
\]
\end{lemma}
\begin{proof}
Set \(G(x,y)=4x^2-2ux+2vy+\sigma-2\) on the closed unit disk. Because \(G\) is
affine in \(y\), its minimum for each fixed \(x\) is attained on the boundary;
at a disk minimizer \((s_0,y_0)\), the directional derivative toward every
other point of the disk is nonnegative, so the tangent plane there achieves its
disk minimum \(G(s_0,y_0)\) at \((s_0,y_0)\). Identifying that tangent plane
with the affine lower bound at \(s=s_0\) yields
\(d_M(s_0)=\min_{|z|=1}F_M(z)\).
\end{proof}

\begin{lemma}[Interpolation of positive twisted forms]\label{iv-fin:interpolate}
Write \(Q_{e,H}\) for the twisted quadratic form with potential
\(H/p_e\) in the circular coordinates of \eqref{iv-fin:twist-sign}.
For a fixed unit twist and \(0\le a<b\le1/2\), suppose that \(Q_{a,H_a}\) and
\(Q_{b,H_b}\) are strictly positive. Then for every \(e=(1-t)a+tb\) with
\(0\le t\le1\), the form \(Q_{e,H}\) is strictly positive whenever
\[
 H\succeq (1-t)H_a+tH_b+\tfrac12(e-a)(b-e)I .
\]
\end{lemma}
\begin{proof}
Multiplication by \(\sqrt{p_e}\) is invertible on the twisted form domain. In
\(Q_{e,H}[\sqrt{p_e}\,v]\), the stiffness gives \(\int v^*Hv\), the kinetic
term integrates by parts to
\(\int p_e|v'|^2+(-p_e''/2+(p_e')^2/(4p_e))|v|^2\), and the real gyroscopic
form is multiplied pointwise by \(p_e\) because the extra term has vanishing
real part. Every term is affine in \((e,H)\) except \(g(e)|v|^2\) in the
integrand, where with \(x=\cos\theta\),
\[
 g(e)=\frac{e^2(1-x^2)}{4(1+ex)},\qquad
 g''(e)=\frac{1-x^2}{2(1+ex)^3}\le1,
\]
an inequality immediate for \(x\ge0\) and following for \(x=-y\le0\) from
\(2(1-y/2)^3-(1-y^2)=(1-3y/2)^2+y^2(1-y)/4\ge0\). Concavity of \(g(e)-e^2/2\)
therefore bounds the interpolation loss by \((e-a)(b-e)/2\), which is absorbed
by the assumed stiffness inequality.
\end{proof}

\subsection{Proof of the effective mass classification}\label{iv:mass-proof}
\begin{proof}[Proof of Theorem~\ref{iv-new:mass}]
Theorem~\ref{iv-fin:threshold} settles the two upper mass regimes for both
parities, so we prove the subthreshold exclusion (including the closed
endpoints of all numerical intervals) using \eqref{iv-fin:ode} at physical
integer indices on its original twisted value-and-derivative domain, allowing
successive subintervals to rely on different unstable modes. The files and
instructions for reproducing the interval verification are documented in
\texttt{anc/finite-ring-laws/README.md}.

\emph{Two ways to exclude a mass interval.}
Write \(q_j=Q_j/n^3\) and \(T_j=\gamma q_j\). Suppose first that at some mass
\(m_0>2Q_j\) the form of mode \(j\) has index one and trivial kernel at every
twist on the closed left semicircle. Because its antiperiodic characteristic
determinant tends to \(16\) at the Kepler limit and exactly one simple downward
antiperiodic crossing separates the two masses (Lemmas~\ref{iv-fin:mass}
and~\ref{iv-fin:ground}, with distinct antiperiodic roots at positive
eccentricity in the even real terminal sector by the terminal threshold proof),
we have \(\det(I+M_j)<0\). Four unit-circle multipliers would all have
arguments \(\beta_k\in(-\pi/2,\pi/2)\), and since \(\det M_j=1\) forces
\(\sum_k\beta_k=0\), we would get
\(\det(I+M_j)=16\prod_k\cos(\beta_k/2)>0\), a contradiction; conjugate
reciprocity therefore yields an expanding multiplier. The same arc test holds
between any two such masses of mode \(j\) because all mass crossings at these
twists share the same strict direction, and for the terminal mode it extends
from \(m_0\) to every \(m_0\le m<b_n(e)\) since every upper twist crossing is
at least \(b_n(e)\). The second test begins from a mode whose form is strictly
positive at \emph{all} twists: affinity in \((m+\nu)^{-1}\) propagates
positivity down to its decoupling mass \(2Q_j\), excluding any unit multiplier
throughout the intervening mass interval.

\emph{Mass comparisons away from the circular centers.}
The following table summarizes the tests covering the eccentricity range.
\[
\begin{array}{lll}
 n & e & \text{test for subthreshold masses}\\ \hline
 8,\ 10\text{--}23 &[1/n,0.6]&\text{left semicircle and all-twist positivity}\\
 9 &[1/10,0.6]&\text{left semicircle and all-twist positivity}\\
 24 &[0.98/24,1/24]&\text{half-frequency intervals and extended terminal positivity}\\
 25\text{--}47 &[0.98/n,0.041]&
                \text{finite half-frequency intervals}\\
 48\text{--}174 &[0.98/n,0.041]&\text{analytic selection of an integer mode}\\
 175\text{--}5000 &[0.86307/n,0.01]&\text{analytic selection of an integer mode}\\
 24\text{--}33 &[1/24,0.9]&\text{twisted form comparison}\\
 25\text{--}33 &[0.041,1/24]&\text{twisted form comparison}\\
 34\text{--}174 &[0.041,0.9]&\text{twisted form comparison}\\
 n\ge175 &[0.01,0.9]&\text{integer mesh and two-pole transport}\\
 n\ge5000 &[1/n,1)&\text{Theorem~\ref{iv:rectangle}}\\
 n\ge8 &[0.6,0.9],\ [0.9,1)&\text{periodic and antiperiodic determinants}
\end{array}
\]
The finite near-circular estimates are established below. On the low-mass side,
a positive terminal test continues to \(2Q_h\) and overlaps the exclusion at
large \(\gamma=n^3/m\), that is, small central mass for fixed \(n\). This
exclusion applies for \(\gamma\ge3.693\) and every \(n\ge8\): for
\(8\le n\le33\) it follows from the finite modal comparisons, while for
\(n\ge34\) we set \(D=69/50\), \(w_j=\sqrt{Q_{j-1}Q_{j+1}}\), and
\[
 L_j=(3Q_j-D\nu-w_j)/(3/2+D),\qquad
 U_j=(3Q_j+D\nu+w_j)/(3/2-D),
\]
so that on each \([L_j,U_j]\) the periodic comparison yields a physical
determinant exceeding \(16\) and rules out an all-unit spectrum. Writing
\(\mathcal E_j=Q_j+\nu/2\) as a weighted sum of
\(\lvert e^{ij\vartheta_k}-1\rvert^2\) gives
\(\mathcal E_{j+1}\le2\mathcal E_j+2\mathcal E_1\) and hence
\(Q_{j+1}<5Q_j\) for \(2\le j<h\), so the adjacent intervals overlap
because \((3/2+D)/(3/2-D)=24\), while the first and third odd harmonics
yield \(U_h>n^3/3.693\). Below \(L_2\), the terminal stiffness has one
negative eigenvalue and another exceeding \(32\), allowing the
fixed-system growth argument of Section~\ref{iv-high:section} for every
\(0\le e<1\) (the rational bounds establishing both endpoints are recorded
in \texttt{terminal-geometry.md} in the finite-ring supplement).

For \(8\le n\le23\), the supplement supplies rational mass endpoints on 326
closed eccentricity intervals (starting at \(1/n\) for \(n\ne9\) and at
\(1/10\) for \(n=9\)), comprising 2,998 index-one endpoints and 193 endpoints
requiring positivity at every twist. Writing the physical stiffness in the
sum-and-difference basis as
\(H=\left(\begin{smallmatrix}A&d\\d&B\end{smallmatrix}\right)\), the comparison
following Lemma~\ref{iv-fin:two-phase} covers 2,858 of the index-one endpoints
using 79 lower and 72 upper real diagonal reference potentials whose one-sided
Fourier inertia bounds are verified once per reference at \(i\) and \(-1\). For
example, at reference eccentricity \(109/200\) the two stiffnesses
\[
 D_-=\operatorname{diag}(23/8,67847/2500000),\qquad
 D_+=\operatorname{diag}(17/5,247919/5000000)
\]
enclose the forms on 294 of the listed mass endpoints, including physical modes
3, 4, and 5 of rings 9, 11, and 13, respectively; across all groups the
supplement checks 11,432 two-by-two matrix inequalities via their first
diagonal entries and determinants.

Of the remaining 140 index-one endpoints, 35 use individual real comparisons at
the same two twists, giving \(302+140=442\) fixed-phase inertia bounds in
total: for each individual comparison one uses diagonal stiffnesses
\(\operatorname{diag}(A\pm s|d|,B\pm |d|/s)\) with positive scales chosen on
either side, while at an even terminal block an antiperiodic index of one
already suffices by Theorem~\ref{iv-fin:threshold}. For the final 105
endpoints, set \(e_c=(l+r)/2\) and \(\eta=(r-l)/(2(1-e_c))\), and bound the
potential by \(H/[(1\pm\eta)p_{e_c}]\) using \(H\succ0\); both comparisons
satisfy the rank-one stiffness bound of Lemma~\ref{iv-fin:trace-arc} with
\(h=(A-d^2/B)/[(1+\eta)(1+e_c)]>7/4\), and for either comparison potential
\(H_{\rm face}/p_{e_c}\) the normalized characteristic determinant obeys
\begin{equation}
 G(z)=z^{-2}\det(M-zI)<-1/1000
 \qquad (|z|=1,\ \Re z\le0).
 \label{iv-fin:static-arc}
\end{equation}
To derive \eqref{iv-fin:static-arc} directly from the quadratic form, apply the
periodic unitary frame change \(U(t)=\operatorname{diag}(e^{it},e^{-it})\),
which yields potential \(W=U^*H_{\rm face}U/p_{e_c}-I\) and kinetic energy
\(\int|v'|^2\). On any Dirichlet interval of length at most \(\pi\), the form
is strictly positive by Poincar\'e's inequality and \(W+I\succ0\); prescribing
the two positions at \(0,\pi\) together with the twist at \(2\pi\), the minimum
energy defines a Hermitian boundary matrix \(S_z\) on the prescribed positions,
and with \(d(z)=\det S_z\) we have
\[
 G(z)=d(z)/a_2,\qquad
 a_2=\big(d(1)+d(-1)-d(i)-d(-i)\big)/8>0 .
\]
Indeed, letting \(T_j\) be the two half-period transfer matrices and \(B_j\)
their initial-velocity-to-final-position blocks, Dirichlet positivity makes
each \(B_j\) invertible, while along a half-interval of variable length the
Wronskian identity implies that \(B_j'B_j^{-1}\) is Hermitian and
\(B_j(t)\sim tI\) keeps \(\det B_j>0\); eliminating the two velocities from the
flux-matching equations then gives \(G(z)=\det B_1\det B_2\,d(z)\), so the
coefficient of \(z^2\) in \(d(z)\) is real and positive and is recovered by the
four displayed values.

On a uniform mesh of width \(h\), set \(K_h=h^{-1}\sum|v_{j+1}-v_j|^2\) and
\(M_h=h\sum|v_j|^2\), choose \(B\ge\|W\|_\infty\) and \(L\ge\|W''\|_\infty\),
and put \(\gamma=B^2/((\pi/h)^2-B)\) (with positive denominator), defining the
upper and lower nodal forms
\[
 (1\pm Bh^2/6)K_h+h\sum v_j^*W(jh)v_j
 \ \pm (Lh^2/12)M_h-\mathbf1_{\rm lower}\gamma M_h .
\]
Writing \(v_I=\phi_0v_0+\phi_1v_1\) for the linear interpolant on a cell and
\(\Delta v=v_1-v_0\), the identity \(\phi_0+\phi_1=1\) gives pointwise
\[
 \phi_0v_0^*Wv_0+\phi_1v_1^*Wv_1-v_I^*Wv_I
 =\phi_0\phi_1\Delta v^*W\Delta v ,
\]
whose cell integral (using \(\int_{\rm cell}\phi_0\phi_1=h/6\)) yields the
\(Bh^2K_h/6\) error, while symmetry of the nodal hat cancels the linear
variation of \(W\) and leaves at most \(Lh^2M_h/12\). Since the zero-node
remainder is orthogonal in kinetic energy to the interpolant, cellwise
Dirichlet Poincar\'e and completion of the square produce the final lower
correction; minimizing the two forms for fixed boundary positions then brackets
\(S_z\) (with the outward matrix enclosures and full flux identity recorded in
the supplement).

Now set \(m_0=G(-1)\), \(v_0=|G(i)-G(-i)|/4\), \(\sigma=2+(G(i)+G(-i))/2\),
\(C=2\sigma+4-m_0\), and \(D=12-2\sigma\), so that in the variable
\(t=|\sin\theta|/(1-\cos\theta)\in[0,1]\), \((1+t^2)^2G(e^{i\theta})\) is
bounded above by \(P(t)=m_0+4v_0t-Dt^2+4v_0t^3+Ct^4\). All 210 faces satisfy,
with \(s=1/8\) and \(K=D-4v_0s-Cs^2\),
\[
 C>0,\quad K>0,\quad m_0+4v_0^2/K<-1/250,\quad
 P'(s)<0,\quad P(1)<-1/250 .
\]
Completing the square in \(m_0+4v_0t-Kt^2\) controls \([0,s]\), while on
\([s,1]\) the derivative \(P'\) is convex and starts negative, forcing \(P\) to
take its maximum at an endpoint; since \((1+t^2)^2\le4\), this establishes
\eqref{iv-fin:static-arc}. At the antiperiodic twist both nodal boundary
matrices have one negative eigenvalue and zero nullity, and positive Dirichlet
restrictions identify the boundary index with the full index, so the strict arc
bound and continuity yield index one across both endpoints.

For all-twist positivity, Lemma~\ref{iv-fin:interpolate} reduces the 193
physical endpoints to five real reference forms whose exact decimal entries in
the sum-and-difference basis are
\[
\begin{array}{c|rrrrr}
 e&0.04&0.065&0.125&0.255&0.41\\
 D_{11}&2.94&2.95&2.925&2.925&2.85\\
 D_{22}&0.081698&0.080519&0.086415&0.09494&0.119824
\end{array}
\]
Setting \(a=(D_{11}+D_{22})/2\), \(c=(D_{11}-D_{22})/2\), and \(w=2c/3\) in
circular coordinates, subtracting the convex combination \(wH_K+(1-w)I\) of the
Kepler and identity stiffnesses leaves \((a-1-c/3)I\succ0\) with \(0<w<1\);
because both reference periodic forms are nonnegative, the periodic form of
\(D\) is strictly positive. For each of the five returns the lower bound of
Lemma~\ref{iv-fin:circle-minimum} exceeds \(8/10000\) at a supporting tangent,
keeping the form strictly positive around the entire unit circle. Intersecting
each physical eccentricity interval with the reference intervals produces 233
nonempty closed intersections (including one singleton); on each intersection
\([l,r]\subset[a,b]\), checking the stiffness inequality of
Lemma~\ref{iv-fin:interpolate} at both endpoints with an added \((r-l)^2I/8\)
suffices because the quadratic correction exceeds its chord by
\((e-l)(r-e)/2\le(r-l)^2/8\), and all resulting two-dimensional matrix tests
and closed mass joins are verified in the supplement.

In the fixed-phase inertia calculations, factoring
\(p_{e_c}=h_0|1+\rho\exp(it)|^2\) with \(2h_0=1+\sqrt{1-e_c^2}\) and
\(\rho=e_c/(2h_0)\) and applying congruence by the corresponding Fourier shift
produces a block tridiagonal form. At truncation order \(N\), each omitted half-line is
bounded below by \((N-1)(N-3)(1-\rho)^2\), bounding its Schur correction by the
squared endpoint coupling norm divided by this quantity, while the return
enclosures rely on Taylor continuation with explicit Cauchy remainders,
retaining the circular kinetic operator and physical twist throughout. For the
intermediate comparisons below order 175, the same min--max argument brackets
the true normalized stiffness of the nearest integer mode between two real
stiffnesses; because the stiffness at fixed wave number is affine in
\((m+\nu)^{-1}\), checking the endpoints of each assigned mass interval
encloses the entire interval, and the two twists of
Lemma~\ref{iv-fin:two-phase} suffice for these real comparisons.

\emph{Intermediate eccentricities.}
For \(n\ge175\) and \(0.01\le e\le0.9\), apply Proposition~\ref{iv:finite-middle}
whenever \(t_h\ge t_\star\) and \(\gamma\le G\), with \(t_j=Q_j/(m+\nu)\) and
\(G\) taken from the applicable table. At the reference mass
\(m_0=Q_h/t_\star-\nu>2Q_h\), the same estimate applies directly to the
terminal integer mode (with \(n^3/m_0<2.35\) by the mesh bounds), after which
the terminal comparison above continues from \(m_0\) to \(m_0<m<b_n(e)\) via
the odd upper envelope or the even antiperiodic interval. Whenever \(G<32\),
the terminal form is positive at \(\gamma=G\) for every twist. Affine
comparison extends this positivity to decoupling (where \(\gamma>32\)) and
overlaps the exclusion at large \(\gamma\). Section~3 of the mesh and
mass-cap derivation supplies the positivity tests for the first six rows of
the seven-band table. The first two rows of the three-band table use the
same positivity tests at \((G,e)=(3,0.045)\) and \((12,0.18)\), uniform down
to \(n=175\) and valid for all smaller eccentricities in those bands. Any
row with \(G=32\) meets the exclusion at large \(\gamma\) directly.

For $n\ge5000$, Theorem~\ref{iv:rectangle} already excludes every
subthreshold mass for $1/n\le e<1$. The sharp estimate below treats
the remaining interval $0.7398/n\le e\le1/n$.

On the two highest eccentricity ranges, the comparison of
Section~\ref{iv-high:section} is made explicit. Writing \(d=\sqrt{1-e^2}\), the
periodic Lagrange determinant obeys
\[
 A_e [t(1-t/3)]^3\le P_e(t)\le A_e t^3\exp(48t/d),\qquad
 A_e=48\pi^4\left(\frac{2+d}{1+d}\right)^2d^{-6},
\]
where the lower bound arises by pairing positive and negative eigenvalues about
the isotropic reference in its relative Fredholm determinant, with the three
Kepler factors supplying \([t(1-t/3)]^3\). For four unit multipliers,
H\"older's inequality on their half-angles forces
\(\sqrt{|\det(I+M_h)|/16}+\sqrt{|\det(I-M_h)|/16}\le1\), which is violated by
the strictly positive periodic lower comparison and the antiperiodic product of
Section~\ref{iv-high:section} across the certified intermediate mass ranges on
\(0.6\le e\le0.9\). On the remaining near-threshold range, the upper Lagrange
comparator carries one negative hyperbolic pair and one elliptic pair with
\(P_e(t)<8\), forcing its elliptic pair into the open right semicircle so that
the ordered twist crossings transfer the left-semicircle test to the physical
terminal form; on \(0.9\le e<1\), the same two determinant bounds are applied
in \(1-e\) together with a uniform relative trace estimate. These Lagrange comparisons rely on the monotonic lower branch and single
maximum of the upper branch proved in \cite[Theorem~1.1]{HWcurves}, along with
the elliptic--hyperbolic classification of \cite[Theorem~1.2(x)]{HLS}. Setting
\(y=c_-x\) on \(3/5\le e\le9/10\) as in \eqref{iv-high:comp}, the periodic
lower bound increases with \(y\) on each of six eccentricity intervals, while
the positive part of the antiperiodic lower bound takes the form
\[
 (y/\bar z_B-1)(1-13y)\exp\!\left[-\frac{9y}{d_*(1-2y/3)}\right],
 \qquad \bar z_B<y<1/13 ,
\]
where \(\bar z_B\) bounds the lower Lagrange stiffness root from above and
\(d_*\) bounds \(\sqrt{1-e^2}\) from below. The logarithm of this positive
product is concave (being the sum of logarithms of positive affine factors and
a negative multiple of the convex function \(y/(1-2y/3)\)), so each lower bound
need only be checked at the endpoints of a mass interval; the two common cuts \(57/1000\) and \(37/500\)
suffice on all six intervals (with the periodic estimate alone above the second
cut), and the six root bounds, strict endpoint inequalities, and estimates as
\(e\uparrow1\) are given in the supplement.

\emph{Near-circular mass intervals.}
For a physical integer mode \(j\), the half-frequency center
\((T_{0,j},x_j)\) is the simple simultaneous root of
\[
   \det G_j(x_j+1/2)=\det G_j(x_j-1/2)=0,\qquad
   G_j(k)=\operatorname{diag}(k^2-2k,k^2+2k)+H_j(T_{0,j}).
\]
On the closed interval \(|\gamma q_j-T_{0,j}|\le s_j e\), the twisted form
has index one throughout the left semicircle once the following determinant
test holds. Multiply the twisted equation by \(p\), retain harmonics
\(k_\pm=\kappa\pm1/2\), and eliminate the two disjoint outgoing half-lines,
putting \(K_\pm=\operatorname{diag}(k_\pm^2-2k_\pm,k_\pm^2+2k_\pm)\) and
\(B_\pm=K_\pm+H_j+e^2R_\pm\) for the two diagonal Schur blocks, so that the
exact reduced determinant is
\[
 F=\det B_+\det B_-
 -\frac{e^2}{4}\operatorname{tr}
 (\operatorname{adj}(B_+)K_-\operatorname{adj}(B_-)K_+)
 +\frac{e^4}{16}\det K_+\det K_- .
\]
Because the kinetic matrices are positive sufficiently far along each Fourier
half-line, a Neumann bound followed by backward inversion encloses \(R_\pm\), while at the
apparent singularity \((e,\kappa)=(0,x_j)\) exact circular secants of
\(\det G_j\) furnish interval enclosures after dividing \(F\) by \(e^2\) on
\(|\kappa-x_j|\le 1.5e\) or by \((\kappa-x_j)^2\) in the exterior charts; a
strictly negative upper bound together with the index at one reference twist
then covers the full left semicircle, including the mass-interval endpoints.
For \(8\le n\le23\) this test uses the 104 centers with \(j=2,\ldots,h\), their
tabulated widths, and positivity of the terminal form at the outer
inverse-mass endpoints. For \(n=8,10,\ldots,23\), the union spans from the
terminal center \(\gamma_h=T_{0,h}/q_h\) to the outer endpoint once
\(e\ge 0.94714/n\) in the near-circular range. For \(n=9\), the preceding mass
cover already starts at \(1/10<0.94714/9\). For \(n=24\), separate band and
terminal positivity tests reach \(1/24\), where the twisted-form comparison
begins.

For \(n\ge48\) we select a physical integer mode without enumerating individual
circular centers. Letting \(P\) be the folded symbol \eqref{iv-abel:symbol},
\(q\) its limiting symbol, and \(T_0(x)=T_0(S(x),D(x),V(x))\) the auxiliary
circular center, take the two parameter rows
\[
\begin{array}{c|ccccc}
 N & a&G&W&s&E\\ \hline
 48& 0.2895&2.40&0.026237&0.0268&0.0225\\
 175&0.302&2.35&0.023478&0.0285&1/175
\end{array}
\]
We claim that for every \(n\ge N\) and \(\gamma_h=T_0(h/n)/q_h\le\gamma\le G\),
there is an integer \(j\) with \(a-1/(2n)\le j/n\le h/n\) satisfying
\begin{equation}\label{iv-new:detuning}
                  n|\gamma q_j-T_0(j/n)|<W .
\end{equation}
First, \(P(x)\le q(x)\): setting \(y=\pi k/n\) and \(r=(y/\sin y)^3\), the
inequality \(\sin y/y\ge\cos^2(y/2)\ge\sqrt{\cos y}\) implies
\((r-1)(1-\cos(2\pi kx))\le2r\sin^2 y\), which dominates the excess of each
finite coefficient in the folded sum while the omitted terms of \(q\) and the
even endpoint half are nonnegative.

In both rows \(Gq(a)<T_0(a)\), so the continuous detuning
\(d_\gamma(x)=\gamma P(x)-T_0(x)\) is nonnegative at \(h/n\) and hence vanishes
in \([a,h/n]\). On \([a-1/(2N),1/2]\) the Abel bounds for the folded sum give
\(0\le P'\le L\) (with \(L=0.021645,0.019967\) respectively) and
\(0<-P''<0.126\), while the independent local circular estimates of
Section~\ref{iv-abel:section} yield
\[
 |T_{0,S}|<0.0046,\qquad |T_{0,D}|\le0.0012D,\qquad |T_{0,V}|<0.006,
\]
with the last derivative negative: eliminating the phase \(\kappa\) via the
difference of the two circular quartics, the partial phase derivative of their
mean along this locus is \(2\kappa\), while the eliminated mean has
\(T\)-derivative exceeding \(12\) and \(V\)-derivative exceeding \(0.059\)
(since \(-2c\,\partial_V c\) dominates, with \(c=3(1-2T)/(2(1+TV))\)), giving
\(-T_{0,V}V'\le0\) because \(V'\le0\). Applying the quotient rules to \(S,D,V\)
yields \(\frac12\sup |d_\gamma'|<0.026235093\) and \(<0.023474501\),
respectively (with the rational bounds on centered differences of \(P\),
circular derivatives, and limiting-symbol evaluations recorded in the
supplement), so rounding a zero of \(d_\gamma\) to a nearest \(j/n\) proves
\eqref{iv-new:detuning}, including at the odd terminal mesh point.

Across the two spatial intervals, \((|S|,D,V)\) is bounded by
\((0.00469,0.082,0.048)\) and \((0.0005,0.024,0.006)\), respectively, placing the
circular parameters inside the boxes
\[
\begin{array}{c|cc}
N&T_0&\kappa_0\\ \hline
48&(0.01482,0.015188)&[-0.0055,0]\\
175&(0.01511,0.01518)&[-0.0017,0].
\end{array}
\]
On each box the two-site determinant certifies the left-semicircle test for
\(|\gamma q_j-T_0(j/n)|\le se\) on \(0<e\le E\), including at the terminal
center (from which the test continues to \(\gamma\le\gamma_h\) below the final
mass threshold). For \(48\le n\le174\), we have \(W<0.0268\cdot0.98\), and from
\(e=0.0225\) through \(0.041\) the broader shape-box estimate of width \(0.0246e\)
suffices because \(0.0246\cdot0.0225\cdot48>W\); likewise, for
\(175\le n\le5000\), \(W<0.0285\cdot0.86307\), and from \(e=1/175\) through
\(0.01\) the broader estimate again applies since \(0.0246>W\). The corresponding
outer endpoints are \(G=2.40\) and \(2.35\). At each endpoint the terminal
form is positive for every twist. At \(G=2.35\), eliminating the noncritical
harmonics after congruence with the inverse square root of the positive
comparison stiffness bounds the Schur loss by \(e_b^2/[2(0.044-e_b)]\)
uniformly for \(0\le e\le e_b=0.011\). The resulting terminal positivity
estimates, together with the intermediate and high-eccentricity comparisons
in the table, cover all remaining masses.

For \(24\le n\le47\), the consecutive prefix reaching \(G=2.40\) contains 189
centers, and two uniform comparisons account for 55 of its 165 adjacent
overlaps. For the terminal pair, putting \(\lambda=1-q_{h-1}/q_h\) with
\(h=\lfloor n/2\rfloor\), reflection gives \(\lambda=-S_h\) for even \(n\) and
\(-2S_h\) for odd \(n\), so the center bounds \(|S_h|<0.011753\) and
\(0.014420<T_{0,j}<0.014985\) keep the scaled detuning below
\(47(0.000565+0.014985\cdot0.023506)/(2-0.023506)<0.022\) across all 24 pairs.

For the ordinary pairs, take \(n\ge32\), \(2/5\le x\le9/20\),
\(y_\pm=x\pm1/(2n)\), \(P_\pm=P(y_\pm)\), and \(C=T_0/P\). The folded-symbol
estimate \eqref{iv-abel:curv} and implicit differentiation of the circular
center give \(0<P'(y)<0.14(1/2-y)\), \(P>1/150\), \(T_0<0.0154\),
\(|T'_0|<0.0023\), and \(C'<0\) between \(y_-\) and \(y_+\) (derived in
\texttt{ordinary-overlap.md} in the finite-ring supplement), so symmetric
averaging yields
\[
  \frac{C(y_-)-C(y_+)}{1/P_-+1/P_+}
  <\frac{0.0154(0.014)/(2/150)+0.0023/2}{n}
  =\frac{0.01732}{n}.
\]
Since \(0.01732<0.0246\cdot0.71\), the two closed bands overlap strictly for
\(0.71/n\le e\le0.041\), and setting \(x=(j+1/2)/n\) covers 31 ordinary pairs in
the required prefixes for \(32\le n\le47\). The remaining 110 adjacent
comparisons have scaled detuning below \(0.023252340381\), and including the
final endpoint at \(G\) yields a maximum below
\(0.024062014488<0.0246\cdot0.98\). Hence the intervals overlap through \(\gamma=G\)
starting at \(0.98/n\), up to \(0.041\) for \(25\le n\le47\) and up to \(1/24\)
with the extended tests for \(n=24\).

To record a mass-dependent version on the positive-eccentricity subthreshold
range (\(0<e\le1/n\), \(\gamma>\Gamma_n(e)\)), set \(B_n=0\) for
\(\gamma\le\gamma_h\) and \(\gamma\ge G_n\), and between these endpoints define
\[
 B_n(\gamma)=\min\!\left\{\frac1n,\,
       \min_j\frac{|\gamma q_j-T_{0,j}|}{s_j}\right\},
\]
using the small-ring modes and widths above for \(8\le n\le23\), the
consecutive prefix just proved with \(s_j=0.0246\) and \(G_n=2.40\) for
\(24\le n\le47\), and all modes \(a-1/(2n)\le j/n\le h/n\) with the
corresponding \(s_j=s,G_n=G\) from the two rows for \(48\le n\le5000\). On the
subthreshold strip \(0<e\le1/n\), \(\gamma>\Gamma_n(e)\), the closed inner
bands and exterior continuations then certify spectral instability for every
\(e\ge B_n(\gamma)\) (note that \(e=0\) is excluded: at circular resonance
centers where \(B_n(\gamma)=0\), the determinant vanishes at \(e=0\) and the
strict instability tests do not apply), while the preceding comparisons handle
higher eccentricities \(1/n\le e<1\) (the supplement also provides the
separately certified finite profile based on the original shortest prefix
reaching \(G_n=2.40\) for every \(24\le n\le5000\), whose pointwise values use
that prefix's own widths and can be recovered by the optional full center
enumeration).

Finally, for all \(n\ge5000\) one sharpens the determinant bound to
\(s=0.02965\) on \(0<e\le1/n\) for integer modes \(\lceil n/4\rceil-1\le j\le h\):
on the disk \(|\kappa-x_j|<0.012\) the two-root Schur determinant attains a
strictly negative maximum \(F/e^2<-2.3290\cdot10^{-6}\) along the real
diameter, so Rouch\'e's theorem and reconstruction of the two tails produce
nonunit multipliers, while the terminal center satisfies the full left-arc
test. In the coordinate \(T_h=\gamma q_h=Q_h/m\), let \(T_R\) be the larger of
the two terminal circular loss values on the two frequency half-axes. At
\(T_h=T_R+2.05e^2\) the terminal form is strictly positive for every twist: the
complementary Fourier gap is at least \(0.04\), bounding the adverse Schur
shift by \(e^2/[2(0.04-e)]<12.6e^2\), and on the sole critical range
\(0.44\le k^2\le0.52\) the determinant gain exceeds
\(2.05e^2(11.65+1.99k^2)\) against a loss of at most \(12.6e^2(3.04k^2+0.47)\),
allowing the fixed outer endpoint \(G_n=(T_R+2.05/n^2)/q_h<2.299\). For
\(\gamma_h\le\gamma\le G_n\), the detunings \(d_j=\gamma q_j-T_{0,j}\) increase
through zero (since adjacent center shifts are bounded by \(0.0017/n^2\) while
\(q_{j+1}-q_j>0.0265/n^2\)), and the zero of their piecewise linear
interpolation lies at wave number exceeding \(0.3106\), where the mesh-cell
slope satisfies \(n(q_{j+1}-q_j)<0.019081027\) (derived in the supplement from
the enclosure of \(x_R\) in the proof of Corollary~\ref{iv:height-decimal}). At
least one of the two bounding integer modes therefore obeys
\[
   \frac{n|d_j|}{s}
      <\frac{2.299\cdot0.019081027+0.0017/n}{2\cdot0.02965}<0.7398 .
\]
The two exterior intervals follow from the mass continuations proved above, and
because all instability tests are strict on their closed parameter sets for
positive \(e\), the classification holds at the displayed lower endpoints as
well.
\end{proof}

\subsection*{Declaration of generative AI and AI-assisted technologies in the manuscript preparation process}
During the preparation of this work, the authors used generative AI tools to
assist with language editing, symbolic algebra, and the preparation of
independently verified interval-arithmetic scripts. After using these tools,
the authors reviewed and edited the manuscript and accompanying verification
files as needed and take full responsibility for the content of the publication.

{\linespread{0.95}\selectfont
}
{\small\smallskip\noindent
Xijun Hu and Li Wu\\
School of Mathematics, Shandong University, Jinan 250100, P. R. China\\
\href{mailto:xjhu@sdu.edu.cn}{\texttt{xjhu@sdu.edu.cn}}\quad
\href{mailto:vvvli@sdu.edu.cn}{\texttt{vvvli@sdu.edu.cn}}\par}
\end{document}